\documentclass[a4paper]{amsart}
\usepackage[top=3cm, bottom=3cm, left=2cm, right=2cm]{geometry}
\usepackage{graphicx} 
\usepackage{subcaption}
\usepackage[utf8]{inputenc}
\usepackage{amsmath, amssymb, mathrsfs}
\usepackage{lmodern}
\usepackage{bbm}
\usepackage{mathtools}
\usepackage{csquotes}
\usepackage{tikz-cd}
\usepackage{cite}   
\usepackage{amsthm}
\usepackage[all]{xy}
\usepackage{ stmaryrd }
\usepackage{tikz}
\usetikzlibrary{babel}
\usepackage{longtable}
\usepackage{ stmaryrd }
\usetikzlibrary{decorations.markings,positioning,calc}
\usepackage{comment}
\usepackage{float}
\newfloat{myquote}{t}{} 
\usepackage[top=3cm, bottom=3cm, left=2cm, right=2cm]{geometry}

\usetikzlibrary{decorations.pathmorphing} 

\usepackage{hyperref}
\hypersetup{
	colorlinks=true,
	linkcolor=blue,
	filecolor=magenta,      
	urlcolor=cyan,
}
\usepackage{cleveref}
\usepackage{thmtools}

\newcommand{\bA}{\mathbb{A}}

\newcommand{\bG}{\mathbb{G}}

\newcommand{\bP}{\mathbb{P}}
\newcommand{\bQ}{\mathbb{Q}}

\newcommand{\cA}{\mathcal{A}}
\newcommand{\cB}{\mathcal{B}}
\newcommand{\cC}{\mathcal{C}}

\newcommand{\cG}{\mathcal{G}}
\newcommand{\cH}{\mathcal{H}}
\newcommand{\cI}{\mathcal{I}}

\newcommand{\cL}{\mathcal{L}}
\newcommand{\cM}{\mathcal{M}}

\newcommand{\cO}{\mathcal{O}}

\newcommand{\cS}{\mathcal{S}}

\newcommand{\cU}{\mathcal{U}}
\newcommand{\cV}{\mathcal{V}}

\newcommand{\cX}{\mathcal{X}}
\newcommand{\cY}{\mathcal{Y}}
\newcommand{\cZ}{\mathcal{Z}}
\newcommand{\fS}{\mathfrak{S}}

\def\Spec{\operatorname{Spec}}

\newcommand{\spec}{\operatorname{Spec}}

\newcommand{\Hom}{\operatorname{Hom}}

\newcommand{\Pic}{\operatorname{Pic}}

\newcommand{\GL}{\operatorname{GL}}

\newcommand{\Aut}{\operatorname{Aut}}
\newcommand{\CAut}{\operatorname{Aut^{\circ}}}

\newcommand{\Id}{\operatorname{Id}}

\newcommand{\Stab}{\operatorname{Stab}}

\newcommand{\Def}{{\rm Def}}
\newcommand{\cHom}{\mathcal{H}\kern -.5pt om}
\newcommand{\cExt}{\mathcal{E}\kern -.5pt xt}
\newcommand{\STo}{\operatorname{ST}}
\newcommand{\ST}{\overline{\operatorname{ST}}}
\newcommand{\Gm}{\mathbb{G}_m}
\newcommand{\irr}{{\rm irr}}

\newtheoremstyle{thmcite}
  {}
  {}
  {\itshape}
  {}
  {\bfseries}
  {.}
  { }
  {\thmname{#1}\thmnumber{ #2}\thmnote{ \normalfont\checkcite{#3}}}

\newtheoremstyle{defcite}
  {} 
  {} 
  {\normalfont} 
  {} 
  {\bfseries} 
  {.} 
  { } 
  {\thmname{#1}\thmnumber{ #2}\thmnote{ \normalfont\checkcite{#3}}}

\ExplSyntaxOn
\NewDocumentCommand{\checkcite}{m}
 {
  \regex_if_match:nnTF { \A \cB\{* \c{cite} [^\c{cite}]* \Z } {#1}
   {
    #1
   }
   {
    (#1)
   }
 }
\ExplSyntaxOff

\theoremstyle{thmcite}
\newtheorem{theorem}{Theorem}[section]
\newtheorem*{theorem*}{Theorem}
\newtheorem*{maintheorem}{Main Theorem}
\newtheorem{lemma}[theorem]{Lemma}
\newtheorem{corollary}[theorem]{Corollary}
\newtheorem{proposition}[theorem]{Proposition}
\newtheorem{theoremalpha}{Theorem}

\theoremstyle{defcite}
\newtheorem{remark}[theorem]{Remark}

\newtheorem{definition}[theorem]{Definition}
\newtheorem{defprop}[theorem]{Definition/Proposition}  

\newtheorem{conjecture}[theorem]{Conjecture}
\newtheorem{question}[theorem]{Question}
\newtheorem*{question*}{Question}

\theoremstyle{definition}

\let\oldtocsection=\tocsection

\let\oldtocsubsection=\tocsubsection

\let\oldtocsubsubsection=\tocsubsubsection

\renewcommand{\tocsection}[2]{\hspace{0em}\oldtocsection{#1}{#2}}
\renewcommand{\tocsubsection}[2]{\hspace{1em}\oldtocsubsection{#1}{#2}}
\renewcommand{\tocsubsubsection}[2]{\hspace{2em}\oldtocsubsubsection{#1}{#2}}

\DeclareRobustCommand{\SkipTocEntry}[5]{}

\title{The moduli space of admissible $A_r$-stable curves}



\author{Davide Gori}
\address{Universität Duisburg-Essen, Essen, Germany}
\email{davide.gori@uni-due.de}
\author{Ludvig Modin}
\address{Leibniz Universität Hannover, Institut für Algebraische Geometrie, Welfengarten 1, 30167 Hannover}
\email{modin@math.uni-hannover.de}
\author{Michele Pernice}
\address{Department of Mathematics, University of Washington, 4110 E Stevens Way NE, Seattle, WA 98195}
\email{mpernice@uw.edu}

\begin{document}

\begin{abstract}
In this paper we construct new modular compactifications of the moduli space of smooth pointed curves. These arise as proper good moduli spaces of the stacks of admissible \(A_r\)-stable curves we introduced in a previous paper. We use a beyond GIT approach for the construction, showing the existence of a separated good moduli space for $r \leq 5$, via valuative criteria introduced by Alper, Halpern-Leistner and Heinloth. The constructed moduli spaces are proper but not projective for $r=5$. Furthermore, we show that for big genera and no marked points, these moduli spaces are not schemes.
\end{abstract}

\maketitle
\tableofcontents

\section{Introduction}
Going back to Riemann, the moduli space of smooth projective curves has been one of the most studied moduli spaces. The first modular compactification of this moduli space was constructed by Deligne and Mumford in 
\cite{DeligneMumford}, where every point of the boundary corresponds to a stable nodal curve. Since then, several other modular compactifications have appeared, among them the Schubert compactification \cite{PseudostableSchubert} and those arising in the Hassett--Keel program \cite{hassett2009log, hassett2013log}. The boundary of each of these parametrizes curves with \(A\)-type singularities; see \Cref{def:A-type-sing}. In particular, these are moduli spaces of open substacks of $\cM_{g,n}^r$ parametrizing $A_r$-stable curves for some $r$, i.e., curves with at most $A_r$-singularities such that the log-dualizing line bundle is ample (cf. Definition~\ref{defprop:M_g,n^r}). The following question arises naturally:
\begin{question*}
    Can we classify all open substacks $\cU \subset \cM_{g,n}^r$ containing $\cM_{g,n}$ that admit a proper good moduli space?
\end{question*}

We remark here that the ampleness condition for the log-dualizing sheaf is needed not only to ensure quasi-compactness of the stack, but also to force closed points to have reductive stabilizers (at least if $r\leq 2g$ or $n>0$; see \Cref{prop:gm-decomp-aut}). Furthermore, the stack $\cM_{g,n}^r$ is not Deligne--Mumford; hence, we are required to step outside the world of coarse moduli spaces (see \cite{Towards-modular-comp} for the Deligne--Mumford compactification case).

The compactifications mentioned above were constructed using GIT, via an analysis of stability in the Hilbert and Chow schemes. The series of papers \cite{AlpFedSmyWyck, AlpFedSmyExistence, AlpFedSmyProjectivity} introduced a more intrinsic approach, using what is called local Variation of Geometric Invariant Theory (VGIT). Remarkably, this approach involves fewer computations and achieves one further step in the Hassett--Keel program. New compactifications constructed later in \cite{Viviani} use the same technique.

This paper is the third in a series dedicated to the problem of constructing modular compactifications of $\cM_g$ using intrinsic techniques within the framework of the ``Beyond GIT'' program introduced in \cite{StructureOfInstability} (see also \cite{AlpHalLei}). Specifically, we apply criteria introduced in \cite{ExistenceOfModuli} and verify $\Theta$- and $\mathsf{S}$-completeness in order to construct an open substack $\cU \subset \cM_{g,n}^r$ that is one of the maximal open substacks satisfying the question above.

In the first paper of the series \cite{GMSArI}, we studied the local geometry of the algebraic stack $\cM_{g,n}^r$. More specifically, we classified the identity components of the automorphism groups of such curves, showing that they are tori, and investigated the isotrivial families (i.e., families over $\Theta$) of $A_r$-stable curves using deformation theory, which is deeply related to the theory of hyperelliptic $A_r$-stable curves (see \Cref{sub:def-theory-isot-deg}). Specifically, we studied one of the key ingredients for many inductive proofs in this paper: the \emph{crimping morphism}; see \Cref{sub:crimping-space-a-sing}.

As explained in the second paper of the series \cite{GMSArII}, the analysis of isotrivial degenerations provides necessary conditions for our stacks to satisfy $\Theta$- and $\mathsf{S}$-completeness. In \emph{loc. cit.}, we investigated obstructions to the valuative criteria, which in turn inspired the definition of $\cU_{g,n}^r$, the open substack of $\cM_{g,n}^r$ parametrizing \emph{admissible} $A_r$-stable curves (see \Cref{def:admin}). Moreover, we proved that (see \Cref{thm:local-completeness-maximality}):
\begin{itemize}
    \item[i)] the open embedding $\cU_{g,n}^r \subset \cM_{g,n}^r$ is $\Theta$- and $\mathsf{S}$-complete;
    \item[ii)] if \(g\geq 2\) and \(r\leq 2g-5\), the open substack $\cU_{g,n}^r$ is not properly contained in any open substack of $\cM_{g,n}^r$ that admits a separated good moduli space.
\end{itemize}

In this paper, we conclude the series by showing that $\cU_{g,n}^r$ admits a proper good moduli space for $r\leq 5$. The following result is our main contribution to the literature.
\begin{maintheorem}\label{theo:main-theorem}
    Let $g,n,r$ be non-negative integers. If \(r\leq 5\), then \(\mathcal{U}_{g,n}^r\) admits a proper good moduli space \(U_{g,n}^r\), which is not projective if \(r=5\) and \(g\geq 3\). Moreover, if \(g\in \{7\}\cup\mathbb{Z}_{\geq 9}\), then \(U_{g,0}^5\) is not representable by a scheme.
\end{maintheorem}

By \cite[Theorem A]{GMSArI}, if furthermore \(r \leq 2g\) or \(n > 2\), then the map \(M_{g,n} \to U_{g,n}^r\) is an open immersion. As a byproduct, \(U_{g,n}^5\) is a new modular compactification of the moduli space of smooth pointed curves for $g\geq 3$, which is not projective.

The result holds if the characteristic is zero or if it is large enough: specifically, we require the deformation theory of $A_r$-singularities to be well-behaved and the automorphism groups of the curves to be linearly reductive. This gives us a lower bound on the characteristic depending on $(g,n,r)$. For the sake of simplicity, we assume $\operatorname{char} \kappa = 0$ throughout the paper, where \(\kappa\) is a fixed ground field.

This provides the first example of a moduli space of curves in every genus that cannot arise via classical GIT techniques. We are confident that the theory developed to reach this result can be used in future solutions to the modular classification problem for curves, specifically when GIT methods do not work. Moreover, we believe it can also be used to understand further steps of the Hassett--Keel program. Indeed, when \(r\leq 3\), the stack \(\cU_{g,n}^r\) appears in the Hassett--Keel program, while \(\cU_{g,n}^4\) properly contains one of the stacks appearing there without appearing itself (see \cite{GMSArII}, in particular Remark 3.8, for a more detailed comparison).

After recalling the necessary preliminaries from \cite{GMSArI} and \cite{GMSArII} in \Cref{sec:Ar-stable-curves}, the new contributions of the paper begin in \Cref{sec:Theta-completeness}, where we prove the following:
\begin{theoremalpha}
    The algebraic stack $\cU_{g,n}^r$ is $\Theta$-complete for any non-negative integers $g, n, r$.
\end{theoremalpha}

The proof relies on an inductive argument on the genus $g$: the rigidity of isotrivial degenerations allows us to show that, except for very special cases that are handled separately, any family of curves over the punctured (stacky) surface $\Theta_R\setminus \{0\}$, where $R$ is a dvr, admits an equisingular section (see \Cref{lem:equi-sing}). Thus, by partial normalization, we can reduce the genus and proceed inductively to extend the family to the whole surface $\Theta_R$.

Next, we analyze $\mathsf{S}$-completeness in \Cref{sec:S-completeness} and prove the following result.
\begin{theoremalpha}
    The moduli stack $\cU_{g,n}^r$ is $\mathsf{S}$-complete for $r\leq 5$ and any non-negative integers $g, n$.
\end{theoremalpha}

The strategy for this is different, as we proceed via recursion on the type of singularities allowed, namely on the integer $r$. First of all, we prove in \Cref{prop:gen-S-completeness-general-version} that the existence part of the valuative criterion for $\mathsf{S}$-completeness can be checked generically, similarly to the valuative criterion for universal closedness of schemes, under certain mild assumptions. Furthermore, we introduce the notion of \emph{weakly $\mathsf{S}$-complete} stacks (see \Cref{def:S-n-complete}), which is closely related to almost properness as introduced in \cite{HM-Stacks} and $\mathsf{S}$-$n$ completeness as introduced in the thesis of the second author \cite{ValCritUnstabStrat}. This weaker notion turns out to be equivalent to $\mathsf{S}$-completeness for $\Theta$-complete stacks (see \Cref{cor:M-sep+N-sep-implies-S-complete}). Moreover, we prove an abstract stabilization result (see \Cref{lem:algebraic-ST-stabilization}), which is essentially an application of Langton's algorithm (see \cite[Theorem 6.3]{ExistenceOfModuli}). The stabilization result allows us to replace $A_r$-singularities with hyperelliptic curves of the appropriate genus (depending on the parity of $r$) by means of $\mathsf{S}$-completeness test diagrams, thus allowing us to rely on $\mathsf{S}$-completeness for $r-1$.

Nevertheless, we are only able to use this technique to show the result for $r\leq 5$ (see \Cref{rem:why-does-not-work}). However, as we explain in \Cref{sub:what-r-8}, we believe the result holds more generally, and thus we state the following conjecture.
\begin{conjecture}\label{conj:general}
    The moduli stack $\cU_{g,n}^r$ admits a separated good moduli space for any non-negative integers $g, n, r$.
\end{conjecture}
Finally, \Cref{sec:line-bundles} is dedicated to proving that \(U_{g,n}^r\), the good moduli space of $\cU_{g,n}^r$, is proper but not projective for $r=5$. First, we prove that $\cU_{g,n}^r$ is \emph{generically} universally closed for any $r\geq 1$ (see \Cref{lem:generic-univ-closed}), which is enough to conclude thanks to \Cref{lem:gen-univ-closed}. Furthermore, we compute the rational Picard groups of \(\mathcal{U}_{g,n}^r\) and their moduli space \(U_{g,n}^r\), assuming the latter exists (cf. \Cref{prop:pic-if-gms-exists}): we have \(\operatorname{Pic}_{\mathbb{Q}}(U_{g,n}^r)=0\) when \(r\geq 5\) and $g\geq 5$, which gives us the non-projectivity of $U_{g,n}^5$. We finish by proving that for \(g\geq 9\) or $g=7$, the moduli space \(U_{g}^5\) is not a scheme (see \Cref{cor:not-a-scheme}). We can summarize the results of this section as follows:
\begin{theoremalpha}
    Assume that \(\mathcal{U}_{g,n}^r\) admits a separated good moduli space, denoted by \( U_{g,n}^r\). Then:
    \begin{itemize}
        \item $U_{g,n}^r$ is proper over the base field;
        \item if $g \geq \max\{5, \lfloor (r+1)/2 \rfloor\}$, then $U_{g,n}^r$ is not projective over the base field;
        \item if \(g\in \{7\}\cup\mathbb{Z}_{\geq 9}\), then \(U_{g,0}^r\) is not representable by a scheme.
    \end{itemize}
\end{theoremalpha}

\addtocontents{toc}{\SkipTocEntry}
\subsection{Future directions}
 
In this subsection, we discuss some ideas that came up while working on this project. We believe that some of them could have interesting applications in the future and deepen our understanding of the moduli stack of curves. 

A very important property of $A$-singularities is that (except in the case $n=0$ and $r\geq 2g+1$) the connected component of the identity of the stabilizer groups of $\cM_{g,n}^r$ is a torus. This holds for every geometric point, not just for the closed points (see \Cref{prop:gm-decomp-aut}). This gives a toric (or, more generally, logarithmic) flavor to the local theory of $\cM_{g,n}^r$. Although we allow singularities that are not logarithmic in nature (such as cusps, tacnodes, etc.), there are two main reasons why a logarithmic approach to the modular classification problem (at least for $A_r$-singularities) can lead to new insights: 
\begin{itemize}
    \item the test stack $\ST$ for $\mathsf{S}$-completeness has a natural logarithmic structure;
    \item the stabilization procedure is logarithmic in nature.
\end{itemize}

We have used a stabilization result only locally to prove both $\mathsf{S}$-completeness and universal closedness, knowing $\Theta$-completeness. We believe that one can globalize this stabilization result, namely by finding (for any $r$) a modular stack of hyperelliptic contractions $\cM_{g,n}^{\rm hc}$ with a logarithmic modification $\cM_{g,n}^{\rm hc}\rightarrow \overline{\cM}_{g,n}$ and a universal contraction morphism $c:\cM_{g,n}^{\rm hc}\rightarrow \cM_{g,n}^r$ that is universally closed and surjective. Since being $\mathsf{S}$-complete, $\Theta$-complete, and universally closed descend along universally closed surjective morphisms, to check whether an open substack of $\cM_{g,n}^r$ admits a proper good moduli space, it is enough to check whether its preimage under the morphism $c$ does. The logarithmic structure of $\cM_{g,n}^{\rm hc}$ may allow us to translate the properties we need into a combinatorial problem, which could greatly aid the modular classification. For $g=1$, there exists a candidate for $\cM_{1,n}^{\rm hc}$, namely the moduli stack of radially aligned elliptic curves, introduced in \cite{DhrSanParWis}. This stack has already been used to produce several new compactifications of $\cM_{1,n}$ in $\cG_{1,n}$ and to classify the Deligne--Mumford ones (see \cite{BozKuoNef}). However, radially aligned curves cannot suffice to classify non-Deligne--Mumford compactifications, since the moduli stack is still Deligne--Mumford; nevertheless, in the work \cite{BatDiLPer} of the third author with Battistella and Di Lorenzo, they use the universal radius over the moduli stack of radially aligned curves as the stack of ``universal'' contractions and complete the classification of modular compactifications of $\cM_{1,n}$ in $\cG_{1,n}$. The main difficulty in extending these constructions and proofs to the higher-genus scenario is the presence of curves with multiple singularities of positive genus (i.e., worse than nodal).

Finally, there is another interesting consequence of the toric stabilizer condition: the moment measure conjecture (more precisely, a possible future generalization) could apply to give us the classification of modular compactifications almost for free. For stacks with a global toric structure, i.e., those that come with a quotient presentation \([X/T]\) where \(X\) is a proper normal scheme and \(T\) is a torus whose action lifts to an ample line bundle, there is an explicit classification of open substacks admitting proper good moduli spaces in terms of combinatorial data called \emph{moment measures}. This description was conjectured by Białynicki-Birula and Sommese in \cite{BB-sommese} and proven in full generality in \cite{Moment-measure}. In the future, we plan to generalize this combinatorial description to a class of stacks with toric stabilizers (as the connected component of the identity) that properly contains those of the form $[X/T]$ as above, and would also include, for instance, $\cM_{g,n}^r$ (at least when $r\leq 2g$) and $\cG_{1,n}$. Indeed, after working through the description of the open substacks of \(\mathcal{G}_{1,n}\) (for small values of $n$) admitting proper good moduli spaces, applying the moment measure machinery gives the exact same answer as the logarithmically flavored classification in \cite{BatDiLPer}.

\addtocontents{toc}{\SkipTocEntry}
\subsection*{Acknowledgments}
We believe that this project is an example of how sometimes research is really about the journey: we explored and tried many different paths, learning a lot, and we are tremendously indebted to all the travelers we met along the way. To name a few who contributed by sharing comments, ideas, or simply listening, we are grateful to Jarod Alper, Luca Battistella, Andrea Di Lorenzo, Andres Fernandez Herrero, Jochen Heinloth, Giovanni Inchiostro, David Rydh, Filippo Viviani, and Dario Wei{\ss}mann. We further want to thank Jochen Heinloth for the opportunity to work in person on the project for one week during a research visit of the first and third authors in Essen. The first author was partially supported by INdAM group GNSAGA. The second author was supported by DFG-Research Training Group 2553 at Universität Duisburg-Essen during the first phase of this project and is currently a member of the Institut für Algebraische Geometrie at Leibniz Universität Hannover.

\addtocontents{toc}{\SkipTocEntry}
\subsection*{AI Statement} For this project, no AI tool has been used in any aspect of the research.
\newpage
\section{\texorpdfstring{$A_r$}{A\_r}-stable curves and their moduli stack}\label{sec:Ar-stable-curves}
The goal of the section is to recall the notation and results to describe very close degenerations in $\cM_{g,n}^r$, and to introduce the stack of admissible \(A_r\)-stable curves and some key properties it enjoys. Let us start with the classical definitions and some vocabulary that will be used throughout the paper.
\begin{definition}
    \label{def:A-type-sing}
    A \emph{curve} $C$ over an algebraically closed field $k$ is a connected, reduced, one-dimensional scheme proper over $k$. An \emph{$n$-pointed curve} $(C,p_1,\dots,p_n)$ over a field $k$ is a curve $C$ together with $n$ rational smooth distinct points $p_1,\dots,p_n$.

    We say that a point $p \in C(k)$ is an \emph{$A_h$-singularity} if 
    $$ \widehat{\cO_{C,p}} \simeq k[[x,y]]/(y^2-x^{h+1}).$$
    If we do not need to emphasize the integer $h$, we will drop the subscript and write \emph{$A$-singularity}.
\end{definition}

\begin{definition}[Partial Normalization]
    Let $C$ be a curve over an algebraically closed field $k$, and let
    $S \subset \operatorname{Sing}(C)$ be a subset of its singular points.
    A finite morphism
    \[
    \nu \colon \widetilde{C} \to C
    \]
    is called the \emph{partial normalization of $C$ along $S$} if $\nu$ is an isomorphism over $C \setminus S$ and the induced map $\widetilde{C} \setminus \nu^{-1}(S^c) \to C\setminus S^c$ is the normalization, where $S^c = \operatorname{Sing}(C) \setminus S$.
\end{definition}

\begin{definition}[Pointed partial normalization]
    Let $(C,\{p_i\}_{i\in I})$ be a pointed curve, and let $S \subset \operatorname{Sing}(C)$ be a finite subset.
    The \emph{pointed partial normalization of $(C,\{p_i\})$ along $S$} is the triple $(\widetilde{C},\{q_j\}_{j\in J}, \nu)$ where
    \[
    \nu \colon \widetilde{C} \to C
    \]
    is the partial normalization of $C$ along $S$ and $\{q_j\}_{j\in J} \coloneq \nu^{-1}\!\left(S \cup \{p_i \mid i \in I\}\right)$. If $S = \operatorname{Sing}(C)$, then $\nu$ is called the \emph{pointed normalization}.
\end{definition}

Notice that the normalization morphism is not a morphism between pointed curves; however, it sends markings to special points, which are either markings or singularities.

\begin{definition}[Combinatorics of singularities]
    We say that an $A$-singularity $p$ of $C$ is:
    \begin{itemize}
        \item[(a)]  \emph{outer} if it lies in the intersection of (exactly) two distinct irreducible components of $C$;
        \item[(b)] \emph{lonely} if it is outer and it is the unique (set-theoretic) intersection of the two irreducible components;
        \item[(c)] \emph{separating} if the partial normalization at $p$ is disconnected;
        \item[(d)] \emph{inner} if it is not outer.
    \end{itemize}
    Clearly, $(c)\implies (b)\implies (a)$ and $p$ has to be an odd $A$-singularity, i.e. an $A_{2i+1}$-singularity for some $i\geq 0$.
\end{definition}

Notice that $A$-singularities are l.c.i., hence the dualizing complex $\omega_C$ is in fact a line bundle.
\begin{definition}[$A_r$-(pre)stable curve]
    Fix a positive integer $r$ and let $(C,p_1,\dots,p_n)$ be an $n$-pointed curve over an algebraically closed field. We say that $(C,p_1,\dots,p_n)$ is
    \begin{itemize}
        \item \emph{$A_r$-prestable}: if every singular point is an $A_h$-singularity for some $h\leq r$;
        \item \emph{$A_r$-stable}: if it is $A_r$-prestable and the line bundle $\omega_C(p_1+\dots+p_n)$ (called the \emph{log-dualizing sheaf}) is ample.
    \end{itemize}
    If $(C,p_1,\ldots,p_n)$ is $A_r$-(pre)stable for some $r$, then we say that it is \emph{$A$-(pre)stable}.
\end{definition}

\begin{definition}[Subcurve]\label{def:subcurve}    
    Let $(C,p_1,\dots,p_n)$ be an $A_r$-prestable curve over an algebraically closed field $k$. A proper, reduced, pure one-dimensional subscheme $\Gamma\subset C$ is called a \emph{subcurve}. We denote by $C-\Gamma$ the subcurve of $C$ induced by the closure of $C\setminus \Gamma$ in $C$. Moreover, we denote by $I_{\Gamma}$ the set of points $\Gamma \cap (C-\Gamma)$ of $\Gamma$ and by $P_{\Gamma}$ the subset of the markings $\{p_1\dots,p_n\}$ that lie in the subcurve $\Gamma$. Notice that every point in $I_{\Gamma}$ is smooth in $\Gamma$ because singularities are all of type $A$. 
\end{definition}

In order to study degenerations of $A$-prestable curves over a dvr, the following proposition will play a fundamental role in the paper.

\begin{proposition}[{\cite[Prop.~2.10]{AlpFedSmyWyck}}]\label{prop:alp-fund}
Let $C\rightarrow \spec R$ be a family of $A$-prestable curves over a dvr $R$ and let $p$ be a section of the family. Suppose that the (geometric) generic fiber $p_{Q}$ is an outer $A_{2k_1+1}$-singularity. Then 
\begin{itemize}
    \item the (geometric) special fiber $p_k$ is an outer $A_{2m+1}$-singularity;
    \item each singularity of the (geometric) generic curve $C_Q$ that approaches $p_k$ must be outer as well and must lie on the same two irreducible components of $C_Q$ as $p_Q$;
    \item the collection of such (generic) singularities approaching $p_k$ is necessarily of the form\newline $\{A_{2k_1+1},\dots, A_{2k_s+1}\}$
    where $m=s-1+\sum_{i=1}^sk_i$;
\end{itemize}
\end{proposition}

\begin{remark}
    With the notation of \Cref{prop:alp-fund}, if $p_Q$ is lonely (respectively separating), then $p_k$ will also be lonely (respectively separating). 
\end{remark}

We will often use the following genus computation, cf. \cite[Remark~3.7]{GMSArI}.

\begin{remark}\label{rem:genus-count}
    Let $C$ be a curve over an algebraically closed field and let $p$ be an $A_r$-singularity.  We denote by $b:\widetilde{C}\rightarrow C$ the partial normalization (cf. \cite[Definition~3.2]{GMSArI}) at the point $p$ and by $J_b$ the conductor ideal of $b$. Then a straightforward computation shows that 
    \begin{itemize}
        \item if $r=2h$, then $g(C)=g(\widetilde{C})+h$;
        \item if $r=2h+1$ and $\widetilde{C}$ is connected, then $g(C)=g(\widetilde{C})+h+1$,
        \item if $r=2h+1$ and $\widetilde{C}$ is not connected, that is $p$ is a separating singularity, then $g(C)=g(\widetilde{C})+h$.
    \end{itemize}
    Furthermore, Noether's conductor formula gives us that $b^*\omega_C \simeq \omega_{\widetilde{C}}(J_b^{\vee})$. See for instance \cite[Proposition 1.2]{Cat}.
\end{remark}

We recall here the definition and some properties of our ambient stack, cf. \cite[Section~3.1]{GMSArI}.
\begin{defprop}
    \label{defprop:M_g,n^r}
    Let $\cM_{g,n}^r$ be the fibered category over $\kappa$-schemes, parametrizing flat families of curves together with $n$ distinct smooth sections $p_1,\dots,p_n$, such that every geometric fiber is an $n$-pointed $A_r$-stable curve of genus $g$. We have:
    \begin{itemize}
        \item $\cM_{g,n}^r$ is a smooth connected algebraic stack of finite type over $\kappa$.
        \item There are open embeddings $\cM_{g,n}^r  \subset \cM_{g,n}^s \subset \cM_{g,n}^{2g+1}$, for every $r\leq s$.
    \end{itemize}
\end{defprop}

\subsection{Crimping space of \texorpdfstring{$A$}{A}-singularities}\label{sub:crimping-space-a-sing}

In this subsection, we describe the crimping datum needed to construct an $A_r$-stable curve starting from its normalization. This is a short summary of what has been proven in Section 3.1 and Section 3.2 of \cite{GMSArI}, providing background for the main results of this work.

Contrary to the nodal and cuspidal case, to recover a curve from its normalization it is not enough to remember only the closed points mapping to a given singularity if it is of type $A_l$ with $l\geq 3$. $A_l$-singularities are unibranched if $2 \mid l$, and bibranched otherwhise, thus we treat the two cases separately in what follows.

\subsubsection*{Even $A_h$-singularities}

Let $C$ be a curve, over an algebraically closed field $k$, with an $A_{2h}$-singularity $p$. We have the following Cartesian diagram
\begin{equation}
\label{eq:even-pushout}
    \begin{tikzcd}
    \spec D_{2h} \arrow[d, "e"] \arrow[r, hook] & \widetilde{C} \arrow[d, "\nu"] \\
    \spec D_h \arrow[r, hook]                   & C                             
    \end{tikzcd}
\end{equation}
which is also a pushout, where $\nu$ is the partial normalization at $p$, the image of the lower horizontal morphism is $p$ in $C$ and $D_n:= k[t]/(t^n)$ for every $n\geq 0$. To construct $C$ from $\spec D_{2h} \subset \widetilde{C}$, we need to give a finite flat extension $q_h:D_h \hookrightarrow D_{2h}$ of degree $2$, up to isomorphisms of $D_h$. This is the same as giving a polynomial $q(t) \in k[t]/(t^{2h-2})$ such that $q(t)$ is odd: the extension $e$ of degree $2$ is determined by the association $t\mapsto t^2(1+q(t))$. This odd polynomial constitutes the datum needed to \emph{crimp} the point $\widetilde{p}$ in $\widetilde{C}$ to recover $C$.  We will call this the \emph{crimping} datum of the even singularity. Thanks to \cite[Remark~3.24]{GMSArI}, there is a natural injective group homomorphism $\Aut(\nu)^{\circ}:\Aut(C)^{\circ} \hookrightarrow \Aut(\widetilde{C},\widetilde{p})^{\circ}$, where the curve in the target is the \emph{partial pointed normalization} (cf. \cite[Definition~3.4]{GMSArI}). Moreover, $\Aut(\widetilde{C},\widetilde{p})^{\circ}$ acts naturally on $\spec D_{2h}$.

We now globalize this picture using the partial pointed normalization following \cite[Proposition~3.13]{GMSArI}. Let $\cA_{2h}$ be the moduli stack parametrizing tuples $(C,p_1,\dots,p_n,q)$ where $(C,p_1,\dots,p_n)$ is a $n$-pointed $A_r$-stable curve of genus $g$ and $q$ is an $A_{2h}$-singularity of $C$. We have the following diagram
$$
\begin{tikzcd}
                     & \cA_{2h} \arrow[ld, "c_{2h}"'] \arrow[rd, "\pi"] &               \\
{\cM_{g-h,n,[2h]}^r } &                                           & {\cM_{g,n}^r}
\end{tikzcd}
$$
where the stack $\cM_{g-h,n,[l]}^r$ parametrizes $A_r$-prestable $n+1$-pointed curves $(C,p_1,\dots,p_n,q)$ where $\omega_C(p_1+\dots+p_n+lq)$ is ample, as defined in \cite[Definition~3.16]{GMSArI}. Notice that the factor $(2h)q$ in the line bundle is due to \Cref{rem:genus-count} and:
\begin{itemize}
    \item $\pi$ is the morphism which forgets the equisingular section $q$;
    \item $c_{2h}$ is defined by normalizing along the equisingular section $q$.
\end{itemize} 
The map $\pi$ is unramified and its set-theoretic image is a locally closed subset of $\cM_{g,n}^r$, cf. \cite[Section~4]{Per1}, namely the locus where $C$ has an $A_{2h}$-singularity.

The following proposition will be extensively used in \Cref{sec:Theta-completeness} to prove $\Theta$-completeness of $\cU_{g,n}^r$.

\begin{proposition}[{\cite[Proposition~3.12, 3.13]{GMSArI}}]\label{prop:even-crimping}
    Given $g,n$ nonnegative integers and $l\geq 2$, we have that
    $$ \cM_{g,n,[l]}^r \simeq \cM_{g,n+1}^r \times [\bA^1/\bG_m]$$ if $2g-2+n\geq 0$. If $g=0$ and $n=1$, we have
    $$ \cM_{0,1,[l]}^r \simeq \cB \bG_m$$ for any $l\geq 2$. If $g=n=0$, then $\cM_{g,n,[l]}^r$ is isomorphic to $\cB(\bG_m \ltimes \bG_a)$ if $l\geq 3$, whereas for $l=2$ it is empty. Moreover, the morphism $n: \cA_{2h} \rightarrow \cM_{g-h,n,[2h]}^r$ is affine. 
\end{proposition}

\begin{remark}\label{rem:sprout-proj-line}
   \Cref{prop:even-crimping} warns us that the pointed partial normalization of an $A_r$-stable curve at an $A$-singularity is not $A_r$-stable, in contrast with the nodal case. For instance, we can have an irreducible rational curve $(\Gamma,p)$, attached to a smooth curve in a node $p$, with an even $A$-singularity $q$ on $\Gamma$. When we normalize, the component $(\widetilde{\Gamma},p,q)$ is not stable anymore, only prestable. This is taken into account by adding the $[\bA^1/\bG_m]$. The generic point of $[\bA^1/\bG_m]$ corresponds to the case where there is no unstable component, thus the point $p$ will be pinched to create the singularity directly in the smooth curve. The closed point corresponds to the case where we pinch an unstable component, which has in fact a $\bG_m$ as automorphism group, making it stable.
\end{remark}

\subsubsection*{Odd $A_r$-singularities} Let $C$ be a curve, over an algebraically closed field $k$, with an $A_{2h+1}$-singularity $p$. We have a similar diagram to diagram \Ref{eq:even-pushout}:
$$
\begin{tikzcd}
\spec D_{h}\bigsqcup\spec D_h \arrow[d, "o"] \arrow[r, hook] & \widetilde{C} \arrow[d, "\nu"] \\
\spec D_h \arrow[r, hook]                   & C                             
\end{tikzcd};
$$
where we used the notion introduced in the even case. The diagram is again both a push out and a pullback. To construct $C$ from $\spec D_{h} \bigsqcup\spec D_h \subset \widetilde{C}$, we need to give a finite \'etale extension $q_h:D_h \hookrightarrow D_h\times D_h$, or equivalently an automorphism of $D_h$. This is the same as giving a polynomial $q(t) \in k[t]/(t^{h})$ such that $q(0) \neq 0$: the morphism $o$ is determined by the association $t\mapsto tq(t)$. The polynomial $q(t)$ constitutes the datum needed to \emph{glue} the infinitesimal thickenings of the points $\widetilde{p}_1$ and $\widetilde{p}_2$ in $\widetilde{C}$ to recover $C$. We will call this the \emph{crimping} datum of the odd singularity. Similarly to the even case, we have a natural injection $\Aut(\nu)^{\circ}:\Aut(C,p)^{\circ} \hookrightarrow \Aut(\widetilde{C},\widetilde{p}_1, \widetilde{p}_2)^{\circ}$, where $\Aut(\widetilde{C},\widetilde{p}_1, \widetilde{p}_2)^{\circ}$ act naturally on $\spec D_{h}\bigsqcup\spec D_h$.

We can again globalize this picture using the partial pointed normalization following \cite[Proposition~3.20]{GMSArI}. Let $\cA_{2h-1}$ be the moduli stack parametrizing tuples $(C,p_1,\dots,p_n,q)$ where $(C,p_1,\dots,p_n)$ is a $n$-pointed $A_r$-stable curve of genus $g$ and $q$ is an $A_{2h-1}$-singularity of $C$. Similarly to the nodal case, $\cA_{2h-1}$ is the disjoint union of several connected components, namely $\cA_{2h-1}^{\rm ns}$ and $\cA_{2h-1}^{i,S}$ for $0\leq i\leq (g-m+1)/2$ and $S\subset \{1,2,\dots,n\}$ accordingly to the numerics of the connected components of the curve after partial normalization at $p$, cf. discussion after \cite[Remark~3.18]{GMSArI}.

We start with the separating case. Given $0\leq i\leq (g-m+1)/2$ and $S\subset \{1,2,\dots,n\}$ with $s:=|S|$, there exists a diagram
\begin{equation}
    \label{eq:crimping-odd-sep}
    \begin{tikzcd}
        {\cI_{2h-1}^{i,S}} \arrow[d, "c_{2h-1}"] \arrow[r, "{F^{i,S}}"] & {\cA_{2h-1}^{i,S}} \arrow[rd, "\pi"] &               \\
        {\cM_{i,s,[h]}^r \times \cM_{g-h-i+1, n-s,[h]}^r }                                   &                                      & {\cM_{g,n}^r}
    \end{tikzcd}
\end{equation}
where the stack $\cI_{2h-1}^{i,S}$ parametrizes the pointed partial normalization of $C$ at $q$ together with the gluing datum at $q$, that is a polynomial $q(t)$ defining an automorphism of $D_h$ as specified above, cf. \cite[Remark~3.19]{GMSArI}; moreover
\begin{itemize}
    \item the morphism $F^{i,S}$ glues back the pointed partial normalization of $C$ using the crimping datum to get the $A_{2h-1}$-singularity $q$;
    \item the morphism $c_{2h-1}$ forgets the crimping datum;
    \item the morphism $\pi$ forgets the equisingular section $q$.
\end{itemize}
The difference with the even case is that, since the pointed partial normalization at $q$ acquires two new pointed points, we may be able to exchange them without changing the singular curve $C$, thus $F^{i,S}$ maybe not be an isomorphism, but only a $2:1$-cover.
For the non-separating case $\cA_{2h-1}^{\rm ns}$, we have a similar diagram
\begin{equation}
    \label{eq:crimping-odd-ns}
    \begin{tikzcd}
    {\cI_{2h-1}^{\rm ns}} \arrow[d, "c_{2h-1}"] \arrow[r, "{F^{\rm ns}}"] & {\cA_{2h-1}^{\rm ns}} \arrow[rd, "\pi"] &               \\
    {\cM_{g-h,n,2[h]}^r}                                   &                                      & {\cM_{g,n}^r}
\end{tikzcd}
\end{equation}

where the stack $\cM_{g-h,n,2[h]}^r$ parametrizes $A_r$-prestable $n+2$-pointed curves $(C,p_1,\dots,p_n,q_1, q_2)$ such that $\omega_C(p_1+\dots+p_n+hq_1 + hq_2)$ is ample, as defined in \cite[Definition~3.16]{GMSArI} (the factor $hq_1 + hq_2$ in the line bundle is due to \Cref{rem:genus-count}), and $\cI_{2h-1}^{\rm ns}$ parametrizes the pointed partial normalization of $C$ at $q$ together with the gluing datum at $q$, similarly to the separating case. Furthermore, the maps are:
\begin{itemize}
    \item the morphism $F^{i,S}$ glues back the pointed partial normalization of $C$ using the crimping datum to get the $A_{2h-1}$-singularity $q$;
    \item the morphism $c_{2h-1}$ forgets the crimping datum;
    \item the morphism $\pi$ forgets the equisingular section $q$.
\end{itemize}

\begin{proposition}[{\cite[Proposition~3.17, 3.20, 3.21]{GMSArI}}]
\label{prop:odd-crimping-separating}
\label{prop:odd-crimping-non-separating}
Let $S\subset \{1,2,\dots,n\}$ and denote by $s$ its cardinality. With the notation of \Cref{eq:crimping-odd-sep,eq:crimping-odd-ns} we have:
\begin{itemize}
    \item if $2i \neq g-h+1$ or $n\neq 0$, the morphism $F^{i,S}$ is an isomorphism;
    \item if $2i=g-h+1$ and $n=0$ (so $S=\emptyset$) the morphism $F^{i,S}$ is finite \'etale of degree $2$;
    \item the morphism $F^{\rm ns}$ is finite \'etale of degree $2$;
    \item the morphisms $c_{2h-1}$ are affine.
\end{itemize}
Finally, for $l\geq 2$, we have
$$\cM_{g,n,2[l]}^r \simeq \cM_{g,n+2}^r \times [\bA^1/\bG_m] \times [\bA^1/\bG_m],$$
when $2g-1+n\geq 0$. If $g=n=0$, then $\cM_{0,0,2[l]}^r$ is isomorphic to $[\bA^1/\bG_m^2]$. 
\end{proposition}

As explained in \Cref{rem:sprout-proj-line} for the even case, the two copies of $[\bA^1/\Gm]$ in the stack of pointed partial normalizations account for the possibility of having unstable components from both the points we are gluing together to get the odd singularity. 

\subsection{Hyperelliptic \texorpdfstring{$A_r$}{A\_r}-stable curves}\label{sub:hyper-A-stable}
In this section we will introduce (honestly) hyperelliptic $A_r$-stable curves. These are central in the study of isotrivial degenerations in the stack $\cM_{g,n}^r$, as will be explained in \Cref{sub:def-theory-isot-deg}.

\begin{definition}[Hyperelliptic curve]
    A \emph{hyperelliptic $n$-pointed curve} is a tuple $(C,p_1,\dots,p_n,\sigma)$ where $(C,p_1,\dots,p_n)$ is an $n$-pointed curve and $\sigma \in \Aut(C)$ is an automorphism of order $2$ (called the \emph{hyperelliptic involution}), such that:
    \begin{itemize}
        \item the scheme of fixed points of $\sigma$ is finite;
        \item the geometric quotient $Z:=C/\sigma$ is a nodal curve of genus $0$.
    \end{itemize}
    We say that a (possibly singular) point $q \in C$ is called a \emph{Weierstrass point} if it is fixed by $\sigma$. If $Z$ is irreducible, then we say that $C$ is an $n$-pointed \emph{honestly hyperelliptic} $A_r$-stable curve.
\end{definition}

We recall some classifying stacks of hyperelliptic curves and their description, see \cite{GMSArI, Per2}.
\begin{defprop}
    We have natural inclusions
    \[
    \cH_{g,n}^{r,\circ} \subset \cH_{g,n}^r \hookrightarrow \cM_{g,n}^r
    \]
    where the first is an open dense immersion and the second is a closed immersion, and
    \begin{itemize}
        \item $\cH_{g,n}^r$ is the moduli stack parametrizing $n$-pointed hyperelliptic $A_r$-stable curves;
        \item $\cH_{g,n}^{r,\circ}$ is the moduli stack parametrizing $n$-pointed honestly hyperelliptic $A_r$-stable curves. 
    \end{itemize}
    Furthermore, the locus of smooth hyperelliptic curves is a dense open in $\cH_{g,n}^{r,\circ}$, and hence also in \(\cH_{g,n}^{r}\). Finally, the locus of $1$-pointed honestly hyperelliptic curves whose pointed point is Weierstrass is closed, and it is denoted by
    \[
    \cH_{g,w}^{r,\circ} \hookrightarrow \cH_{g,1}^{r,\circ} .
    \]
    We denote its complement by $\cH_{g,g_1^2}^{r,\circ} \coloneq \cH_{g,1}^{r,\circ} \setminus \cH_{g,w}^{r,\circ}$, this stack parametrize honestly hyperelliptic curves together with two distinct pointed smooth points exchanged by the hyperelliptic involution. Indeed, if the pointed point is not Weierstrass, then its orbit under the involution contains exactly one more point.
\end{defprop}

\begin{remark}
    An honestly hyperelliptic curve can be identified with the branching divisor of length $2g+2$ in $\bP^1$ associated with the cyclic cover of degree $2$, as described in \cite{ArVis}. In this correspondence, a point of length $h$ in this divisor corresponds to an $A_{h-1}$-singularity in the honestly hyperelliptic curve.
\end{remark}
Thanks to \cite[Proposition~3.47]{GMSArI}, we have the following explicit description.
\begin{proposition}\label{prop:w-global-descr} \label{prop:g12-global-descr}
    If $r\geq 2g$, then
    \[
    \cH_{g,w}^{r,\circ} \simeq [\bA^{2g-1}/\Gm] \qquad \cH_{g,g_1^2}^{r+1,\circ} \simeq [\bA^{2g+1}/\Gm],
    \]
    where, in both cases, $\Gm$ acts on the affine space with positive weights. In particular, both stack have the point as good moduli space.
\end{proposition}

The unique point in $\cH_{g,w}^{r,\circ}$ (resp. $\cH_{g,g_1^2}^{r+1,\circ}$) with positive dimensional stabilizer group corresponds to the even (resp. odd) atom that will be defined in the next section. This is obtained as a cyclic cover of degree $2$ of $\bP^1$ with the branching divisor of length $1$ at $0$ and $2g+1$ at $\infty$ (resp. branching divisor of length $2g+2$ at $\infty$).

Finally, we omit the case $n=0$, which is discussed in \cite{GMSArI} (cf. \cite[Theorem 3.44]{GMSArI}). The analysis of this case was used in \cite{GMSArII} to define $\cU_{g}^r$, leading to the introduction of \Cref{def:self-attached} below, but it is not needed for anything else in the this paper.

\subsection{Stabilizers of \texorpdfstring{$\cM_{g,n}^r$}{M\_g,n\^r}}\label{sub:pointwise geometry}
We characterize here the connected components of the automorphism groups of $A$-stable curves, recalling the necessary notation, cf. \cite[Sections~4.1, 4.2]{GMSArI}.

We start defining atoms, analogously to what was done in \cite{AlpFedSmyWyck}.
\begin{definition}[Atoms]
\label{def:atom}
Given $h \geq 1$, consider the following push-out diagrams:
\[
\begin{tikzcd}
    \spec k[t]/(t^{2h}) \arrow[d, "t \mapsto t^2"] \arrow[r, hook, "\iota_{2h}"] & \bP^1 \arrow[d, "\nu"] \\
    \spec k[t]/(t^{h}) \arrow[r, hook]                   & C^{(2h)}
\end{tikzcd}
\qquad
\begin{tikzcd}
    \spec k[t]/(t^{h+1})\bigsqcup\spec k[t]/(t^{h+1}) \arrow[d, "\Id \sqcup \Id"] \arrow[r, hook, "\iota_{h+1}"] & \bP^1 \bigsqcup \bP^1 \arrow[d, "{\nu_1,\nu_2}"] \\
    \spec k[t]/(t^{h+1}) \arrow[r, hook]                   & C^{(2h+1)}                      
\end{tikzcd};
\]
where $\iota_{2h}, \iota_{h+1}$ are given by the closed embeddings provided by the thickening of $\infty$, and $\nu_1, \nu_2$ is the map in the diagram restricted to the two components. We call $(C^{(2h+1)}, \nu(0))$ the $1$-pointed \emph{even atom} of genus $h$, and we call $(C^{(2h+1)}, \nu_1(0), \nu_2(0))$ the $2$-pointed \emph{odd atom} of genus $h$.
\end{definition}

\begin{remark}
    Both in the even and odd cases, we can similarly define a $1$-pointed atom or a $0$-pointed atom; see \cite[Section 4.1]{GMSArI}.
\end{remark}

\begin{remark}
    \label{rmk:motivation-hyp-sing}
    Even and odd pointed atoms have automorphism groups isomorphic to $\Gm$. Furthermore, if we carry out a construction as in \Cref{def:atom} with arbitrary crimping datum, the curve has a positive dimensional automorphism group if and only if it is isomorphic to an atom. This is also equivalent to requiring that the curve is honestly hyperelliptic, , cf. \cite[Lemma~4.6]{GMSArI}. In the $0$-pointed case, the situation is a bit more subtle: see \cite[Remark~4.7]{GMSArI}.
\end{remark}

\begin{figure}[H]
    \centering
    \begin{minipage}{0.45\textwidth}
        \centering
        \includegraphics[width=0.85\textwidth]{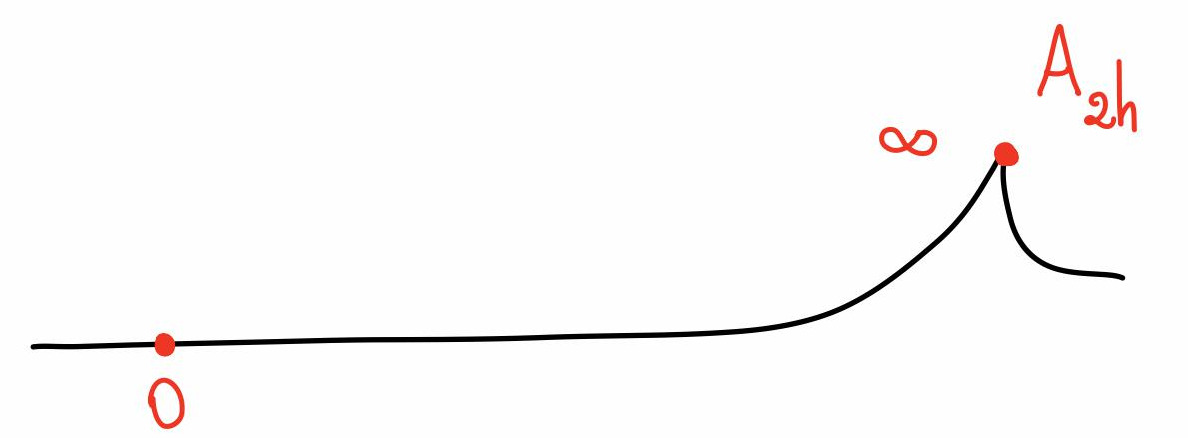}
        \caption{Even atom}
        \label{fig:even-atom}
    \end{minipage}
    \begin{minipage}{0.5\textwidth}
        \centering
        \includegraphics[width=0.7\textwidth]{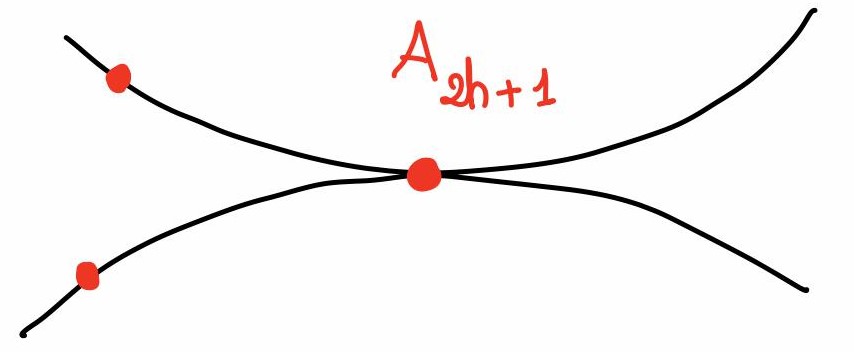}
        \caption{Odd atom}
        \label{fig:odd-atom}
    \end{minipage}
\end{figure}

\begin{definition}\label{def:hyp-even-sing}
    Let $(C,p_1,\dots,p_n)$ be an $A_r$-stable curve and $m\geq 2$. We say that an $A_m$-singularity $p \in C(k)$ is \emph{hyperelliptic} if there exists a cocharacter $\Gm \rightarrow \Aut(C,p_1,\dots,p_n)^{\circ}$ such that $\Gm$ acts non-trivially on $T_p C$.
\end{definition}

Singularities on atoms are hyperelliptic, and \Cref{rmk:motivation-hyp-sing} provide motivation for such a name. With the aim of classifying all curves with positive dimensional stabilizers, we recall \cite[Definition 4.17 ]{GMSArI}, that is an immediate generalization of \cite[Def.~6.1]{hassett2013log}.

\begin{definition}[Rosaries]
     A $2$-pointed \emph{rosary} is a $2$-pointed curve $(C, p_1, p_2)$ which only has odd $A$-singularities and whose pointed normalization is a disjoint union of $2$-pointed components $(\bP^1, 0, \infty)$. We define $0$-pointed and $1$-pointed \emph{rosaries} by forgetting one or both the markings in a $2$-pointed rosary.

     We say that $(C, p_1, p_2)$ is a $2$-pointed \emph{rosary of hyperelliptic $A$-singularities} if every singularity of $C$ is hyperelliptic. We define the \emph{length} of the rosary to be the number of irreducible components of $C$.

    An $A_r$-stable curve $C$ is said to be a \emph{closed rosary} if there exists a worse-than-nodal odd $A$-singularity $p$ such that the pointed partial normalization of $C$ at $p$ is a $2$-pointed rosary of hyperelliptic $A$-singularities.s
\end{definition}

The following is a consequence of \cite[Lemma~3.37]{GMSArI}.
\begin{remark}
    There exists an unique $2$-pointed rosary of hyperelliptic $A$-singularities, once the type of the singularities and their order in the chain is provided.
\end{remark}

\begin{figure}[H]
        \centering
        \includegraphics[width=0.7\textwidth]{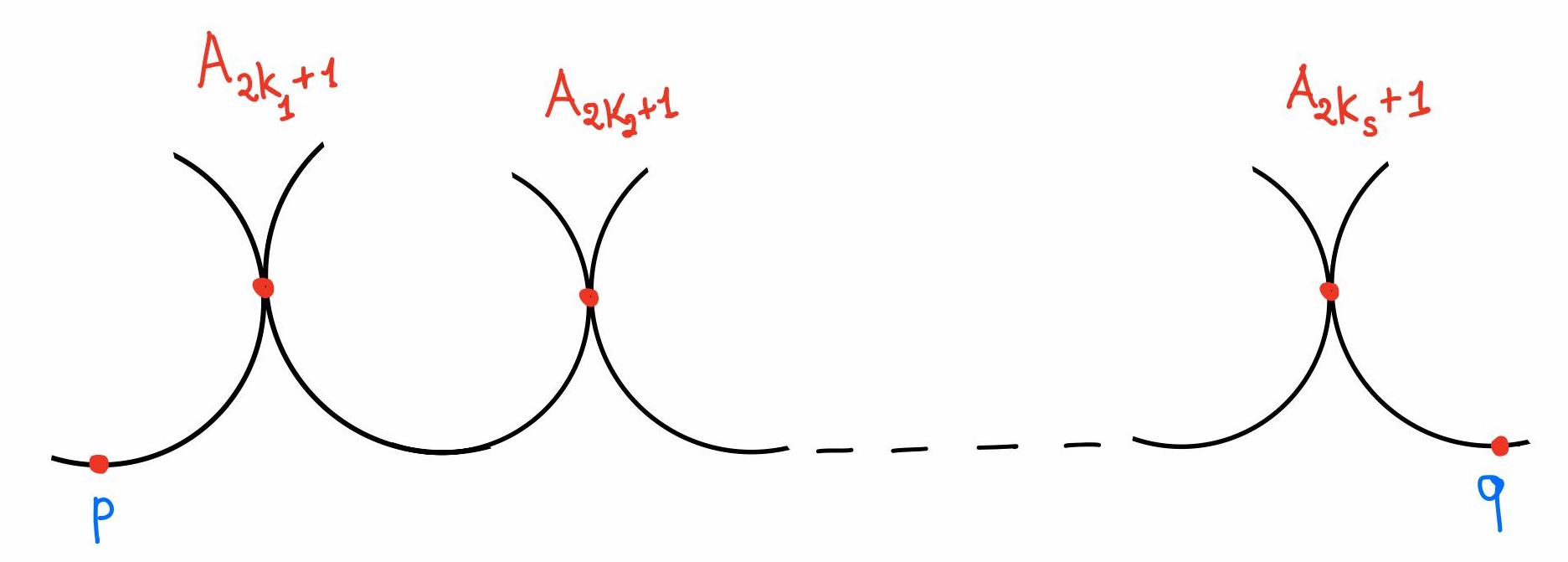}
        \label{fig:attached-rosary}
        \caption{Example of a $2$-pointed rosary of $A$-singularities}
\end{figure}

\begin{definition}[Attached Rosaries]\label{def:attached-rosaries}
We say that a subcurve $\Gamma\subset (C,\{p_i\}_{i=1}^n)$ is an \emph{$A_{d_1}/A_{d_2}$-attached rosary of length $\ell$} if there exists a finite morphism
\[
\gamma \colon (R,r_1,r_2) \longrightarrow (C,\{p_i\}_{i=1}^n)
\]
that is an open immersion restricted to $R \setminus \{r_1, r_2\}$ and such that
\begin{enumerate}
    \item\(\gamma(R)=\Gamma\) and \(\gamma^{-1}(\{p_i\}_{i=1}^n)\subset \{r_1,r_2\}\);
  \item $(R,r_1,r_2)$ is a $2$-pointed rosary of length $\ell$;
  \item for $j=1,2$, $\gamma(r_j)$ is an $A_{d_j}$-singularity of $C$, or $d_j=0$ and $\gamma(r_j)$ is a marked point of $(C,\{p_i\}_{i=1}^n)$. 
\end{enumerate}

Similarly, we say that $(C,\{p_i\}_{i=1}^n)$ has an \emph{$A_d$-attached rosary of length $\ell$} if there exists a finite morphism 
\[
\gamma \colon (R,r_1) \longrightarrow (C,\{p_i\}_{i=1}^n)
\]
that is a open immersion restricted to $R \setminus \{r_1\}$ and such that
\begin{enumerate}
  \item\(\gamma(R)=\Gamma\) and \(\gamma^{-1}(\{p_i\}_{i=1}^n)\subset \{r_1\}\);
  \item $(R,r_1)$ is a $1$-pointed rosary of length $\ell$;
  \item $\gamma(r_1)$ is an $A_{d}$-singularity of $C$, or if $d=0$ we allow $\gamma(r_1)$ to be a marked point of $(C,\{p_i\}_{i=1}^n)$.
\end{enumerate}
Moreover, if $\Gamma$ contains an hyperelliptic singularity in $C$ (or equivalently all singularities lying in $\Gamma$ are hyperelliptic in $C$), then we say that $\Gamma$ is an attached rosary of hyperelliptic $A$-singularities.
\end{definition}

If we do not want to specify the number of attachments, we will just say that $\Gamma$ is an attached rosary.

\begin{remark}
    It follows easily $(R,r_1,r_2)$ is a connected component of the pointed partial normalization of $(C,\{p_i\})$ at $\gamma(r_1)$ and $\gamma(r_2)$. Similarly, \((R,r_1)\) is a connected component of the partial normalization of \(C\) in \(\gamma(r_1)\).
\end{remark}

\begin{remark}
Notice that
    \begin{itemize}
        \item if $\Gamma\subset C$ is an $A_{k_1}/A_{k_2}$-attached rosary of hyperelliptic $A$-singularities with $k_1$ and $k_2$ even, then $C=\Gamma$;
        \item the $1$-pointed even atom of genus $h$ is an $A_0/A_{2h}$-attached rosary of hyperelliptic $A$-singularities of length $1$;
        \item the $2$-pointed odd atom of genus $h$ is a $2$-pointed rosary of hyperelliptic $A$-singularities of length $2$;
        \item for any $A_{2h+1}$-singularity in a closed rosary $C$, then $C$ itself is an $A_{2h+1}/A_{2h+1}$-attached rosary. 
    \end{itemize}
\end{remark}

We are finally ready to describe the subcurves that contributes to the dimension of the automorphism group of an $A_r$-stable curve.
\begin{proposition}[{\cite[Proposition~4.23]{GMSArI}}]\label{prop:stab-no-out}
    Let $(C,p_1,\dots,p_n)$ be an $n$-pointed $A_r$-stable curve
    of genus $g$ with \textbf{no outer nodes} and $r\leq 2g$. Then $\CAut(C,p_1,\dots,p_n)$ is either trivial or $\bG_m$. Moreover, if $\CAut(C,p_1,\dots,p_n)\simeq \bG_m$, then $n\leq 2$ and either
    \begin{itemize}
        \item[i)] $(C,p_1,\dots,p_n)$ is a $0$-pointed rosary of hyperelliptic $A$-singularities or it has an attached rosary of hyperelliptic singularities, where the attaching points are either markings or even $A$-type singularities;
        \item[ii)] $n=0$ and $C$ is a closed rosary of hyperelliptic singularities of even length;
        \item[iii)] $n=0$ and $C$ is irreducible of geometric genus $0$ with either one or two hyperelliptic even $A$-singularities.
    \end{itemize}
\end{proposition}

Notice that $(iii)$ is actually a special case of $(i)$ where the attached rosary has length $1$.

We can now classify automorphism groups of $A$-stable curves. A key observation is that performing a pointed partial normalization on a node $q$ of a curve $(C,p_1,\dots,p_n)$ does not change the connected component to the identity of the automorphism group.

\begin{proposition}[{\cite[Corollary~4.26]{GMSArI}}]\label{prop:gm-decomp-aut}
    Let $(C,p_1,\dots,p_n)$ be an $n$-pointed $A_r$-stable curve and suppose $r \leq 2g$ or $n \neq 0$. Let $\ell$ be the number of attached rosaries of hyperelliptic $A$-singularities that are maximal by subcurve inclusion, then
    \[
    \Aut(C,p_1,\dots,p_n)^{\circ} \simeq \Gm^{\ell}.
    \]
   Such maximal attached rosaries of hyperelliptic $A$-singularities are attached by either nodes, marked points, or even $A$-type singularities.
\end{proposition}

\begin{corollary}
    Assume $r \leq 2g$ or $n \neq 0$, then the automorphism group of an $A_r$-stable curve is an extension of a finite \'etale group by a torus.
\end{corollary}

If $r=2g+1$ and $n=0$, then the automorphism group may be non-reductive, see for instance \cite[Proposition 4.20]{GMSArI}. Since closed points of stacks with good moduli spaces have reductive stabilizers, this forces us remove the curves in condition \((e_r)\) of \Cref{def:admin}.

\subsection{Deformation Theory and Isotrivial Degenerations}\label{sub:def-theory-isot-deg}
In this section, we recall results from \cite[Section~4.3, 4.4]{GMSArI}. This will provide yet another strong connection between $A$-singularities and honestly hyperelliptic curves. 

We start recalling the following notation for $\Gm$-representations.

\begin{definition}\label{def:multi-rep-notation}
    Let $V$ be a $\bG_m$-representation. We denote by $V^>$ (respectively $V^{\geq}$, $V^<$, $V^{\leq}$) the subrepresentation of $V$ defined as the sum of the irreducible subrepresentation of $V$ with positive (respectively non negative, negative and non positive) weights. We denote by $V^0$ the subspace of $\bG_m$-invariant vectors inside $V$.
\end{definition}

Let $(C, q)$ be a $1$-pointed even atom of genus $h$, and denote with $p \in C$ the $A_{2h}$-singularity, \cite[Proposition~4.31]{GMSArI} provides the following description of the tangent space at $(C, q)$ of $\cM_{h, 2}^r$
\[
[\Def_{(C,q)} / \Aut(C,q) ] \simeq [ (T^1_p \oplus {\rm Cr}_p) / \Gm]
\]
where $T^1_p$ is the first order deformation space of the singularity $p$, ${\rm Cr}_p$ is its \emph{crimping space} and $\Aut(C,q) \simeq \Gm$ act with opposite signs on the two addends. See discussion after \cite[Remark~4.33]{GMSArI} for the definition of ${\rm Cr}_p$. It is a vector space of dimension $h-1$, and it parametrize deformation of the crimping datum. Moreover, it coincides with the tangent space of $(C,q)$ as a point in the fiber of the map $c_{2h}$.

The opposing signs forces any isotrivial degeneration with special point $(C,q)$, to have generic point lying in either in $T_p^1\oplus 0$ or in $0\oplus {\rm Cr}_p$. Furthermore, thanks to \cite[Proposition~4.29]{GMSArI}, we have an identification $T_{[C, q]} \cH_{h,w}^{2h,\circ} \simeq T^1_p \oplus 0$. A similar decomposition holds for the case of an odd atom, cf. \cite[Remark~4.32]{GMSArI}. This is the reason why, when we smooth the $A$-singularity $p$ along an isotrivial degeneration, we get a subcruve of the generic fiber that lies in the stack $\cH_{h,w}^{2h,\circ}$ (or $\cH_{h,1}^{2h,\circ}$ in the odd case), i.e. it is a cyclic cover of $\bP^1$ of degree $2$ with a smooth Weierstrass marking.

The case of rosaries is a mild generalization. Let $(C, p_1, p_2)$ a rosary of hyperelliptic $A$-singularities of length $3$ (cf. \cite[Example~4.34]{GMSArI}), and denote $q_1, q_2 \in C$ respectively the singularities of type $A_{2h_1+1}$ and $A_{2h_2+1}$. We have a decomposition
$$[\Def_{(C, p_1, p_2)}/ \Aut(C, p_1, p_2)] = [(T^1_{q_1}\oplus T^1_{q_2}\oplus {\rm Cr}_{q_1}\oplus {\rm Cr}_{q_2})/\Gm].$$
By a direct analysis of the $\Gm = \Aut^{\circ}(C, p_1, p_2)$ action, we have (up to swapping signs)
$$ (\Def_C)^> =T^1_{q_1}\oplus{\rm Cr}_{q_2} \quad \quad (\Def_C)^<=T^1_{q_2}\oplus {\rm Cr}_{q_1},$$
where again ${\rm Cr}_{q_i}$ is the \emph{crimping space} of the singularity $q_i$, that is a vector space of dimension $h$ for an $A_{2h+1}$ singularity, and again can be identified with the tangent space of $(C, p_1, p_2)$ as a point in the fiber of the map $c_{2h+1}$.

By a similar argument as above, if the isotrivial degeneration smooths one of the two singularity, say that $A_{2h_2+1}$-singularity, then the other one needs to be preserved (with a possibly different crimping datum) in the generic fiber. Furthermore, the smoothing of such a singularity gives an honestly hyperelliptic curve of genus $h_2$ on the special fiber.

\begin{figure}[H]
    \caption{Isotrivial degeneration of a rosary of length $3$}
    \centering
    \includegraphics[width=0.8\textwidth]{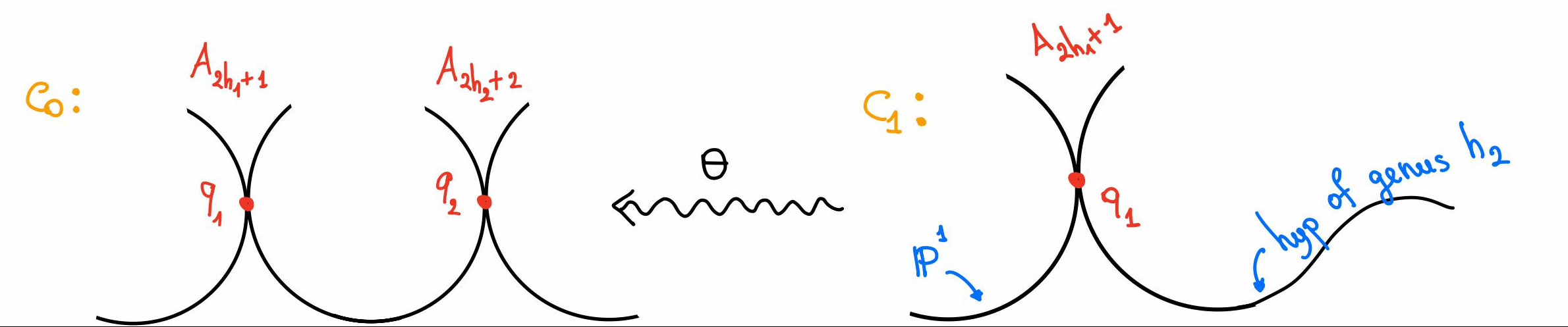}
    \label{fig:deg-hyp-chain}
\end{figure} 

The same alternating strategy works if the length of the chain is greater than $3$, as used in the proof of \cite[Proposition~4.38]{GMSArI}.
\begin{remark}\label{rem:alternating-def}
    The discussion above implies that any isotrivial degeneration cannot deform two adjacent $A$-singularities. If one is deformed, then the ones adjacent to it have to be preserved, and the curve between them is honestly hyperelliptic. 
\end{remark}

We recall now \cite[Definition~4.36 and 4.37]{GMSArI}.

\begin{definition}[Hyperelliptic tails and bridges]\label{def:tails and bridges}
Let $(C,p_1,\dots,p_n)$ be an $n$-pointed $A$-prestable curve over an algebraically closed field $k$, and let $\Gamma\subset C$ be a connected subcurve.
    \begin{itemize}
        \item we say that $\Gamma$ is an $A_{2k+1}$-attached hyperelliptic tail if $\Gamma$ is a hyperelliptic curve of positive genus, $P_{\Gamma}=\emptyset$, and $I_{\Gamma}$ consists of a single $A_{2k+1}$-singularity on $C$ which corresponds to a smooth Weierstrass point on $\Gamma$ (i.e., a point fixed by the hyperelliptic involution of $\Gamma$); we say that it is $A_0$-attached if $I_{\Gamma}=\emptyset$ (thus $\Gamma=C$) and $P_{\Gamma}$ consists of a single point (thus $n=1$);

        \item  we say that $\Gamma$ is an $A_{2h+1}/A_{2k+1}$-attached hyperelliptic bridge if $\Gamma$ is a hyperelliptic curve of positive genus, $P_{\Gamma}=\emptyset$, and $I_{\Gamma}$ consists of an $A_{2h+1}$-singularity and an $A_{2k+1}$-singularity on $C$ which correspond to two smooth points on $\Gamma$ exchanged by the involution.  
    \end{itemize}
\end{definition}

Similarly to rosaries, we need to define the notion of $2$-pointed hyperelliptic chains.
\begin{definition}[Hyperelliptic chains]\label{def:hyp-chains}
We say that $(\Gamma,p_1,p_2)$ is a $2$-pointed \emph{hyperelliptic chain} if there exists an ordered collection of $2$-pointed hyperelliptic curves $\{(C_i, q_i, q_i')\}_{i=1}^{n}$ where \(q_i\) and \(q_i'\) are exchanged by the hyperelliptic involution of \(C_i\) and positive integers $\{k_i\}_{i=1}^{n-1}\}$, such that $(\Gamma,p_1,p_2)$ is obtained by gluing $q'_i$ and $q_{i+1}$ along an $A_{2k_i+1}$-singularity as explained in \Cref{sub:crimping-space-a-sing}, for $1\leq i\leq n-1$. Along this gluing $p_1, p_2$ corresponds respectively to $q_1, q_n '$. We say that the hyperelliptic chain $(\Gamma,p_1,p_2)$ has \emph{genus bounded by $g$} if every subcurve that is a hyperelliptic bridge has genus \textbf{strictly less} than $g$. Moreover, the number of $2$-pointed hyperelliptic bridges is called the \emph{length} of $\Gamma$. Furthermore:
\begin{itemize}
    \item If the attached bridges are honestly hyperelliptic, we will say that $(\Gamma,p_1,p_2)$ is a \emph{chain of honestly hyperelliptic curves}. The same definition can be made for $1$-pointed or $0$-pointed chains.
    \item We say that $C$ is a \emph{closed chain of hyperelliptic curves} of genus bounded by $g$ if there exists an $A_{2k+1}$-singularity with $k\geq 1$ such that the (pointed) normalization $(\widetilde{C},p_1,p_2)$ is a $2$-pointed chain of hyperelliptic curves of genus bounded by $g$.
\end{itemize}
\end{definition}

\begin{definition}[Attached hyperelliptic chains]
\label{def:attached-hyp-chain}
   We say that a subcurve $\Gamma \subset (C,\{p_i\}_{i=1}^n)$ is an \emph{$A_{d_1}/A_{d_2}$-attached hyperelliptic chain of genus bounded by $g$ of length $\ell$} if there exists a finite morphism
    \[
    \gamma \colon (H,r_1,r_2) \longrightarrow (C,\{p_i\}_{i=1}^n)
    \]
    such that $\gamma$ restricted to $H\setminus \{r_1,r_2\}$ is an open immersion and 
    \begin{enumerate}
    \item\(\gamma(H)=\Gamma\) and \(\gamma^{-1}(\{p_i\}_{i=1}^n)\subset \{r_1,r_2\}\);
      \item $(\Gamma,r_1,r_2)$ is a $2$-pointed hyperelliptic chain of genus bounded by $g$ of length $\ell$;
      \item for $j=1,2$, $\gamma(r_j)$ is an $A_{d_j}$-singularity of $C$, or if $d_j=0$ we allow $\gamma(r_j)$ to be a marked point of $(C,\{p_i\}_{i=1}^n)$.
    \end{enumerate}
    We define an $A_d$-attached hyperelliptic chain in the obvious way (see \Cref{def:attached-rosaries}). We say that an attached hyperelliptic chain $(\Gamma,r_1,r_2)$ is separating if the curve $C - \gamma(\Gamma)$ is disconnected; otherwise, we say it is non-separating.
\end{definition}

\begin{remark}
   Notice that a rosary of hyperelliptic $A$-singularities of even length, say $2s$, is a chain of honestly hyperelliptic curves, since we can see it as a chain of attached atoms, which are honestly hyperelliptic curves, of length $s$. Furthermore, an hyperelliptic chain of length $1$ is a bridge.
\end{remark}

We are then ready to recall isotrivial degenerations whose central fiber is a $2$-pointed rosary of hyperelliptic $A$-singularities.

\begin{proposition}
    Let $(C_1,p_1^1,p_2^1)$ be a $2$-pointed $A_r$-stable curve. Then $(C_1,p_1^1,p_2^1)$ admits an isotrivial degeneration to a $2$-pointed rosary of hyperelliptic $A$-singularities of even length if and only if either
    \begin{itemize}
        \item[e1)] $(C_1,p_1^1,p_2^1)$ is a $2$-pointed chain of honestly hyperelliptic curves;
        \item[e2)] $C_1$ has an $A_{2h+1}/A_{2k+1}$-attached chain of honestly hyperelliptic curves, which is attached to two rational $1$-pointed smooth curves.
    \end{itemize}
    Moreover, $(C_1,p_1^1,p_2^1)$ admits an isotrivial degeneration to a $2$-pointed rosary of hyperelliptic $A$-singularities of odd length if and only if
    \begin{itemize}
        \item[o)] $C_1$ has a $A_0/A_{2k+1}$-attached chain of honestly hyperelliptic curves attached to a $1$-pointed rational smooth curve at the $A_{2k+1}$-singularity.
    \end{itemize}
    
    Finally, let $C_1$ be an $A_r$-stable curve. Then $C_1$ admits an isotrivial degeneration to a closed rosary of hyperelliptic $A$-singularities if and only if it is a closed chain of hyperelliptic curves.
\end{proposition}

\begin{figure}[H]
    \centering
    \begin{minipage}{0.45\textwidth}
        \caption{}
        \centering
        \includegraphics[width=1\textwidth]{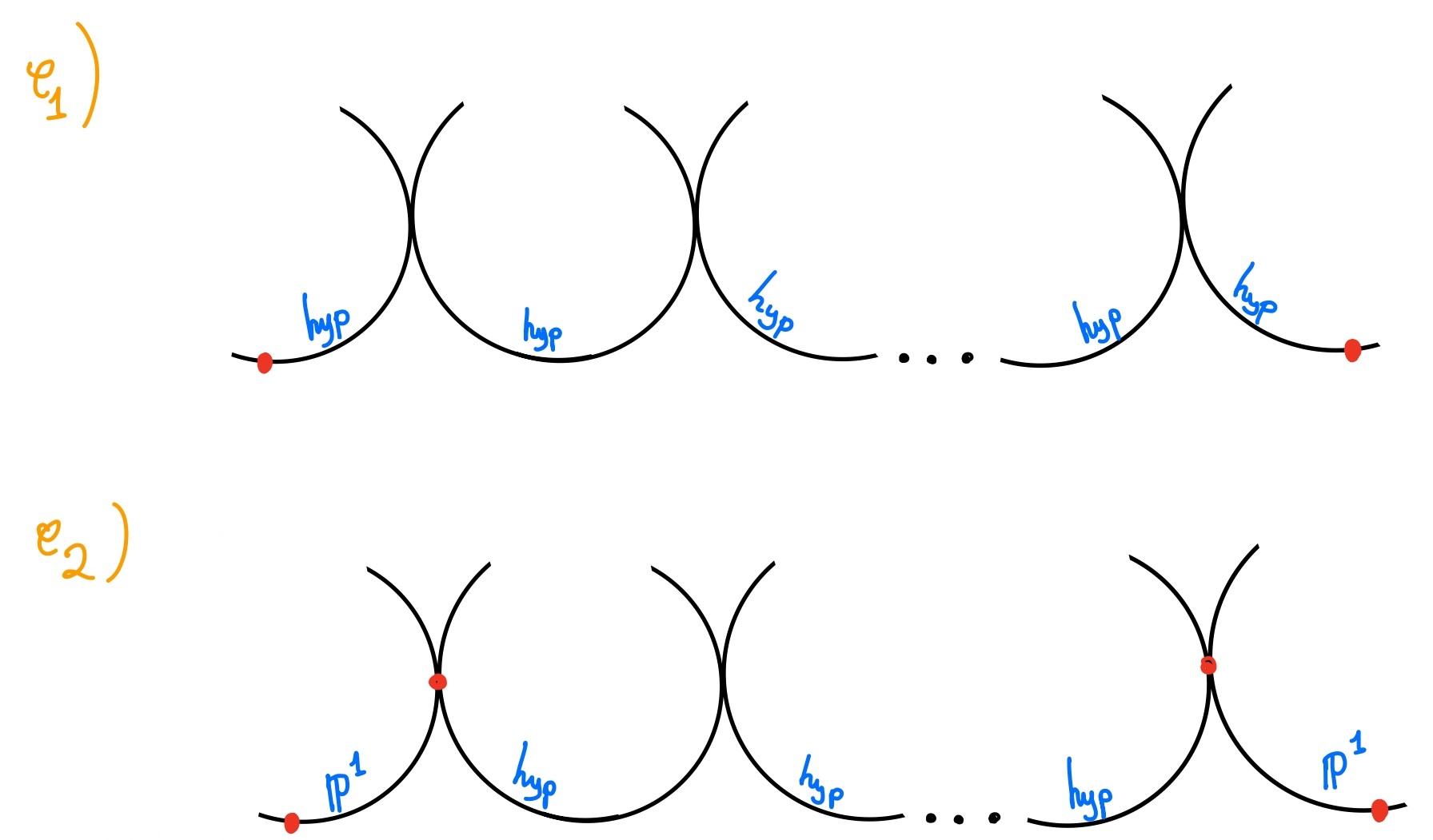}
    \end{minipage}
    \begin{minipage}{0.5\textwidth}
        \caption{}
        \centering
        \includegraphics[width=1\textwidth]{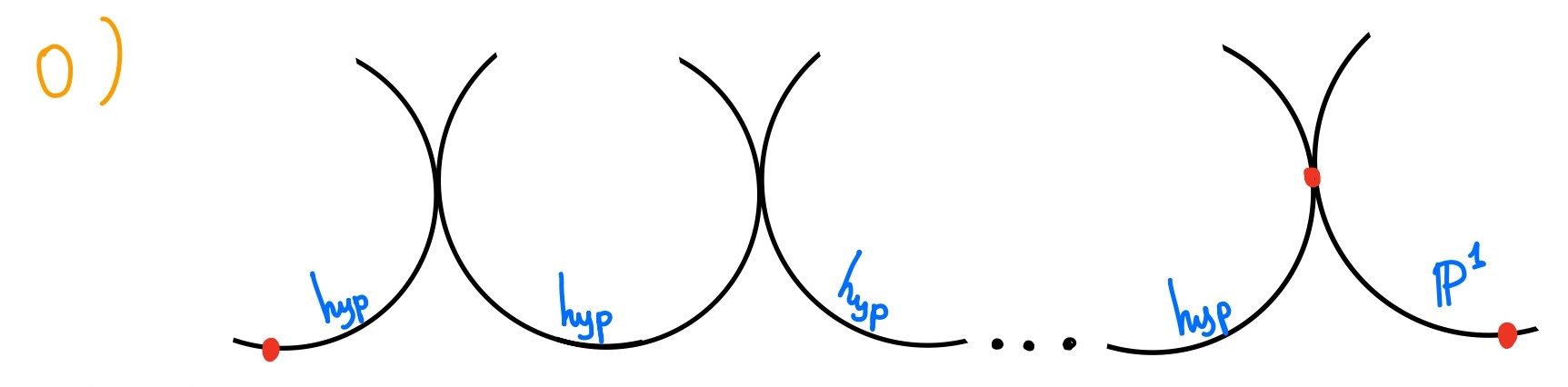}
    \end{minipage}
\end{figure}

For the attached generalization, we have the following result. This follows using the results in Section 4 of \cite{GMSArI}.

\begin{proposition}\label{prop:defor-rational-chain}\label{prop:iso-deg-rosary}\label{prop:iso-deg-chain}
     Let $C$ be an $A$-stable curve of genus $g$ over an algebraically closed field and $\Gamma\subset C$ be an $A_h/A_k$-attached chain of honestly hyperelliptic curves of length \(s\), for $h, k$ odd. We denote by $\widetilde{C}$ the stabilization of the subcurve $C-\Gamma$ and by $\widetilde{p}$ and $\widetilde{q}$ respectively the image of the $A_h$-attachment and $A_k$-attachment under the stabilization morphism. Then there exists a $2$-pointed rosary $(\Gamma_0,p_0,q_0)$ of hyperelliptic $A$-singularities and an  isotrivial degeneration $C_{\Theta}\rightarrow \Theta$ such that the generic fiber of the degeneration is isomorphic to $C$ and the special fiber of the degeneration is isomorphic to $C_0$, where \(C_0\) is obtained by nodally gluing \(\widetilde{C}\) with $\Gamma_0$ via identifying $p_0$ with $\widetilde{p}$ and $q_0$ with $\widetilde{q}$. Moreover, if we set $\overline{\Gamma}_0\coloneq \overline{\Gamma}\times_{\Theta}\cB\Gm$ (where $\overline{\Gamma} \subset C_{\Theta}$ is the closure of $\Gamma$ in the total family), then $\overline{\Gamma}_0 \subset \Gamma_0$ over the central fiber is a closed subset of $C_{0}$ and 
    \begin{itemize}
        \item if $k=h=1$, then $\Gamma_0$ has length $2s$ and $\overline{\Gamma}_0=\Gamma_0$ ;
        \item if $k=1, h>1$, then $\Gamma_0$ has length $2s+1$ and $\Gamma_0 - \overline{\Gamma}_0$ is a $A_1/A_{h}$-attached rosary of length $1$ (i.e. a rational bridge), where the attaching $A_h$-singularity is hyperelliptic in $C_0$;
        \item if $k,h>1$, then $\Gamma_0$ has length $2s+2$ and $\Gamma_0 - \overline{\Gamma}_0$ is the disjoint union of a  $A_1/A_{h}$-attached rosary of length $1$ and  a  $A_k/A_{1}$-attached rosary of length $1$, where the attaching $A_h-$ and $A_k$-singularities are hyperelliptic in $C_0$.
    \end{itemize}
\end{proposition}

\subsection{The stack of admissible curves}\label{sub:admissible}
We recall here the definition of the open substack \(\mathcal{U}_{g,n}^r\subset \mathcal{M}_{g,n}^r\) of \emph{admissible} \(A_r\)-stable curves, which we introduced in \cite[Definition 3.4]{GMSArII}. The focus of this paper is about the existence of a good moduli space for such stacks.

In contrast with the pointed case, the existence of closed points with non-reductive stabilizers in \(\cM_{g,0}^r\) forces us to remove an extra class of curves which is defined as follows.
\begin{definition}[$A_h$-self-attached hyperelliptic curves]\label{def:self-attached}
     We say that a $0$-pointed $A_r$-stable curve $C$ of genus $g$ is an \emph{$A_h$-self-attached hyperelliptic curve} if one of the following is true:
\begin{itemize}
    \item[(1)] $h=2h_0$ and $C$ is obtained from a hyperelliptic $A_r$-prestable $1$-pointed curve $(C_0,p)$,  where $p$ is a Weierstrass point, by pinching $p$ and thus creating an $A_{2h_0}$-singularity; we also include the case where $(C_0,p)$ has genus $0$;
    \item[(2)] $h=2h_0+1$ and $C$ is obtained from a hyperelliptic $A_r$-prestable $2$-pointed curve $(C_0,p_1,p_2)$, where $p_1$ and $p_2$ are exchanged by the hyperelliptic involution, by gluing $p_1$ and $p_2$ and thus creating an $A_{2h_0+1}$-singularity; we also include the case where $(C_0,p_1,p_2)$ has genus $0$;
    \item[(3)] $h=2g+1$ and $C$ is obtained by gluing two $\bP^1$'s along $\infty$ to create an $A_{2g+1}$-singularity.
\end{itemize}
\end{definition}

Since $\cM_{g,n}^r=\cM_{g,n}^{2g+1}$ for every $r\geq 2g+1$ (see Definition/Proposition \ref{defprop:M_g,n^r}), from now on we assume $r\leq 2g+1$. In the paper \cite{GMSArII}, we were able to identify obstructions to the existence of a good moduli space for $\cM_{g,n}^r$ using the classification of isotrivial degenerations of $A_r$-stable curve carried out in \cite{GMSArI} (and briefly explained in \Cref{sub:def-theory-isot-deg}). These obstructions suggested the definition of the following open substack.

\begin{definition}[The stack $\cU_{g,n}^r$ of admissible curves]
\label{def:admin}
Given non-negative integers $g, n, r$ with $r\leq 2g+1$, let $C$ be an $n$-pointed $A_r$-stable curve of genus $g$ over an algebraically closed field $k$. We list the following conditions on $C$:    
    \begin{itemize}
        \item[($t_r$)] $C$ does not contain $A_0$-attached or $A_{2k+1}$-attached hyperelliptic tails of genus $1\leq h<r/2$ for any $k\geq 0$;
        \item[($c_r$)] $C$ does not contain non-separating $A_1/A_1$-attached  hyperelliptic chains of genus bounded by $(r-1)/2$;
        \item[($d_{r,1}$)] if \(r\) is odd, then $C$ does not contain non-separating $A_1/A_r$-attached hyperelliptic chains of genus bounded by  $(r-1)/2$;
        \item[($d_{r,2}$)] if \(r\) is odd, then $C$ does not contain non-separating $A_r/A_r$-attached hyperelliptic chains of genus bounded by  $(r-1)/2$;
        \item[$(e_r)$] $C$ is not an $A_h$-self-attached hyperelliptic curve with $h>g$.
    \end{itemize}
We will often refer to conditions $(d_{r,1})+(d_{r,2})$ as condition $(d_r)$.

If an \(A_r\)-stable curve satisfies conditions $(t_r)$, $(c_r)$, $(d_r)$ and $(e_r)$, we call it an \emph{admissible} curve.
We denote by $\cU_{g,n}^r$ the moduli stack classifying $n$-pointed admissible curves of genus $g$, unless \((g,n)=(1,1)\), in which case we set $\cU_{1,1}^r\coloneq \cM_{1,1}^r(=\cM_{1,1}^2)$ for all $r\geq 2$.
\end{definition}

\begin{remark}[{\cite[Remark 3.7]{GMSArII}}]\label{rem:def-self-attached}
    We note that condition $(e_r)$ only appears for $n=0$ and $r>g$. Moreover, notice that if $C$ has an $A_0$-attached hyperelliptic tail $\Gamma$, it means that $\Gamma=C$, $n=1$, and thus if $C$ does not verify $(t_r)$, then $g<r/2$, which implies $r=2g+1$ (since $r\leq 2g+1$). Furthermore, we should mention that if $(g,n)=(1,1)$, condition $(t_r)$ would imply $\cU_{1,1}^3= \emptyset$, which is a pathology occurring only in this specific case. 
\end{remark}

Before proceding, we recall the following straightforward result (see \cite[Lemma~3.11]{GMSArII}), which will be crucial in the inductive proof of $\mathsf{S}$-completeness.

\begin{lemma}\label{lem:r-implies-r-1}
    Let $C$ be an $n$-pointed $A_r$-stable curve of genus $g$ over an algebraically closed field $k$. Then 
    \begin{itemize}
        \item if $C$ satisfies $(t_r)$, then it satisfies $(t_{r-1})$;
        \item if $C$ satisfies $(c_r)$, then it satisfies $(c_{r-1})$;
        \item if $C$ satisfies $(e_r)$, then it satisfies $(e_{r-1})$.
    \end{itemize}
    Moreover, $(d_r)$ is an empty condition if $r$ is even.
\end{lemma}

We also recall a lemma which will turns out to be useful later (see \cite[Remark~3.9 and Remark~3.10]{GMSArII}).

\begin{lemma}\label{lem:cyclic-covers}
    If $r\geq  2g-1+n$, a curve in $\cH_{g,n}^r$ which satisfies condition $(t_r)$ for $A_1$- and $A_3$-attached hyperelliptic tails and condition $(c_r)$ is an honestly hyperelliptic curve.
\end{lemma}

 The following is the main result of \cite[Main~Theorem]{GMSArII}, where we show that the obstructions for the existence of a separated good moduli space that inspired the definition of admissible curves are actually ``maximal''.

\begin{theorem}\label{thm:local-completeness-maximality}
    The inclusion \(\mathcal{U}_{g,n}^r\subset \mathcal{M}_{g,n}^r\) is an open embedding that is \(\Theta\)- and \(\mathsf{S}\)-complete. Moreover, suppose that \(g\geq 2\) and \(r\leq 2g-5\): if \(\mathcal{U}_{g,n}^r\subseteq \mathcal{U}\subseteq \mathcal{M}_{g,n}^r\) is an open substack admitting a separated good moduli space, then \(\mathcal{U}_{g,n}^r=\mathcal{U}\).
\end{theorem}
\section{\texorpdfstring{$\Theta$}{Theta}-completeness of \texorpdfstring{$\cU_{g,n}^r$}{Urgn}}\label{sec:Theta-completeness}
 This section is dedicated to proof of the following theorem. 

\begin{theorem}\label{theo:theta-completeness}
    The algebraic stack $\cU_{g,n}^r$ is $\Theta$-complete.
\end{theorem}

\begin{proof}
    The theorem is a direct consequence of \Cref{prop:filling-theta} and \Cref{thm:local-completeness-maximality}.
\end{proof}

 We start by setting the notation and make some easy reductions.

First of all, lets recall the definition of \(\Theta\)-completeness. Let \(\Theta=[\mathbb{A}^1/\mathbb{G}_m]\), where \(\mathbb{G}_m\) acts by multiplication. For any \(\kappa\)-algebra \(R\), let \(\Theta_R=\Theta\times\mathrm{Spec }R\), this is an algebraic stack with good moduli space \(\Theta_R\to \mathrm{Spec}R\).

\begin{definition}\label{def:Theta-completeness}
    Let \(f:\mathcal{X}\to \mathcal{Y}\) be a morphism of locally noetherian algebraic stacks. We say that \(f\) is \(\Theta\)-complete if for all dvr's \(R\) and all commutative solid diagrams
    \[\begin{tikzcd}
	{\Theta_R\setminus 0} & {\mathcal{X}} \\
	{\Theta_R} & {\mathcal{Y}}
	\arrow[from=1-1, to=1-2]
	\arrow["\iota"',from=1-1, to=2-1]
	\arrow["f", from=1-2, to=2-2]
	\arrow[dotted, from=2-1, to=1-2]
	\arrow[from=2-1, to=2-2]
\end{tikzcd}\]
there is a unique dotted arrow making the diagram commute. If \(\mathcal{X}\to \Spec \kappa\), the structure morphism of \(\mathcal{X}\) is $\Theta$-complete.
\end{definition}

 \begin{remark}\label{rem:triv-morph}
    Let $\Theta_R \setminus 0 \longrightarrow \cX$ be a morphism of algebraic stacks, where $R$ is a dvr with fraction field $Q$ and residue field $k$. Clearly, if the composition 
    $$ \Theta_Q \hookrightarrow \Theta_R \setminus 0 \rightarrow \cX$$ factors through the good moduli space morphism $\Theta_Q \rightarrow \spec Q$, then we can consider the morphism $$\Theta_R \rightarrow \spec R \subset \Theta_R \setminus 0 \rightarrow \cX$$ and an easy exercise shows that it extends the morphism $\Theta_R \setminus 0 \longrightarrow \cX$. We will call such morphisms \emph{trivial}. We only need to fill non-trivial morphisms to verify $\Theta$-completeness. 
\end{remark}

\addtocontents{toc}{\SkipTocEntry}
\subsection*{Existence of filling}\label{sub:filling}
    This subsection will be dedicated to prove \Cref{prop:filling-theta}. We start by proving some auxiliary lemmas which will help us start the induction procedure in the proof.
    
    \begin{lemma}\label{lem:gen-lonely-sing}
    Let $C \rightarrow \spec R$ a family of $A_r$-prestable curves over a dvr and suppose that there exists a section $q$ which hits a lonely singularity on the generic fiber. Then $q$ is equisingular.
    \end{lemma}

    \begin{proof}
        The lemma follows straightforwardly from \Cref{prop:alp-fund}.
    \end{proof}

   The following lemma is the key part of the proof since it allows us to run the induction on the genus $g$. To help the reader, we sum up how to handle with the combinatorics of the curves case by case in \Cref{rem:proof-by-case}.
\begin{lemma}\label{lem:equi-sing}
    Let $R$ be a dvr with fraction field $Q$ and residue field $k$. Let $C:\Theta_R \setminus 0 \longrightarrow \cU_{g,n}^r$ be a non trivial morphism and suppose that the composition $$C_{0,1}:\cB\bG_{m,Q} \hookrightarrow \Theta_R \setminus 0 \longrightarrow \cU_{g,n}^r$$ is not represented by an atom, namely one of the two (possibly pointed) curves defined in \Cref{def:hyp-even-sing}.
    Then there exists an equisingular section of the curve represented by $C$, i.e. there exists a lifting
    $$
     \begin{tikzcd}
    & \cA_{h} \arrow[d] \\
    \Theta_R \setminus 0 \arrow[r] \arrow[ru, dashed] & {\cM_{g,n}^r} 
    \end{tikzcd}
    $$
    for some positive $h$.
\end{lemma}
\begin{proof}
    The idea of the proof is to use the study of isotrivial degenerations of $A_r$-stable curves carried out in \cite[Section 4]{GMSArI} to deal with the isotrivial degeneration over $Q$, whereas we use \Cref{prop:alp-fund} to ensure that the limit of an outer (indeed lonely) $A_h$-singularities is still an $A_h$-singularity. 
    
    We denote by $C_{1,1}$ the restriction of $C:\Theta_R \setminus 0 \rightarrow \cM_{g,n}^r$ through the generic point
    $$ \spec Q \hookrightarrow \Theta_Q \hookrightarrow \Theta_R \setminus 0  $$
    and by $C_{0,1}$ the restriction through the closed point 
    $$\cB\bG_{m,Q} \hookrightarrow\Theta_Q \hookrightarrow \Theta_R\setminus 0;$$
    moreover, we denote by $C_{1,0}$ the restriction of $C:\Theta_R \setminus 0 \rightarrow \cM_{g,n}^r$ through the closed point
    $$ \spec k \hookrightarrow \spec R \hookrightarrow \Theta_R \setminus 0.  $$ 
    Because the morphism $C$ is not trivial, this implies that we have an induced morphism 
    $$\bG_m \rightarrow \Aut^{\circ}(C_{0,1})$$
    which is not trivial. Following the proof of \cite[Corollary 4.26]{GMSArI}, we can normalize along the outer nodes of $C_{0,1}$ to get a connected component of the normalization $\Gamma$ such that $\bG_m \rightarrow \Aut^{\circ}(\Gamma, I_{\Gamma} \cup P_{\Gamma})$ is surjective. Thus $(\Gamma, I_{\Gamma} \cup P_{\Gamma})$ is one of the possible cases described in \Cref{prop:stab-no-out}.
    
    In case (iii), $\Gamma=C_{0,1}$ and the curve $C_{0,1}$ is either an atom (which we are excluding), or an irreducible rational curve with two hyperelliptic even $A$-singularities. Condition $(e_r)$ implies that this can only happen if $r=g$, $g$ is even and the two singularities are of type $A_{g}$. \Cref{rem:alternating-def} gives us that one of the two singularities will be preserved and thus it will be preserved along the isotrivial degeneration 
    $$C_Q:\Theta_Q \subset \Theta_R \setminus 0 \rightarrow \cU_{g,n}^g$$
     giving a lifting
     $$
     \begin{tikzcd}
    & \cA_{g} \arrow[d] \\
    \Theta_Q \arrow[r] \arrow[ru, dashed] & {\cM_{g,n}^g}. 
    \end{tikzcd}
    $$
    Because $r=g$, the morphism $\cA_g\rightarrow \cM_{g,n}^g$ is finite (the $A_g$-singularity cannot degenerate further), allowing us to construct the desired lifting from $\Theta_R\setminus 0$, as $\Theta_R\setminus 0 = \Theta_Q \cup_{\spec Q}\spec R$.

    In case (ii), $\Gamma=C_{0,1}$ and the curve $C_{0,1}$ is a closed rosary of hyperelliptic $A$-singularities. Let $2s$ be the number of irreducible components (and $A$-singularities) with $s\geq 2$. Thus, \Cref{prop:iso-deg-rosary} ensures us that the generic fiber $C_{1,1}$ of the isotrivial degeneration $\Theta_Q\rightarrow \cU_{g,n}^r$ is a closed chain of honestly hyperelliptic curves of length $s$. If $s\geq 3$, then every singularity is lonely, therefore by \Cref{lem:gen-lonely-sing}, we are done. If $s=2$, then $C_{1,1}$ consists of two hyperelliptic subcurves attached by two odd $A$-singularities. Because of \Cref{prop:alp-fund}, these two outer singularities either converge to the same point in $C_{1,0}$ or they are preserved through the vertical degeneration 
    $$\spec R \hookrightarrow \Theta_R \setminus 0 \rightarrow \cM_{g,n}^r.$$
    The first situation is excluded by condition $(t_r)$, as it would give rise to an hyperelliptic tail of genus $<r/2$. 

    Finally, suppose we are in case (i). Notice that if $I_{\Gamma}$ has exactly one point, then every odd singularity is separating, therefore it is preserved through the degeneration over $R$. Suppose we are in this case first. If the node (in $I_{\Gamma}$) is preserved through the isotrivial degeneration, then it is also preserved through the one over $R$, as it is separating (thus lonely), again by \Cref{lem:gen-lonely-sing}. Thus we can assume it is not the case. If there is at least one odd singularity, then one between the node and the singularity has to be preserved, because of \Cref{prop:iso-deg-chain}. If there are no odd singularities, then $\Gamma$ has to be an even atom, attached to $C_{1,0}$ by a node. Condition $(t_r)$ implies that $r$ is even and it is an $A_r$-singularity. The even singularity has to be  preserved through the isotrivial degeneration by \Cref{rem:alternating-def} (because the node is not) and therefore through the dvr's one because it cannot degenerate any further, since any such degeneration would worsen the singularity, i.e. the degeneration would leave \(\cM_{g,n}^r\).
    
    If $I_{\Gamma}$ does not contain any node of $C_{0,1}$ and $\Gamma$ is not an atom, then again every odd singularity is separating and we have at least two singularities. If at least two of them are odd, one of the two has to be preserved through the isotrivial degeneration because of \Cref{rem:alternating-def}. Again, we can conclude because of \Cref{lem:gen-lonely-sing}. If we only have two singularities, one of them is even and the odd one is not preserved through the isotrivial degeneration (while the even one is). Condition $(t_r)$ tells us that $r$ is even and the even singularity is an $A_r$-singularity. Then it has to be preserved through the degeneration over $R$.

    Finally, if $I_{\Gamma}$ contains $2$ points, then it has to be an $A_1/A_1$-attached rosary of hyperelliptic singularities. If it is separating, then $\Gamma$ is attached to the rest of the curve in two separating nodes, thus either one node or one worse-than-nodal separating singularity has to be preserved. If the bridge is not separating, we can apply a similar reasoning to case (ii) to get the result. 
    \end{proof}

\begin{remark}\label{rem:proof-by-case}
    Since the previous proof is a bit convoluted and deals with a lot of cases, to help the reader we sum up the possible cases and how they are handled in what follows.

    The proof starts by finding a subcurve $\Gamma\subset C_{0,1}$ without outer nodes where $\bG_m$ acts non trivially. Then it proceeds to prove the statement studying all the possible $\Gamma$'s that can appear, using the cases described in \Cref{prop:stab-no-out}.

    \begin{itemize}
        \item[$(a)$] Case (iii) (not atom): follows from condition $(e_r)$;

        \item[$(b)$] Case(ii), i.e. closed rosaries: 
        \begin{itemize}
            \item[$(b_1)$] number of singularities greater or equal than 3: follows from \Cref{lem:gen-lonely-sing};
            \item[$(b_2)$] number of singularities equal to 2: follows from condition $(t_r)$;
        \end{itemize}

        \item[$(c)$] Case (i), i.e. rosary of hyperelliptic $A$-singularities with $I_{\Gamma}\leq 2$:
        \begin{itemize}
            \item[$(c_1)$] $\vert I_{\Gamma} \vert = 0$, thus at least two $A$-singularities (otherwise $C_{0,1}$ is an atom):
            \begin{itemize}
                \item[$(c_{1,1})$] at least two singularities are odd: follows from \Cref{rem:alternating-def};
                \item[$(c_{1,2})$] one singularity is even: follows from condition $(t_r)$;
            \end{itemize}
            \item[$(c_2)$] $\vert I_{\Gamma} \vert = 1$, which is a node:
           \begin{itemize}
                \item[$(c_{2,1})$] if the node is preserved: follows from \Cref{lem:gen-lonely-sing};
                \item[$(c_{2,2})$] if the node is not preserved: 
                \begin{itemize}
                    \item[$(c_{2,2,1})$] if $\Gamma$ has at least one odd singularity: follows from \Cref{prop:iso-deg-chain};
                    \item[$(c_{2,2,2})$] if there are no odd singularities: follows from condition $(t_r)$;
                \end{itemize}
            \end{itemize}
            \item[$(c_3)$]  $\vert I_{\Gamma} \vert = 2$, i.e. it is an $A_1/A_1$-attached rosary: similar to case $(b)$ for rosaries.
        \end{itemize}
        \end{itemize}
\end{remark}

Now, we would like to prove that for every morphism
$$\Theta_R \setminus 0 \longrightarrow \cA_h\times_{\cM_{g,n}^r}\cU_{g,n}^r$$
the partial pointed normalization (over $\Theta_R\setminus 0$) along the equisingular section still verifies the conditions in \Cref{def:admin}. This is immediate, except for a very specific situation that has to be handled separately. We introduce a weaker version of condition $(t_r)$, namely
\begin{itemize}
    \item[$(t_r')$] $C$ does not have $A_{2k+1}$-attached hyperelliptic tails of genus $<r/2$.
\end{itemize}
It is slightly weaker, as we are allowing $A_0$-attached hyperelliptic tails of genus $<r/2$ (which appears only if $n=1$ and the tail is the whole curve).

\begin{lemma}\label{lem:almost-all-cond}
    Given a geometric point $C \in \cA_{h}':= \cA_{h} \times_{\cM_{g,n}^r} \cU_{g,n}^r$, we have that the stabilization of the pointed partial normalization of $C$ along the equisingular section still verifies conditions $(t_r')$, $(c_r)$, $(d_r)$ and $(e_r)$.
\end{lemma}
\begin{proof}
    
 Notice that a tail or a chain as the one considered in \Cref{def:admin} does not have markings (see \Cref{def:tails and bridges}), except for $A_0$-attached hyperelliptic curves of genus $g<r/2$. Because the pushout construction to create $A$-singularities (namely the inverse of the pointed partial normalization) described in \Cref{sub:crimping-space-a-sing} will never change subcurves that do not contain the markings given by the stabilization of the pointed partial normalization (either one or two points as they are $A$-singularities), we get the statement.

\end{proof}

In the last lemma needed to prove the key proposition, we deal with the only case left out by \Cref{lem:almost-all-cond}, namely the case when the stabilization is an $A_0$-attached hyperelliptic curve of genus $<r/2$.

\begin{lemma}\label{lem:case-A0}
    Suppose $h=2k\leq r$ and let $(C,p):\Theta_R\setminus 0 \rightarrow \cA'_h:= \cA_{h} \times_{\cM_{g,n}^r} \cU_{g,n}^r$ be a non-trivial morphism. Then the stabilization of the (pointed) partial normalization
    $$ (\widetilde{C},p):\Theta_R\setminus 0 \rightarrow \cM_{g-k,n+1}^r $$
     either
    \begin{itemize}
        \item factors through the open substack $\cU_{g-k,n+1}^r$ or;
        \item $h=g$, $n=0$, $r\geq 2g$ and it factors through the substack $\cH_{g/2,w}^{r,\circ}\subset \cM_{g/2,1}^r$ (parametrizing honest \(A_r\)-stable hyperelliptic curves with a marked Weierstrass point). 
    \end{itemize} 
\end{lemma}
\begin{proof}
    First of all, we claim that if the geometric point associated with the morphism
    $$ (\widetilde{C}_{0,1},p_{0,1}): \cB \bG_{m,Q} \subset \Theta_R \setminus 0 \longrightarrow \cM_{g-k,n+1}^r$$
    is an $A_0$-attached hyperelliptic curve of genus $g-k<r/2$ (namely $(\widetilde{C}_{1,0},p_{1,0})\in \cH_{g-k,w}^{r}$), then $n=0$ (since in this case there is only one marked point), $h=g=2k$ and the morphism 
    $$ (\widetilde{C},p):\Theta_R\setminus 0 \longrightarrow \cM_{g/2,1}^r$$
    factors through $\cH_{g/2,w}^{r,\circ}\subset \cH_{g/2,w}^r$. Indeed, \Cref{lem:almost-all-cond} gives us that $(\widetilde{C}_{0,1},p_{0,1})$ does verify conditions $(t_r')$, $(c_r)$, $(d_r)$ and $(e_r)$. By \Cref{lem:cyclic-covers}, we can conclude $(\widetilde{C}_{0,1},p_{0,1})\in \cH_{g-k,w}^{r,\circ}\subset \cH_{g-k,w}^r$, i.e. it is a $2:1$-cover of $\bP^1$ and $p_{0,1}$ is a smooth Weierstrass point. Because the morphism 
    $$ (C,p):\Theta_R \setminus 0 \longrightarrow \cA'_{2(g-k)}$$
    is non-trivial, we have that $\Aut^{\circ}(C_{0,1},p_{0,1})$ is non-trivial, thus \Cref{prop:w-global-descr} implies that $(\widetilde{C}_{0,1},p_{0,1})$ is a $1$-pointed even atom of genus $g-k$. Moreover, the corresponding point 
    $$ (C_{0,1},p_{0,1}): \cB \bG_{m,Q} \longrightarrow \cA'_{2(g-k)}$$
    will be a $A_{2(g-k)}$-self-attached hyperelliptic curve of genus $k$ and a $A_{2k}$-self-attached hyperelliptic curve of genus $g-k$. 
     \begin{figure}[H]
		\caption{}
		\centering
		\includegraphics[width=0.4\textwidth]{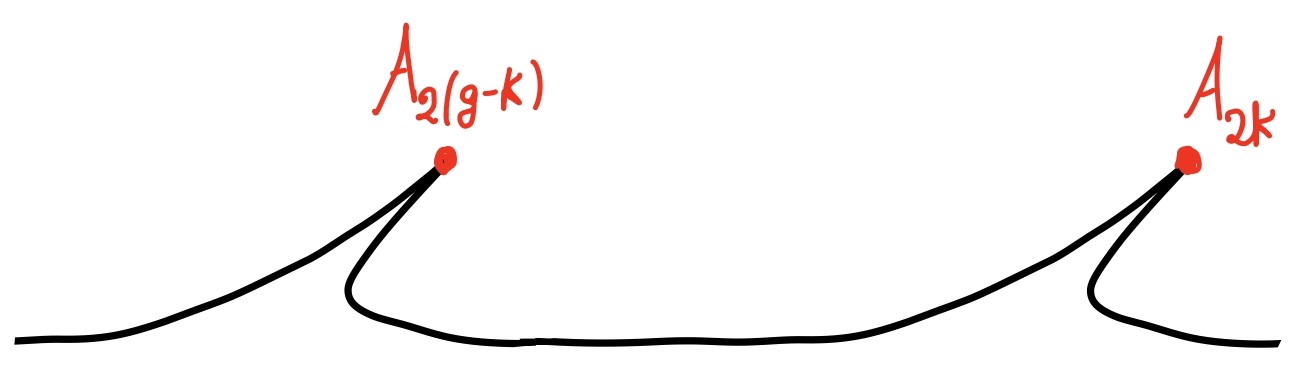}
		\label{fig:Chapter6_1}
\end{figure}
Because $C$ satisfies condition $(e_r)$ of \Cref{def:admin}, we have that $2k=g$, thus $C_{0,1}$ can be constructed by pinching $0$ and $\infty$ on $\bP^1$ creating two hyperelliptic $A_g$-singularities. By \Cref{rem:alternating-def}, we have that the morphism
    $$ (C_{\Theta_Q},p_{\Theta_Q}) : \Theta_Q \subset \Theta_R \setminus 0 \longrightarrow \cA'_{g}$$
    is represented by a family of $A_g$-self-attached hyperelliptic curves of genus $g/2$, and the same is true for $(C,p)$ as it is a closed condition (see the proof of \cite[Theorem 3.13]{GMSArII}). This implies that the normalization $(\widetilde{C},p)$ is an $A_0$-attached hyperelliptic curve of genus $g/2$, thus 
    $$(\widetilde{C},p):\Theta_R\setminus 0 \longrightarrow \cH_{g/2,w}^r \subset \cM_{g/2,1}^r.$$
    As before, because $(\widetilde{C},p)$ verifies conditions $(t_r')$, $(c_r)$, $(d_r)$ and $(e_r)$, we have that the morphism factors through $\cH_{g/2,w}^{r,\circ} \subset \cH_{g/2,w}^{r}$ as claimed.

    Therefore, we can assume that $(\widetilde{C}_{0,1},p_{0,1})$ is not in $\cH_{g-k,w}^r$, and thus that the same is true for the composition
    $$ \Theta_Q \subset \Theta_R \setminus 0 \longrightarrow \cM_{g-k,1}^r$$
    as $\cH_{g-k,w}^r$ is closed inside $\cM_{g-k,1}^r$. We want to prove that the point 
    $$ (\widetilde{C}_{1,0},p_{1,0}): \spec k \subset \spec R\subset  \Theta_R \setminus 0 \longrightarrow \cM_{g-k,1}^r$$
    does verify condition $(t_r)$ of \Cref{def:admin}, i.e. it is not an $A_0$-attached hyperelliptic curve of genus $g-k<r/2$. If it does, together with \Cref{lem:almost-all-cond} we get that $(\widetilde{C},p)$ is admissible and we win. 
    
    By contradiction, suppose $(\widetilde{C}_{1,0},p_{1,0}) \in \cH_{g-k,w}^{r}(k)$. Notice that because $(C_{1,0},p_{1,0})$ verifies condition $(e_r)$ of \Cref{def:admin}, we have that $2k\leq g$. As before, combining \Cref{lem:almost-all-cond} and \Cref{lem:cyclic-covers}, we get that $(\widetilde{C}_{1,0},p_{1,0}) \in \cH_{g-k,w}^{r,\circ}(k)$. Thus $\widetilde{C}_{1,0}$ is a $2:1$-cover of $\bP^1$ and $p_{1,0}$ is a smooth Weierstrass point. This implies $\widetilde{C}_{1,0}$ is irreducible. By the semicontinuity of the number of irreducible components for proper and flat families, we know that 
    $$(\widetilde{C}_{1,1},p_{1,1}):\spec Q\subset \Theta_R \setminus 0 \longrightarrow \cM_{g-k,1}^r$$
    is also irreducible. Therefore we have a non-trivial isotrivial degeneration 
    $$ (\widetilde{C}_{\Theta_Q},p_{\Theta_Q}): \Theta_Q\subset \Theta_R \setminus 0 \longrightarrow \cM_{g-k,1}^r$$ 
    such that 
    \begin{itemize}
        \item the family of $A_r$-stable curves $(\widetilde{C}_{\Theta_Q},p_{\Theta_Q})$ verifies condition $(t_r')$, $(c_r)$, $(d_r)$ and $(e_r)$;
        \item the generic fiber $(\widetilde{C}_{1,1},p_{1,1})$ is a $1$-pointed $A_r$-stable irreducible curve of genus $g-k<r/2$.
    \end{itemize}
    We claim that this is impossible. Because the morphism $(\widetilde{C},p)$ is non-trivial, we have that the group $\Aut^{\circ}(\widetilde{C}_{0,1},p_{0,1})$ is not trivial. Therefore there exists a subcurve $\Gamma\subset \widetilde{C}_{0,1}$ where $(\Gamma,I_{\Gamma}\cup P_{\Gamma})$ is of type $(i)$ as in \Cref{prop:stab-no-out}. 
    Notice that it cannot be of type $(ii)$ or $(iii)$ because in those cases $I_{\Gamma}=P_{\Gamma}=\emptyset$ but 
    $$I_{\Gamma}=\emptyset \implies \widetilde{C}_{0,1}=\Gamma \implies P_ {\Gamma}=\{p_{0,1}\}.$$
    Suppose that $P_{\Gamma}=\emptyset$, thus $\Gamma$ is attached to $\widetilde{C}_{0,1}-\Gamma$  with either one or two nodes. Notice that if $\Gamma$ is a rosary of \emph{separating} $A$-singularities with at least one odd singularity, then every isotrivial degeneration would preserve at least one separating singularity (possibly the attaching node), thus $C_{1,1}$ would not be irreducible.  Therefore, we only have two possible scenarios: either $\Gamma$ is an $A_1$-attached hyperelliptic tail or it is an $A_1/A_1$-attached non-separating rosary of (odd) hyperelliptic $A$-singularities. The first case is not allowed because of condition $(t_r')$. Moreover, we have that $\Gamma$ has length $1$, otherwise every isotrivial degeneration would preserve at least two irreducible components. Nevertheless, if $\Gamma$ has length $1$, then $\Gamma$ is an $A_1/A_1$-attached hyperelliptic chain (of length $1$) of genus $<r/2$, which is impossible because of condition $(c_r)$.

    Finally, suppose $P_{\Gamma}=\{p_{0,1}\}$. Then the curve $C_{0,1}$ would have an $A_{2l+1}$-attached hyperelliptic tail of genus $k\leq g-k<r/2$ with $l\geq 1$. This is excluded because condition $(t_r')$.
\end{proof}

We end the section with one of two main results used in the proof of \Cref{theo:theta-completeness}.

 \begin{proposition}\label{prop:filling-theta}
        Let $f^{\circ}:\Theta_R \setminus 0 \rightarrow \cU_{g,n}^r$ be a morphism. Then there exists a morphism $f:\Theta_R \rightarrow \cM_{g,n}^r$ which extends $f^{\circ}$, i.e. they fit in a commutative diagram
        $$
        \begin{tikzcd}
    \Theta_R \setminus 0 \arrow[r, "f^\circ"] \arrow[d, hook] & {\cU_{g,n}^r} \arrow[d, hook] \\
    \Theta_R \arrow[r, "f"]                                   & {\cM_{g,n}^r}                   
    \end{tikzcd}
    $$
    where the vertical maps are the natural open immersions.
    \end{proposition}

    \begin{proof}
      We will proceed by induction on the dimension of $\cM_{g,n}^r$, namely $3g-3+n$. If $3g-3+n=1$, then $\cU_{g,n}^r$is either $\cM_{0,4}^r$ or $\cM_{1,1}^r$. The first one is always a scheme while the second one admits a good moduli space for any $r$ (see \Cref{def:admin}), and hence it is \(\Theta\)-complete, proving the base case. 
      
      Turning to the induction step, we can assume $f^{\circ}$ is not trivial, because of \Cref{rem:triv-morph}.
      
      Let $C_{0,1}$ be the curve associated to the composition
      $$ \cB \bG_{m,Q} \subset \Theta_Q \subset \Theta_R\setminus 0 \rightarrow \cU_{g,n}^r$$ 
      where $R\subset Q$ is the fraction field extension of the dvr $R$.  First of all, suppose $C_{0,1}$ is not a (possibly pointed) atom. Then we can apply \Cref{lem:equi-sing} to find a lifting $\Theta_R\setminus 0 \rightarrow \cA_h$ for some $h\geq 1$. If $h=2k$ is even, we can use the crimping morphism 
      $$ c_{2k}:\cA_{2k}\longrightarrow \cM_{g-k,n,[2k]} $$
      which is an affine bundle, thanks to \Cref{prop:even-crimping}. Notice that if $g=k$ and $n\leq 1$, then $C_{0,1}$ will be the even atom. This case will be treated separately. Thus \Cref{prop:even-crimping} gives us the identification $\cM_{g-k,n,[2k]}^r \simeq \cM_{g-k,n+1}^r \times [\bA^1/\bG_m]$. Moreover, \Cref{lem:case-A0} assure us that the morphism $\Theta_R\setminus 0 \rightarrow \cM_{g-k,n+1}^r \times [\bA^1/\bG_m]$ either lands in the open $\cU_{g-k,n+1}^r \times[\bA^1/\bG_m]$ or $g=2k$, $n=0$ and the morphism factors through $\cH_{g/2,w}^{r,\circ}\subset \cM_{g/2,1}^r$ with $r\geq 2g$. In the first case, we have that  $3(g-k)-3+(n+1)<3g-3+n$, thus we can apply the induction step to get a morphism 
      $$\Theta_R \longrightarrow \cM_{g-k,n+1}^r\times [\bA^1/\bG_m]$$
      which extends the morphism
      $$ \Theta_R\setminus 0 \rightarrow \cU_{g-k,n+1}^r \times [\bA^1/\bG_m]. $$
      In the second case, we can use \Cref{prop:w-global-descr} to get that the morphism from $\Theta_R\setminus 0\to \cH_{g/2,w}^{r,\circ}$ actually extends to a morphism $\Theta_R \to \cH_{g/2,w}^{r,\circ} \subset \cM_{g/2, 1}^r$, because $r\geq 2g$.
      The morphism $c_{2k}:\cA_{2k}\longrightarrow \cM_{g-k,n,[2k]}$ is affine, thus $\Theta$-complete, which allows us to construct a lifting 
      $$ \Theta_R \rightarrow \cA_{2k} \rightarrow \cM_{g,n}^r$$
      which is the desired morphism. 

      Suppose now that $h=2k+1$ with $k\geq 1$. Firstly, suppose that the equisingular section given by \Cref{lem:equi-sing} is separating. Then there exists an integer $i\leq g$ and $S \subset \{1,\dots, n\}$ such that the morphism from $\Theta_R\setminus 0 $ actually lands in $\cA_{2k+1}^{i,S}$ as it is a connected component of $\cA_{2k+1}$. \Cref{prop:odd-crimping-separating} allows us to lift the morphism
      $$\Theta_R \setminus 0 \rightarrow \cI_{2k+1}^{i,S}$$
      as $\cI_{2k+1}^{i,S}\rightarrow \cA_{2k+1}^{i,S}$ is finite \'etale.
      Consider the crimping morphism
      $$  c_{2k+1}^{i,S}:\cI_{2k+1}^{i,S} \rightarrow \cM^r_{i,s,[k]} \times \cM^r_{g-k-i+1,n-s,[k]}$$
      which by \emph{loc.cit.} is affine. Notice that if $i=g-k-i+1=0$ then $g=k+1$, thus $C_{0,1}$ is an atom. We will deal with this case later. Without loss of generality, we can assume $g+1>i+k$, thus again by \Cref{prop:even-crimping}
      $$ \cM_{g-k-i+1,n-s,[k]}^r \simeq \cM_{g-k-i+1,n-s+1}^r\times [\bA^1/\bG_m]$$
      and exactly as in the even case, we can find a filling
      $$
        \begin{tikzcd}
         \Theta_R \setminus 0 \arrow[r, "f^\circ"] \arrow[d, hook] & {\cU_{g-k-i+1,n-s+1}^r\times [\bA^1/\bG_m]} \arrow[d, hook] \\
        \Theta_R \arrow[r, "f"]                                   & \cM_{g-k-i+1,n-s+1}^r\times [\bA^1/\bG_m].           \end{tikzcd}
    $$
    Notice that $f^{\circ}$ lands in the open $\cU_{g-k-i+1,n-s+1}^r\times [\bA^1/\bG_m]$ becaues of \Cref{lem:almost-all-cond}. Now we need to deal with the other factor of the product, namely $\cM^r_{i,s,[k]}$. If $2i-2+s\geq 0$, then we can apply the same idea as before. If $(i,s)=(0,1)$, then $\cM^r_{i,s,[k]}\simeq \cB \bG_m$ which is $\Theta$-complete, thus everything still works. If $(i,s)=(0,0)$, then $\cM^r_{i,s,[k]}\simeq \cB (\bG_m\ltimes \bG_a)$ which is not $\Theta$-complete. Luckily, \cite[Remark 3.36]{GMSArI} gives us that the composition
    $$\cI_{2k+1}^{0,\emptyset}\rightarrow \cM_{g-k+1,n,[k]}^r \times \cB(\bG_m\ltimes \bG_a) \rightarrow \cM_{g-k+1,n,[k]}^r$$
    is still affine, which allows us to conclude as before.

   As for the non-separating case, if we apply \Cref{prop:odd-crimping-non-separating}, we get that it is enough to use the induction on $\cM_{g-k,n,2[k]}^r$ and then apply the argument as above. 
    
    Finally, we deal with the case when $C_{0,1}$ is an atom. In this case, we cannot really use the induction and thus we need to do it by hand. We will start with the odd case.

    Suppose $C_{0,1}$ is a $n$-pointed odd atom of genus $g$ with  $n\leq 2$, thus $r\geq 2g+1$. Notice that if $n=0$, then the atom is not in $\cU_{g,n}^r$ because of condition $(e_r)$. Consider now the curve 
    $$C_{1,1}: \spec Q \subset \Theta_Q \subset \Theta_R\setminus 0 \rightarrow \cU_{g,n}^r; $$
    \Cref{prop:defor-rational-chain} gives us that $C_{1,1}$ is either
    \begin{itemize}
    \item a $1$-pointed hyperelliptic curve with a non-Weierstrass marking;
    \item a $2$-pointed hyperelliptic curve where the two markings are exchanged by the involution;
    \item a $n$-pointed $\bP^1$ with an $A_{2g+1}$-singularity (possibly not hyperelliptic), with $n\leq 2$.
    \end{itemize}

    If $C_{1,1}$ is a $1$-pointed hyperelliptic curve with a non-Weierstrass point as marking, then \Cref{lem:cyclic-covers} together with condition $(t_r)$ gives us that the curve $C_{1,0}$, defined as the composition
    $$ \spec k \subset \spec R \subset \Theta_R\setminus 0 \rightarrow \cU_{g,n}^{2g+1},$$
    is a $2:1$-cover of $\bP^1$ with a marking which is not a ramification point. Thus $\Theta_R\setminus0 \rightarrow \cU_{g,n}^{2g+1}$ factors through $\cH_{g,g_1^2}^{2g+1,\circ} \subset \cU_{g,n}^{2g+1}$. The statement follows from the fact that $\cH_{g,g_1^2}^{2g+1,\circ}$ admits a good moduli space (which is the point) by \Cref{prop:g12-global-descr}.
    
    If $C_{1,1}$ is a $2$-pointed hyperelliptic curve with the two markings exchanged by the involution, then \Cref{lem:cyclic-covers} together with condition $(t_r)$ gives us that the curve $C_{1,0}$, defined as the composition
    $$ \spec k \subset \spec R \subset \Theta_R\setminus 0 \rightarrow \cU_{g,n}^{2g+1},$$
    is a $2:1$-cover of $\bP^1$ with the two markings still exchanged by the involution. Thus again $\Theta_R\setminus0 \rightarrow \cU_{g,n}^{2g+1}$ factors through $\cH_{g,g_1^2}^{2g+1,\circ} \subset \cU_{g,n}^{2g+1}$.
    
    If  $C_{1,1}$ is a $n$-pointed $\bP^1$ with an $A_{2g+1}$-singularity for $n\leq 2$, then such singularity has to be preserved along the degeneration $\spec R \subset \Theta_R \setminus 0 \rightarrow \cU_{g,n}^r$, thus allowing us the lift the morphism 
    $$ \Theta_R \setminus 0 \rightarrow \cA_{2g+1}.$$
    In this case, the statement follows as $\cA_{2g+1}$ is an affine bundle over $\cB \bG_m$.

    Finally, we end the analysis with the even case. Suppose $C_{0,1}$ is a $1$-pointed even atom of genus $g$, thus $r\geq 2g$. Notice that if $n=0$, then the atom is not in $\cU_{g,n}^r$ because of condition $(e_r)$. Consider now the curve 
    $$C_{1,1}: \spec Q \subset \Theta_Q \subset \Theta_R\setminus 0 \rightarrow \cU_{g,n}^r; $$
    using \Cref{prop:defor-rational-chain} we know that either 
    $C_{1,1}$ is $1$-pointed hyperelliptic curve with a Weierstrass point as marking, or it is a $1$-pointed $\bP^1$ with an $A_{2g}$-singularity (possibly not hyperelliptic). Notice that if $r=2g+1$, than the first case does not appear because of condition $(t_r)$ of \Cref{def:admin}. We leave it to the reader to check that the statement still holds in these cases.
\end{proof}
\section{\texorpdfstring{$\mathsf{S}$}{S}-completeness of \texorpdfstring{$\cU_{g,n}^r$}{Ugnr}}\label{sec:S-completeness}

This section is dedicated to prove the following theorem.

\begin{theorem}\label{theo:S-completeness}
    The moduli stack $\cU_{g,n}^r$ is $\mathsf{S}$-complete for $r\leq 5$. 
\end{theorem}

In \Cref{sub:generic-S-complete}, we introduce a topological version of $\mathsf{S}$-completeness and use it to prove that $\mathsf{S}$-completeness can be checked generically in the affine diagonal case. Moreover, we use it in \Cref{sub:weak-S-complete} to reduce proving that \(\cU_{g,n}^r\) is \(\mathsf{S}\)-complete to proving it is \emph{weakly \(\mathsf{S}\)-complete} (cf \Cref{def:S-n-complete}).
\Cref{sub:algebraic-stabilization} is dedicated to explaining how the stabilization result for $A$-singularities can be promoted to a morphism from $\ST_R$ globally, which will be main tool for proving the weak $\mathsf{S}$-completeness inductively. Finally, in \Cref{sub:proof-of-S-completeness} we write down the details of the proof of \Cref{theo:S-completeness} whereas in \Cref{sub:what-r-8} we explain why the restriction on $r$ is needed and we explicit what the obstacle is for the induction to work for every $r$.  

In all that follows, $R$ will be used to denote a dvr, $Q$ will be its fraction field and $k$ its residue field. Moreover, given a morphism $f:\spec R\rightarrow \cX$, we will denote by $f(1)$ the image of the generic point $\spec Q\subset \spec R$ and by $f(0)$ the image of the closed point $\spec k\subset \spec R$. We will use the same convention for morphisms $f:\Theta\rightarrow \cX$. 

We recall that   
\[\operatorname{ST}_R=[\operatorname{Spec }\left(R[s,t]/(st-\pi)\right)\setminus 0/\mathbb{G}_m]\cong \operatorname{Spec }R\cup_{\operatorname{Spec }K}\operatorname{Spec }R\]
and
\[\overline{\operatorname{ST}}_R:=[\operatorname{Spec }\left(R[s,t]/(st-\pi)\right)/\mathbb{G}_m]\]
where \(\mathbb{G}_m\) acts on \(s\) with weight \(1\) and on \(t\) with weight \(-1\), as introduced in \cite[Section 2.B]{HM-Stacks} and \cite[Section 3.5]{ExistenceOfModuli}.

A morphism of locally noetherian algebraic stacks \(\mathcal{X} \rightarrow \cY\) is said to be $\mathsf{S}$-complete if for all solid commutative diagrams 

\[\begin{tikzcd}
	{\operatorname{ST}_R} & {\mathcal{X}} \\
	{\overline{\operatorname{ST}}_R} & \cY
	\arrow[from=1-1, to=1-2]
	\arrow[from=1-1, to=2-1]
	\arrow[from=1-2, to=2-2]
	\arrow[from=2-1, to=2-2]
    \arrow[dotted, from=2-1, to=1-2]
\end{tikzcd}\]
there exists a unique dotted arrow making the diagram commutative. We say that a locally noetherian algebraic stack $\cX$ over a base $S$ is $\mathsf{S}$-complete, if the morphism $\cX\rightarrow S$ is $\mathsf{S}$-complete. Notice that, as it always happens for valuative criteria, the uniqueness part in the $\mathsf{S}$-complete lifting criteria corresponds to the $\mathsf{S}$-completeness of the diagonal.

\subsection{Generic \texorpdfstring{$\mathsf{S}$}{S}-completeness} \label{sub:generic-S-complete}

In this section, we are going to prove that the existence part of the valuative criterion for $\mathsf{S}$-completeness can be checked generically, exactly like the valuative criterion for universal closedness of schemes. To avoid some technicality (specifically how to define the property of being \emph{locally reductive} for morphisms of stacks), we will deal with morphisms $\cX \rightarrow S$ where $S$ is an algebraic space (everything works also if $S$ is an algebraic stack with locally quasi-finite inertia). We will omit writing the base $S$ for the fiber products if it is clear from the context. 

Let us start by recalling the definition of local reductivity (see \cite[Definition 2.5]{ExistenceOfModuli}).
\begin{definition}\label{def:locally-reductive}
    Let $\cX$ be a quasi-separated algebraic stack with affine stabilizers. We say that $\cX$ is \emph{locally reductive} if every point of $\cX$ specializes to a closed point and every closed point admits an \'etale quotient presentation around that point (see \cite[Definition 2.1]{ExistenceOfModuli}). Moreover, we say that $\cX$ is \emph{s-locally reductive} if moreover the \'etale quotient presentation can be chosen representable and separated.
\end{definition}

Notice that since $\cX$ is quasi-separated, we have that the \'etale quotient presentation morphism is quasi-compact. Before going forward, we need to prove two technical facts regarding local reductivity.

\begin{lemma}\label{lem:fin-preserve-local-red}
    Let $f:\cX_1 \rightarrow \cX_2$ a universally closed and affine morphism of quasi-separated algebraic stacks with affine stabilizers. If $\cX_2$ is (s-)locally reductive then $\cX_1$ is (s-)locally reductive.  
\end{lemma}

\begin{proof}
    Since $f$ is universally specializing and $\cX_2$ is locally reductive, the closure of every point $x_1 \in \cX_1$ intersects non-trivially the fiber of a closed point in $\cX_2$. The intersection is a quasi-compact closed subset of $\cX_1$, since $f$ is universally closed, thus quasi-compact. Therefore every point $x_1\in \cX_1$ has a closed point in its closure.

    Let now $x_1$ be a closed point in $\cX_1$. We want to costruct an \'etale quotient presentation of $x_1$. Let $x_2:=f(x_1)$ and $\alpha_2:\cU_2 \rightarrow \cX_2$ an \'etale quotient presentation where $u_2 \in \cU$ is a closed point such that $\alpha(u_2)=x_2$. Since the stacks are quasi-separated (thus decent), we can rewrite the property of being stabilizers preserving at $u_2$ as the commutative diagram:
    $$
    \begin{tikzcd}
     & \cU_2 \arrow[d, "\alpha_2"] \\
    G_{u_2}\simeq G_{x_2} \arrow[r, hook] \arrow[ru, hook] & \cX_2               
    \end{tikzcd}
    $$
    where the two closed immersions are (isomorphic to) the two residual gerbe embeddings. Pulling back through the morphism $f$, we get the diagram 
    $$
    \begin{tikzcd}
    & \cU_1 \arrow[d, "\alpha_1"] \\
    T \arrow[r, hook] \arrow[ru, hook] & \cX_1               
    \end{tikzcd}
    $$
    where $T$ is a universally closed and affine stack over the residul gerbe of $x_2$ in $\cX_2$.  Notice that since $\cU_1$ is affine over $\cU_2$, it is still a quotient of an affine scheme by $\GL_N$ for some $N$. Since by construction $x_1 \in T$, it follows that $\alpha_1:(\cU_1,u_1) \rightarrow (\cX_1,x_1)$ is an \'etale quotient presentation of $x_1$. 
\end{proof}

\begin{lemma}\label{lem:locally-reductive-case}
    Let $\cX$ be a locally reductive algebraic stack with affine stabilizers of finite type over a quasi-separated algebraic space $S$, and let $x_1,x_2:\spec k\rightarrow \cX$ be two geometric points (i.e. $k$ is algebraically closed) such that $\overline{\{x_1\}} \cap \overline{\{x_2\}} \neq \emptyset $ in $\cX_k:= \cX \times_S \spec k$. Then there exists two morphisms $d_i:\Theta_k \rightarrow \cX$ for $i=1,2$ such that $d_1(0)\simeq d_2(0)$ is a closed point of $\cX_k$.
\end{lemma}

\begin{proof}
    The idea is to try and reduce to the case when $\cX_k$ is fundamental, i.e. $\cX_k$ is the quotient stack of an affine scheme by $\GL_N$ for some $N$. First of all, since $\cX$ is quasi-compact over $S$, we have $\cX_k$ is quasi-compact, therefore there exists a point $x_0 \in \overline{\{x_1\}} \cap \overline{\{x_2\}}$ which is closed in $\cX_k$. Let $y_0$ any closed point in the closure of $x_0$ in $\cX$ and $\alpha:\cU \rightarrow \cX$ be an \'etale quotient presentation around $y_0$, with $\cU\rightarrow U$ the adequate moduli space morphism over $S$ and $\cU$ fundamental. Consider now the base-change of $\alpha$ along $\spec k\rightarrow S$: the morphism $\cU_k \rightarrow \cX_k$ is \'etale and $x_0$ belongs to the image (and thus the same is true for $x_1$ and $x_2$). Let $u_0 \in \cU_k$ such that $\alpha_k(u_0)=x_0$ and consider the morphism $\cU_k \rightarrow U_k$: it is adequately affine (since it is a property stable by base change with algebraic spaces), $\cU_k$ is a global quotient (since $\spec k\rightarrow S$ is representable) and thus by considering an \'etale affine chart of (the image of) $u_0$ in $U_k$, we can assume $\cU_k$ is fundamental. The result follows by using the Hilbert-Mumford criterion on $\cU_k$, see for instance the proof of \cite[Lemma 3.24]{ExistenceOfModuli}. 
\end{proof}

\begin{remark}
    Notice that, in the notation of the proof of \Cref{lem:locally-reductive-case}, $\cU_k$ is not necessarily an \'etale quotient presentation for $x_0$, since we do not know if the morphism is stabilizer-preserving in $u_0$. 
\end{remark}
\begin{remark}\label{rem:quasi-compactness-necessary}
    It is important to remark that the previous lemma is the only reason why we need the quasi-compactness of $\cX$ over $S$ in what follows.
\end{remark}

From now on, since we are going to talk about valuative criteria for dvrs, we will assume to work in the category of \emph{quasi-separated locally noetherian} algebraic stacks (or algebraic spaces).

We start by proving a simple statement, probably well-known to experts. 

\begin{lemma}\label{lem:repr-S-complete-separated}
    Let $f:\cX\rightarrow\cY$ be a representable, locally of finite presentation  morphism. If $f$ is $\mathsf{S}$-complete, then $f$ is separated.
\end{lemma}

\begin{proof}
    This follows easily using the valuative criterion of separatednes and \cite[Lemma 3.45]{ExistenceOfModuli}.
\end{proof}

As a byproduct, we get the following result.

\begin{lemma}\label{lem:S-complete-implies-sep-diag}
    Let $\cX$ be an algebraic stack which satisfies the uniqueness part of the valuative criterion of $\mathsf{S}$-completeness (or equivalently whose diagonal is $\mathsf{S}$-complete). Then $\cX$ has separated diagonal.
\end{lemma}

As a consequence, we get the following remark.

\begin{remark}\label{rem:s-locally-reductive}
    If $\cX$ is a locally reductive algebraic stack whose diagonal is $\mathsf{S}$-complete, then $\cX$ is s-locally reductive. Indeed, \Cref{lem:S-complete-implies-sep-diag} gives us that $\cX$ has separated diagonal, therefore, up to shrinking the \'etale quotient presentation $\cU \rightarrow \cX$, we can assume it is representable (see \cite[Remark 2.7]{ExistenceOfModuli}). Moreover, since $\cU$ is $\mathsf{S}$-complete and the diagonal of $\cX$ is $\mathsf{S}$-complete, the \'etale quotient presentation is an $\mathsf{S}$-complete, representable morphism, thus it is separated thanks to \Cref{lem:repr-S-complete-separated}.
\end{remark}

We now introduce a more topologically flavoured notion of $\mathsf{S}$-completeness. This definition will appear in a more precise form in the future work of David Rydh on topological moduli spaces. Moreover, the \emph{almost topological} $\mathsf{S}$-\emph{completeness} is inspired by the concept of \emph{weak separatedness} introduced in \cite{AlpSmyVdW}. In what follows, we say that a morphism $f:X\rightarrow Y$ is \emph{generically \'etale} if there exists a dense open $U\subset X$ such that $f\vert_U$ is \'etale. 
\begin{definition}
    We say that an algebraic stack $\cX$ over $S$ is \emph{almost topologically} $\mathsf{S}$-\emph{complete} (over $S$) if for any complete dvr $R$ with fraction field $Q$ and residue field $k$ and commutative diagram 
    $$
    \begin{tikzcd}
    \spec Q \arrow[r] \arrow[d, hook] & \cX \arrow[d, "\Delta"] \\
    \spec R \arrow[r, "{(f_1, f_2)}"]            & \cX \times_S \cX         
    \end{tikzcd}
    $$
    there exists an extension of fields $L/k$ with $L$ algebraically closed such that $\overline{\{f_1(0)\}} \cap \overline{\{f_2(0)\}} \neq \emptyset$ in $\cX_L:=\cX \times_S \spec L$. Moreover, we say that $\cX$ is \emph{topologically $\mathsf{S}$-complete} (over $S$) if for any finite generically \'etale morphism $\cX' \rightarrow \cX$, the algebraic stack $\cX'$ is almost topologically $\mathsf{S}$-complete (over $S$). 
\end{definition}

\begin{remark}\label{rem:locally-red-case}
    Notice that if $\cX$ is locally reductive and of finite type over $S$, in the definition of almost topologically $\mathsf{S}$-complete the conclusion can be made stronger: namely there exists two morphisms $d_i:\Theta_L \rightarrow \cX$ for $i=1,2$ such that $d_1(0)\simeq d_2(0)$ is a closed point of $\cX_L$. This follows from \Cref{lem:locally-reductive-case}.
\end{remark}

We are going to show that topological $\mathsf{S}$-completeness is equivalent to $\mathsf{S}$-completeness, in the locally reductive and affine diagonal case. Before that, we recall a simple fact to construct extensions of complete dvrs.

\begin{remark}\label{rem:ext-dvr}
    Given a complete dvr $R$ with residue field $k$ and an arbitrary extension $L/k$ of fields, there exists a complete dvr $R'$ and a weakly unramified extension $R\subset R'$ (see \cite[\href{https://stacks.math.columbia.edu/tag/09E4}{Tag 09E4}]{stacks-project} for the definition of weakly unramified) such that the morphism induced between the residue fields is the extension $k\subset L$ . The existence of such an extension can be proved easily by mimicking the proof of \cite[\href{https://stacks.math.columbia.edu/tag/0328}{Tag 0328}]{stacks-project}.
\end{remark}

We are finally ready for the main proposition. It is important to us to remark that the following result was discovered during a conversation of the third author with David Rydh, who we thank immensely for all the time invested in conversation with the three authors. 

\begin{proposition}\label{prop:topolog-implies-S-complete}
    Let $\cX$ be a s-locally reductive algebraic stack, of finite type over $S$. Suppose that $\cX$ is topologically $\mathsf{S}$-complete. Then it verifies the existence part of the valuative criterion for $\mathsf{S}$-completeness up to (weakly unramified) extensions of (complete) dvrs.
\end{proposition}

\begin{proof}
     Recall that it is enough to prove the existence part of $\mathsf{S}$-completeness for complete dvrs (see  \cite[Lemma 3.41(1)]{ExistenceOfModuli}). We start with a complete dvr $R$ with residue field $k$ and fraction field $Q$ and a morphism $\STo_R \rightarrow \cX$, or equivalently a commutative diagram 
    $$
    \begin{tikzcd}
    \spec Q \arrow[r] \arrow[d]      & \cX \arrow[d, "\Delta"] \\
    \spec R \arrow[r, "{(f_1,f_2)}"] & \cX \times_S \cX.         
    \end{tikzcd} 
    $$
    By the topological $\mathsf{S}$-completeness (and \Cref{rem:locally-red-case}), we get an extension of fields $L/k$ and two morphisms $d_1,d_2:\Theta_{L}\rightarrow \cX$ such that $d_1(1)=f_1(0)$, $d_2(1)=f_2(0)$ and $x_0:=d_1(0)=d_2(0)$ is a closed point in $\cX_{L}$. Since, we want to prove the existence part of the valuative criterion up to weakly unramified extensions of dvrs, \Cref{rem:ext-dvr} allows us to extend the field $k$ arbitrarily. Therefore, for simplicity, we will just avoid writing down the extensions, and from now on $k$ will be an algebraically closed field. Let now $y_0 \in \cX$ be a closed point in the closure of $\{ x_0\}$, and let $u:\cU \rightarrow \cX$ be a representable separated \'etale quotient presentation of $\cX$ around $y_0$. 
    Since $\cX$ is quasi-separated and \(\cU\) is quasi-compact, $u$ is quasi-compact thus quasi-finite. We can then apply Zariski Main Theorem (see for instance Theorem 16.5 of \cite{LauMorBai}) to get the commutative diagram
    $$
    \begin{tikzcd}
    \cU \arrow[r, hook] \arrow[rd, "u"'] & \cV \arrow[d, "v"] \\
                                    & \cX               
    \end{tikzcd}
    $$
    where  $v$ is finite, and $\cU$ is a dense open substack of $\cV$ (we can always take the closure of $\cU$ in $\cV$). Since $y_0$ is in the image of the morphism $u$, the same is true for $x_0$. Thanks to the \'etaleness of $u$ we can lift the morphism $d_1$ (respectively $f_1$) to a morphism $c_1:\Theta_{k} \rightarrow \cU$ where we define $w_0:=c_1(0)$ (respectively $h_1:\spec R \rightarrow \cU$ such that $h_1(0)=c_1(1)$). 
    To construct \(c_1\), note that the pullback of \(u:\cU\to \cX\) along \(B\mathbb{G}_m\subset \Theta_k\to \cX\) is a disjoint union of \(B\mathbb{G}_m\)'s, as \(u\) is \'etale  and \(k\) is algebraically closed, so we may choose a section (since $u$ is representable), lift all the thickenings thanks to \'etaleness and then use coherent completeness of the pair $(\Theta,B\Gm)$. The existence of \(h_1:\Spec R\to \cU\) follows similarly.
    Moreover, the finiteness of $v$ allows us to lift the morphism $f_2$ to a morphism $h_2:\spec R \rightarrow \cV$ such that $h_2(1)=h_1(1) \in \cU$. Therefore we have a morphism $(h_1,h_2):\STo_R \rightarrow \cV$ given by gluing the two morphisms $h_1$ and $h_2$. Since $\cX$ is topologically $\mathsf{S}$-complete and $v$ is finite and generically \'etale, the same is true for $\cV$, thus we get two morphisms $b_1,b_2:\Theta_{k}\rightarrow \cV$ such that $b_i(1)=h_i(0)$ for $i=1,2$ and $b_1(0)=b_2(0)$ (this is again \Cref{rem:locally-red-case} and \Cref{lem:fin-preserve-local-red}). To help visualizing the combinatorics of the specializations, we have the following diagram
    $$
    \begin{tikzcd}
        w_0           & h_1(0)=b_1(1)=c_1(1) \arrow[ld, "b_1", dashed] \arrow[l, "c_1", dashed] &             \\
    b_1(0)=b_2(0) &                                                                        & h_1(1)=h_2(1)   \arrow[lu, "h_1"'] \arrow[ld, "h_2"] \\
    & h_2(0)=b_2(1) \arrow[lu, "b_2", dashed]                                &                                             
    \end{tikzcd}
    $$
    where the solid arrows represents specializations over $R$ while the dashed arrows are isotrivial degenerations. Notice that, if $b_1(0)=b_2(0) \in \cU\subset \cV$, then the morphism $(h_1,h_2)$ factors through $\cU$, which is $\mathsf{S}$-complete since it has an affine adequate moduli space. Composing with the morphism $u$, we win.

    Therefore, it is enough to prove that $b_1(0)=b_2(0) \in \cU$. Notice that any morphism from $\Theta_k$ induces a morphism from $\spec (k[[t]])$ by composition, therefore we can see $c_1$ and $b_1$ as two morphisms from  $\spec (k[[t]])$ which agree on the generic point. Topological $\mathsf{S}$-completeness gives us again two morphisms $a,a':\Theta_{k}\rightarrow \cV $ such that $a(1)=w_0$, $a'(1)=b_1(0)$ and $a(0)=a'(0)$. We end up with a diagram of specialization
    $$
    \begin{tikzcd}
     & w_0 \arrow[ld, "a", dashed]     &                                                                    \\a(0)=a'(0) &                                 & c_1(1)=b_1(1) \arrow[lu, "c_1"', dashed] \arrow[ld, "b_1", dashed] \\ & b_1(0) \arrow[lu, "a'", dashed] &     
    \end{tikzcd}
    $$
    inside $\cV_k:=\cV\times_S \spec k$ which tells us it is enough to prove that $a(0) \in \cU_k:=\cU \times_S \spec k$. Since $a(1)=w_0 \in \cU_k$, it is enough to prove that $a(0)=a(1)$.

    Consider the morphism $v\circ a: \Theta_{k} \rightarrow \cX_k$. By construction, $(v \circ a)(1)=x_0$, which is a closed point in $\cX_k$, thus the morphism $v\circ a$ factors through the residual gerbe of $x_0$. This gives us that $a: \Theta_{k} \rightarrow \cV$ factors through a finite stack over the residual gerbe of $x_0$. Since $\Theta_k$ is connected, it means that the topological image is one point, thus $a(0)=a(1)$. This concludes the proof.
\end{proof}    

Before going forward, let us discuss the finiteness assumptions. 

\begin{remark}\label{rem:disc-finite-assum}
    First of all, notice that we assumed that $\cX$ is locally of finite type over $S$ only to be able to apply \cite[Lemma 3.24]{ExistenceOfModuli} in \Cref{lem:locally-reductive-case} and thus be able to produce isotrivial degenerations (as it happens for normal specializations). Regarding the relative quasi-compactness, we tried to avoid using it, but we did not manage to. The only obstruction is a proof of \Cref{lem:locally-reductive-case} without the quasi-compactness. We did not manage to prove that if $\cX$ is locally reductive, then every point in the geometric fiber $\cX_s$ over $s\in S$ has a closed point in its closure. 

    Nevertheless, notice that both the assumptions are used in the proof of \Cref{lem:locally-reductive-case}. Indeed, it is possible to rewrite the proof of \Cref{prop:topolog-implies-S-complete} avoiding the use of $\Theta$ as a $0$-dimensional dvr and thus obtain the exact same result without the stack being of finite type. Such a proof relies on the language of \emph{topological moduli space}, thus we decided to leave it out of this elaborate, as it will appear in the future work of David Rydh on topological moduli spaces. 
\end{remark}

Using \Cref{prop:topolog-implies-S-complete}, we will prove two general results, which turn to be useful in dealing with $\mathsf{S}$-completeness. The first result allows us to check the existence part of the valuative criterion of $\mathsf{S}$-completeness ``generically" (see definition below) and we will spend the rest of this section proving it. We leave the other result for the next section. Let us now give the precise definition of generic $\mathsf{S}$-completeness for an algebraic stack over a base $S$. We take the opportunity to remind that every stack (and algebraic space) in the coming discussion is quasi-separated and locally noetherian.

\begin{definition}
    We say that an algebraic stack $\cX$ is \emph{generically} $\mathsf{S}$-complete (over $S$) if the valuative criterion for $\mathsf{S}$-completeness holds with the extra assumption that the morphism $\spec Q \rightarrow \cX$ lands in the set ${\rm Irr}(\cX)$ of generic points of irreducible components of $\cX$.
\end{definition}

\begin{lemma}\label{lem:fin-gen-flat}
    The property of being generically $\mathsf{S}$-complete is stable by composition with finite generically \'etale morphisms. 
\end{lemma}

\begin{proof}
 It is enough to notice that finite morphisms are $\mathsf{S}$-complete and generically \'etale morphisms (indeed flatness is enough) sends  (the generic points of) irreducible components to irreducible components.
\end{proof}

\begin{lemma}\label{lem:gen-S-com-implies-top-S-com}
Let $\cX$ be an algebraic stack. If $\cX$ is generically $\mathsf{S}$-complete (over $S$), then $\cX$ is topologically $\mathsf{S}$-complete (over $S$). 
\end{lemma}
\begin{proof}
     By \Cref{lem:fin-gen-flat}, it is enough to show that $\cX$ is almost topologically $\mathsf{S}$-complete. We start with a morphism $\STo_R \rightarrow \cX$, or equivalently a commutative diagram 
    $$
    \begin{tikzcd}
    \spec Q \arrow[r] \arrow[d]      & \cX \arrow[d, "\Delta"] \\
    \spec R \arrow[r, "{(f_1,f_2)}"] & \cX \times \cX.         
    \end{tikzcd} 
    $$
    Since $(f_1(0),f_2(0))$ is in the closure of the image of $\Delta$, we know that there exists a  dvr $R'$ and a morphism $(g_1,g_2):\spec R' \rightarrow \cX \times \cX$ such that $f_i(0)=g_i(0)$ for $i=1,2$ and $(g_1,g_2)(1)$ is the image of a point in ${\rm Irr}(\cX)$ (see\cite[Proposition 7.2.1]{LauMorBai}). Thus, we can assume we have a diagram as above for $R'$, and by construction $\spec Q' \rightarrow \cX$ lands in ${\rm Irr}(\cX)$. Therefore, by generic $\mathsf{S}$-completeness there exists a morphism $G:\ST_{R'} \rightarrow \cX$ extending the morphism $(g_1,g_2)$ and thus the closures of the two points $f_1(0)$ and $f_2(0)$ intersect non-trivially. 
\end{proof}

Finally, we are going to prove that generic $\mathsf{S}$-completeness implies $\mathsf{S}$-completeness in the affine diagonal case. 

\begin{proposition}\label{prop:gen-S-completeness}
    Let $\cX$ be a locally reductive algebraic stacks with affine diagonal which is of finite type over an algebraic space $S$. Then $\cX$ is generically $\mathsf{S}$-complete if and only if it is $\mathsf{S}$-complete.
\end{proposition}

\begin{proof}
    The ``if" statement is clear. Since affine implies $\mathsf{S}$-complete, \Cref{rem:s-locally-reductive} gives us that $
    \cX$ is s-locally reductive and the uniqueness part of $\mathsf{S}$-complete hold. \Cref{prop:topolog-implies-S-complete} and \Cref{lem:gen-S-com-implies-top-S-com} ensure the existence part of $\mathsf{S}$-completeness up to extension of dvrs. Because $\cX$ has affine diagonal, we have that the existence part holds without need to extend (see \cite[Lemma 3.41(2)]{ExistenceOfModuli} and we win. 
\end{proof}

One may wonder if the result holds if $\cX$ has $\mathsf{S}$-complete diagonal, instead of affine. While the uniqueness would be verified, it is not clear the existence part of $\mathsf{S}$-completeness up to extensions would be enough, since the proof of \cite[Proposition 3.41(2)]{ExistenceOfModuli} relies heavily on the affine diagonal. For the rest of the section, we will try to advocate (ending with a slight generalization of \Cref{prop:gen-S-completeness}) why we believe that having $\mathsf{S}$-complete diagonal could be enough to prove that generic $\mathsf{S}$-completeness implies $\mathsf{S}$-completeness. We start by recalling an alternative description of $\mathsf{S}$-completeness: it was introduced in \cite[Proposition 3.42]{ExistenceOfModuli}, in a slightly different form.

\begin{remark}\label{rem:S-completeness-revisited}
 Everything will be over the base $S$. Let us start by considering the commutative diagram
    $$\begin{tikzcd}
    \bA^1     \arrow[r, shift left, "{(1,\operatorname{Id})}"]  \arrow[r, shift right, "{(\operatorname{Id},1)}"']  & \bA^2 \arrow[r, "m"] & \bA^1
    \end{tikzcd}$$
    where $m$ is the multiplication map. The morphisms are equivariant with respect to the following diagram of abelian groups
    $$\begin{tikzcd}
    \bG_m     \arrow[r, shift left, "{(1,\operatorname{Id})}"]  \arrow[r, shift right, "{(\operatorname{Id},1)}"']  & \bG_m^2 \arrow[r, "m"] & \bG_m
    \end{tikzcd}$$
    where $\bG_m$ acts with weight $1$ on $\bA^1$ on $\bG_m^2$ acts with weights $((1,0),(0,1))$ on $\bA^2$. By abuse of notation, we will denote by $m$ both the multiplication morphisms above, as well as the induced one at the level of quotient stacks. 

    Taking the quotient, we get the commutative diagram
    $$\begin{tikzcd}
    {\Theta \coloneq [\bA^1/\bG_m]}     \arrow[r, shift left, "{(1,\operatorname{Id})}"]  \arrow[r, shift right, "{(\operatorname{Id},1)}"']  & \Theta^2=[\bA^2/\bG_m^2] \arrow[r, "m"] & \Theta=[\bA^1/\bG_m];
    \end{tikzcd}$$
    the morphism $m$ coincides with the good moduli space morphism $\ST_R \rightarrow \spec R$ when we consider $R$ to be the $0$-dimensional dvr $\Theta$. More specifically, $\ST_R \rightarrow \spec  R$ can be obtained pulling back $m$ through the morphism $e:\spec R \rightarrow \Theta$, which sends the variable $t$ in $\bA^1$ to the uniformizer $\pi$ of $R$. 

    Finally, applying the Hom-stack functor $\Hom_{\Theta}(-,\cX \times \Theta)$ (viewing \(\Theta\) and \(\Theta^2\) as stacks over \(\Theta\) respectively via the identity and the multiplication map) to the commutative diagram above, we get
     $$\begin{tikzcd}
     \cX \times \Theta  \arrow[r, "m^*"]   & \Hom_{\Theta}(\Theta^2,\cX \times \Theta)  \arrow[r, "s"] &(\cX \times \Theta) \times_{\Theta} (\cX \times \Theta);
    \end{tikzcd}$$
    where $s$ corresponds to the pair of morphisms induced by $(1,\Id)$ and $(\Id,1)$, thus $s\circ m^*$ is the diagonal morphism. Before going forward, we should mention that it is not clear a priori that the Hom-stack is algebraic. Indeed the morphism $m$ is a good moduli space morphism, but Theorem 10.17 in \cite{AlpHalRyd} is only stated when the target of the morphism is an algebraic space. Nevertheless, if one consider the pullback of $S(\cX)/\Theta$ along the $\bG_m$-torsor $\bA^1 \rightarrow \Theta$, we get $S(\cX)\times_{\Theta}\bA^1 \simeq {\rm Map}_{\bA^1}([\bA^2/\bG_m], \cX)$ which corresponds to the version of $S(\cX)$ in \cite[Proposition 3.42]{ExistenceOfModuli}, and it representable by an algebraic stack. Since $S(\cX)\times_{\Theta}\bA^1 \rightarrow S(\cX)$ is smooth, surjective and representable, we can apply \cite[\href{https://stacks.math.columbia.edu/tag/05UL}{Tag 05UL}]{stacks-project} and we get the algebraicity. Moreover, as in the proof of \cite[Proposition 3.42]{ExistenceOfModuli}, the morphism $s$ is representable and locally of finite type. Notice that we are not claiming any finiteness  condition on $s$: indeed we only know it has quasi-separated diagonal. In fact, we know it is not quasi-compact, as pointed out in \emph{loc.cit.}
    
    The valuative criterion for $\mathsf{S}$-completeness can be rephrased as a valuative criterion for dvrs: an algebraic stack satisfies the existence part (respectively the uniqueness part) of the valuative criterion for $\mathsf{S}$-completeness if and only if for every dvr $R$ and every commutative diagram of solid arrows
    $$
    \begin{tikzcd}
    \spec Q \arrow[dd, hook] \arrow[r]                    & \cX\times \Theta \arrow[d, "m^*"]            \\
    &S(\cX):= {\Hom_{\Theta}(\Theta^2,\cX\times \Theta)} \arrow[d, "s"] \\
    \spec R \arrow[r] \arrow[rd, "e"'] \arrow[ru, dashed] & (\cX\times \cX)\times \Theta \arrow[d]       \\
     & \Theta                             \end{tikzcd}
    $$
    there exists (respectively there exists at most one, up to isomorphisms) a dotted arrow which makes the whole diagram commute. The morphism $e:\spec R \rightarrow \Theta$ is determined by the association $t\mapsto \pi$ where $t$ is the coordinate of $\bA^1$ and $\pi$ is a uniformizer of $R$. Notice that $\spec Q \rightarrow \cX \times \Theta$ factors through the open $\cX \subset \cX \times \Theta$ because of the morphism $e$. Nevertheless, it is good to remind that, as stated, it is not a valuative criterion for the morphisms $s$. We are only checking the lifting for ``horizontal degenerations'', namely not contained in any of the two fibers over $\Theta$. Indeed, if we suppose $s$ is universally specializing (i.e. it verifies the existence part of the valuative criterion), then the diagonal of $\cX$ would be universally closed (because $\cX$ is quasi-separated), which would be too strong for $\mathsf{S}$-completeness.

    Moreover, the morphism $m^*$ is a monomorphism. Indeed, \(m\) is a retraction thus \(m^*\) is a section, and we believe (although we do not prove it) that it is a dense open embedding. We leave it to the interested reader.
\end{remark}

Finally, we will explain how to \emph{potentially} show that, in the case of $\mathsf{S}$-complete diagonal, it is enough to check the existence part of $\mathsf{S}$-completeness up to arbitrary extensions of dvrs. 

\begin{remark}\label{rem:S-complete-diagonal is enough}
    Let us start with a diagram as in \Cref{rem:S-completeness-revisited}
    $$
    \begin{tikzcd}
    \spec Q \arrow[dd, hook] \arrow[r]                    & \cX\times \Theta \arrow[d, "m^*"]            \\
     &S(\cX):= {\Hom_{\Theta}(\Theta^2,\cX\times \Theta)} \arrow[d, "s"] \\
    \spec R \arrow[r] \arrow[rd, "e"'] \arrow[ru, dashed] & (\cX\times \cX)\times \Theta \arrow[d]       \\
    & \Theta                                      
    \end{tikzcd}
    $$
    and suppose we have the existence of the dotted arrow up to an arbitrary extension of dvrs $R\subset R'$. The idea is to use faithfully flat descent on the morphism $\spec R' \rightarrow \spec R$ to show that the morphism $\spec R' \rightarrow S(\cX)$ descend to a morphism $\spec R \rightarrow S(\cX)$. First of all, notice that the diagonal of $s:S(\cX) \rightarrow (\cX \times \cX) \times \Theta$ is a monomorphism since $s$ is representable, which implies it is enough to check that the two morphisms 
    $$\begin{tikzcd}
    \spec (R' \otimes_R R') \arrow[r, shift left] \arrow[r, shift right] & \spec R' \arrow[r] & S(\cX)  \end{tikzcd}$$
    are isomorphic. Assuming $\cX$ is quasi-separated, the only obstruction to a proof of the statement is the \emph{quasi-separatedness} of the morphism $s$ (which we know is not quasi-compact). Indeed, if $s$ is quasi-separated
    \begin{itemize}
        \item we can reduce to the case when $m^*$ is dense, by considering the schematic closure $\cS$ of the image  of $m^*$ in $S(\cX)$: $s$ quasi-separated implies $m^*$ quasi-compact therefore the image of $m^*$ is dense in $\cS$;
        \item by the uniqueness part of $\mathsf{S}$-completeness, we know that the morphism $s$ restricted to $\cS$ is separated: more specifically, we know that for a quasi-separated representable morphism, separatedness can be checked generically (this is  \cite[\href{https://stacks.math.columbia.edu/tag/089G}{Tag 089G}]{stacks-project}), thus, since $m^*$ is dominant and the diagonal of $\cX$ is separated, we conclude that the restriction of $s$ to $\cS$ is separated. 
    \end{itemize}

    We have two morphism
     $$\begin{tikzcd}
    \spec (R'\otimes_{R}R)' \arrow[r, shift left] \arrow[r, shift right]  & \cS\end{tikzcd}$$
    which agree on $(\cX \times \cX)\times \Theta$ and on a dense open of $\spec (R'\otimes_{R}R')$. Since $s:\cS \rightarrow (\cX \times \cX)\times \Theta$ is separated, we know that the equalizer morphism $$ E:=\spec (R'\otimes_R R') \times_{\cS \times_{s} \cS} \cS \subset \spec (R'\otimes_R R')  $$
    is a closed embedding. By construction, the two morphisms agree on the open subset $\spec(Q'\otimes_Q Q')$ of $R'\otimes_R R'$, where $Q$ and $Q'$ are the fraction fields of $R$ and $R'$. Therefore, we have that $\spec(Q'\otimes_Q Q') \subset E$. Moreover, thanks to the flatness of the extension, we have that $R'\otimes_R R' \subset Q'\otimes_Q Q' $, thus $E=R'\otimes_R R'$ and we win.
\end{remark}

We do not know if $s$ is quasi-separated, yet. Nevertheless, the discussion in \Cref{rem:S-complete-diagonal is enough} helps us slightly generalizing \Cref{prop:gen-S-completeness} as follows.
\begin{proposition}
    \label{prop:gen-S-completeness-general-version}
     Let $\cX$ be locally reductive algebraic stack with quasi-affine and $\mathsf{S}$-complete diagonal which is of finite type over an algebraic space $S$. Then $\cX$ is generically $\mathsf{S}$-complete if and only if it is $\mathsf{S}$-complete.
\end{proposition}
\begin{proof}
    By \cite[Theorem 10.17]{AlpHalRyd}, \(S(\cX)\) has quasi-affine diagonal if \(\cX\) does, in particular it is quasi-separated, making the conditional discussion above unconditional.
\end{proof}   
Notice that the quasi-affineness is only used to ensure the quasi-separatedness of $S(\cX)$ (see \cite[Theorem 10.17]{AlpHalRyd}). If Theorem B.1 in \cite{CoherentTannaka} can be generalized to flat good moduli space morphisms, then the quasi-separatedness of $s$ would follow. More specifically, we conjecture the following statement.

\begin{conjecture}\label{conj:quasi-separatedness}
    Let $\cX$ be a quasi-separated algebraic stack. Then the stack $S(\cX):=\Hom_{\Theta}(\Theta^2, \cX\times \Theta)$ is quasi-separated.
\end{conjecture}

As corollary of \Cref{conj:quasi-separatedness}, we get the following result. Again, we remind that we are working in the category of locally noetherian quasi-separated algebraic stacks.

\begin{corollary}\label{conj:up-to-extensions}
     Let \(\cX\) be an algebraic stack with $\mathsf{S}$-complete diagonal and assume that \Cref{conj:quasi-separatedness} holds. Then the existence part of $\mathsf{S}$-completeness holds if and only if it does after arbitrary extensions of dvr's. 
\end{corollary}

Moreover, we get the following corollary, as a consequence of \Cref{conj:up-to-extensions}, together with \Cref{rem:disc-finite-assum}.

\begin{corollary}\label{conj: general}
     Let $\cX$ be a locally reductive algebraic stack with $\mathsf{S}$-complete diagonal over an algebraic space $S$ and assume that \Cref{conj:quasi-separatedness} holds. Then $\cX$ is $\mathsf{S}$-complete (over $S$) if and only if it is generically $\mathsf{S}$-complete (over $S$).
\end{corollary}

This mirrors perfectly what happens between separatedness and universal closedness.

\subsection{Weak \texorpdfstring{$\mathsf{S}$}{S}-completeness}\label{sub:weak-S-complete}

We recall that   
\[\operatorname{ST}_R=[\operatorname{Spec }\left(R[s,t]/(st-\pi)\right)\setminus 0/\mathbb{G}_m]\cong \operatorname{Spec }R\cup_{\operatorname{Spec }K}\operatorname{Spec }R\]
and
\[\overline{\operatorname{ST}}_R:=[\operatorname{Spec }\left(R[s,t]/(st-\pi)\right)/\mathbb{G}_m]\]
where \(\mathbb{G}_m\) acts on \(s\) with weight \(1\) and on \(t\) with weight \(-1\), as introduced in \cite[Section 2.B]{HM-Stacks} and \cite[Section 3.5]{ExistenceOfModuli}.

As the reader probably realized, proving $\mathsf{S}$-completeness can be particularly tricky. We will make use of \Cref{prop:topolog-implies-S-complete} one more time. Specifically, we will consider a weaker property, essentially introduced in the second part of \cite{ValCritUnstabStrat}, which we call \emph{weak $\mathsf{S}$-completeness}, and show that it implies $\mathsf{S}$-completeness for sufficiently nice stacks. 

Informally, a map from \(\overline{\operatorname{ST}}_R\) into an algebraic stack parametrizes a point, two different degenerations over the dvr $R$  from that point to two other points and a specified $\mathsf{S}$-equivalence between those points, given by two maps from \(\Theta\).
\begin{figure}[H]
		\caption{}
		\centering
		\includegraphics[width=0.6\textwidth]{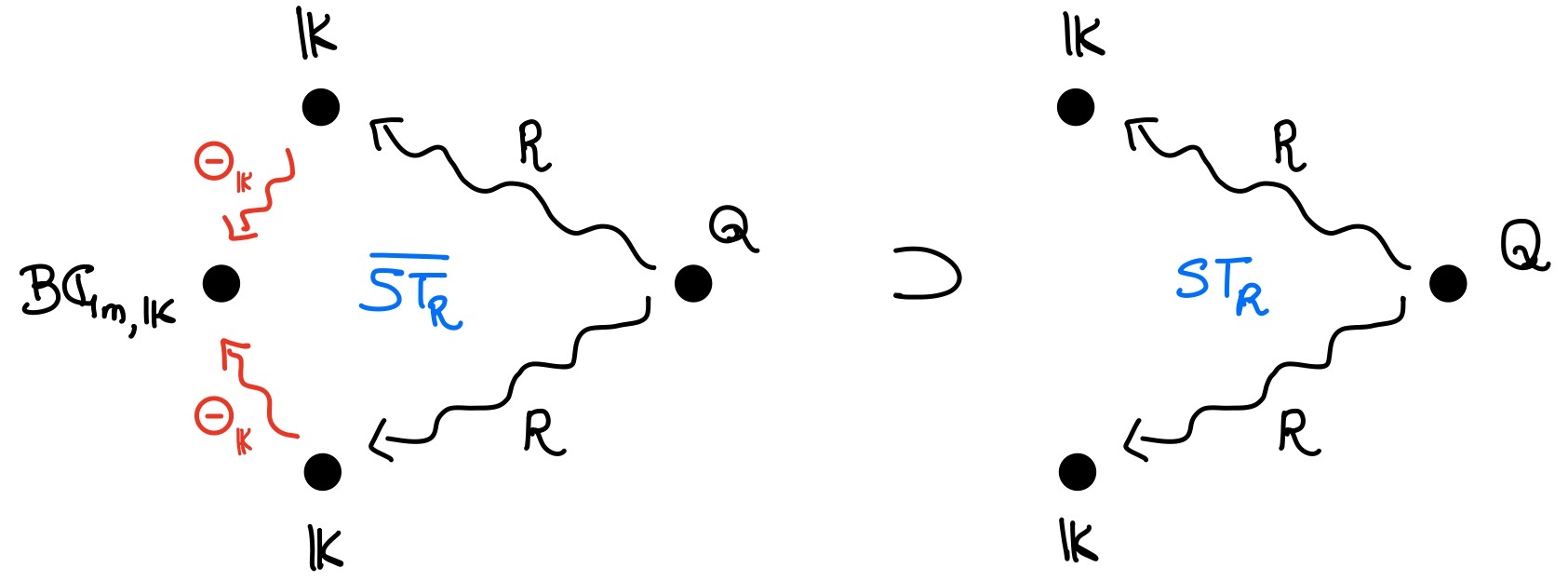}
		\label{fig:Chapter7_1}
\end{figure}
 In weak $\mathsf{S}$-completeness, one allows for a zig-zag of specified isotrivial degenerations.
\begin{definition}\label{def:S-n-stack}
   Let 
   \[\mathfrak{S}_{n,R}:=\overline{\operatorname{ST}}_R\cup_{\Spec R}\ldots \cup_{\Spec R} \overline{\operatorname{ST}}_R\]
   be the gluing of \(n\) copies of \(\overline{\operatorname{ST}}_R\) along \(\Spec R\) such that each \(\Spec R\subset \mathfrak{S}_n\) is an open in either one or two copies of \(\overline{\operatorname{ST}}_R\).
\end{definition}

We denote by $j_h:\ST_R(h)\subset \fS_{n,R}$ the open embedding associated to the $h$-th copy of $\ST_R$. There is an unique open immersion \(j:\operatorname{ST}_R\subset \mathfrak{S}_{n,R}\) such that the two copies of \(\Spec R\subset \operatorname{ST}_R\subset \mathfrak{S}_{n,R} \) 

\begin{itemize}
    \item factor respectively through at least one copy of $\STo_R \subset \fS_{n,R}$;
    \item are included respectively in exactly one copy of \(\overline{\operatorname{ST}}_R\subset \mathfrak{S}_{n,R}\). 
\end{itemize}

We have that the open substack $\STo_R$ associated to $j$ intersects non-trivially only $\ST(1)$ and $\ST(n)$ (in a copy of $\Spec R$).   

\begin{figure}[H]
		\caption{}
		\centering
		\includegraphics[width=0.6\textwidth]{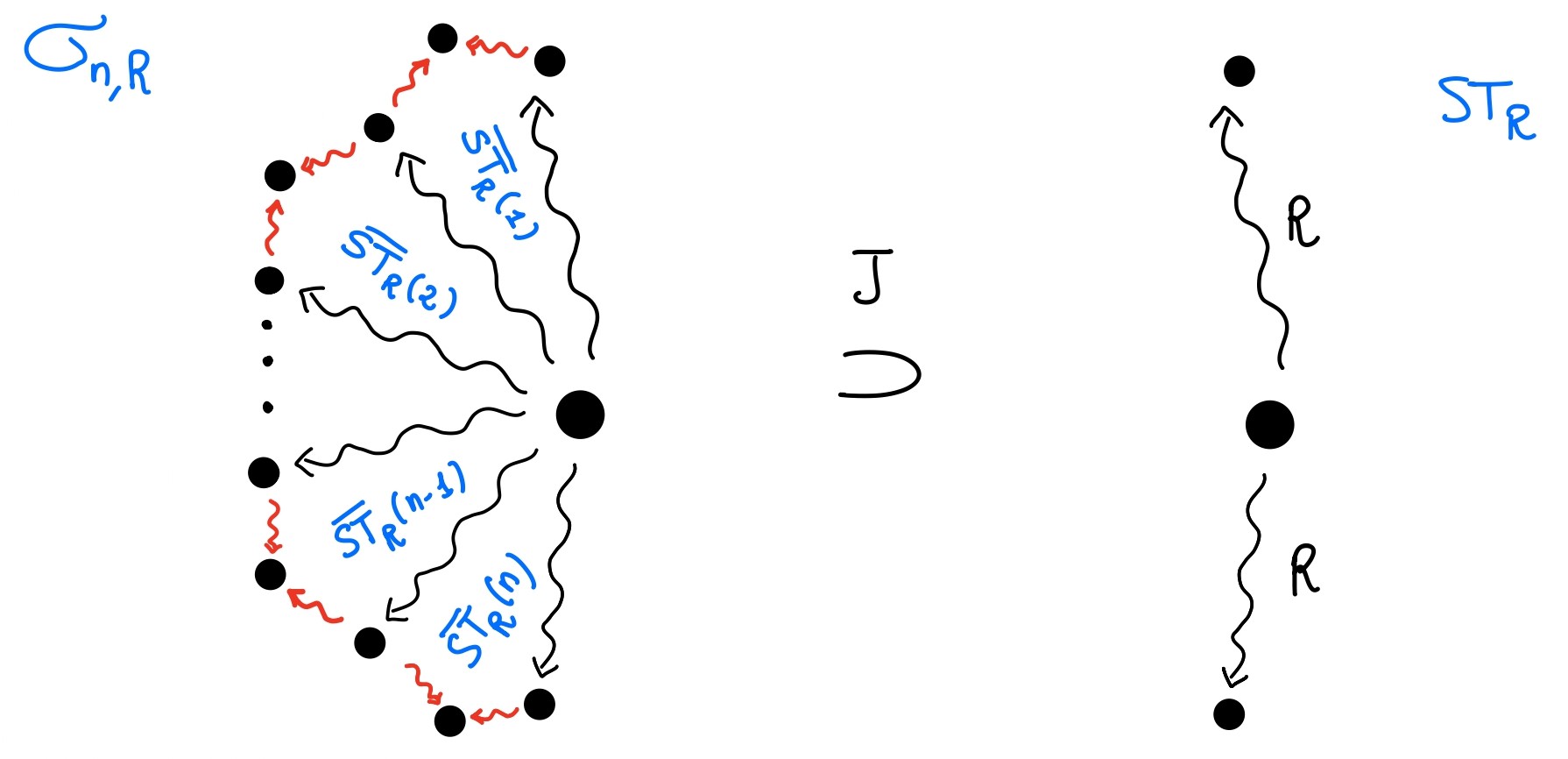}
		\label{fig:Chapter7_2}
\end{figure}

 We also get a structural morphism $\fS_{n,R}\rightarrow \spec R$.

Finally, we denote by $\fS_{n,R}^{\circ}\subset \fS_{n,R}$ the open complement of the stacky points of $\fS_{n,R}$, which is the local model of the line with \(n+1\) origins, i.e. \(\Spec R\cup_{\Spec Q}\ldots \cup_{\Spec Q}\Spec R.\). 

\begin{remark}
    Let $f:\fS_{n,R}\rightarrow \cZ$ be any morphism where $\cZ$ is an algebraic stack locally of finite presentation and quasi-separated over a quasi-separated algebraic space. If $\cZ$ has quasi-finite diagonal, then $f$ factors through the structural morphism $\fS_{n,R}\rightarrow \spec R$. This follows from the fact that the restriction $f\circ j_h:\ST_R(h)\subset \fS_{n,R} \rightarrow \cZ$ factors through the $\ST_R\rightarrow \spec R$, which is a consequence of Lemma 3.45 of \cite{ExistenceOfModuli}.
\end{remark}

We recall again that, since we are discussing valuative criteria for dvrs, we restrict ourselves to the category of locally noetherian, quasi-separated algebraic stacks.

\begin{definition}\label{def:S-n-complete}
     We say that an algebraic stack \(\mathcal{X}\) over an algebraic space \(S\) is weakly $\mathsf{S}$-complete if for all solid commutative diagrams 
\[\begin{tikzcd}
	& {\operatorname{ST}_R} & {\mathcal{X}} \\
	{\mathfrak{S}_{n,R}} & \spec R & S
	\arrow[from=1-2, to=1-3]
	\arrow[from=1-2, to=2-2]
	\arrow[from=1-3, to=2-3]
	\arrow[from=2-2, to=2-3]
    \arrow[ from=2-1, to=2-2]
    \arrow["j"', from=1-2, to=2-1]
    \arrow[dotted, from=2-1, to=1-3]
\end{tikzcd}\]
there exists an integer $n$ and a dotted arrow as above making the diagram commute, up to an extension $R\subset R'$ of dvrs.
\end{definition}

\begin{remark}
    Contrary to the definition of $\mathsf{S}$-completeness given in \cite{ExistenceOfModuli}, the definition of weak $\mathsf{S}$-completeness is stated only for morphisms to algebraic spaces. The reason is that there are several possible extensions to arbitrary morphisms, depending on what is the diagram of solid arrows one would like to start with. We decide not to include a discussion regarding those as it seemed not relevant to this result. Nevertheless, all the notions we came up with agree in the case of a morphism to an algebraic space (or to an algebraic stack with quasi-finite diagonal).
\end{remark}

Notice that $\mathsf{S}$-completeness for the morphism $\cX\rightarrow S$ implies weak $\mathsf{S}$-completeness. Moreover, it is clear that weak $\mathsf{S}$-completeness is stable under base change for morphisms $S'\rightarrow S$ between algebraic space.

\begin{lemma}\label{lem:various-prop-S-n}
    Let $f:\cX\rightarrow \cY$ be a universally closed and affine morphism of locally noetherian algebraic stacks over an algebraic space $S$. If $\cY$ is weakly $\mathsf{S}$-complete, then $\cX$ is weakly $\mathsf{S}$-complete.
\end{lemma}

\begin{proof}
    First of all, suppose given a commutative diagram of solid arrows
    $$
    \begin{tikzcd}
    \STo_R \arrow[d] \arrow[r, "j"] & {\fS_{n,R}} \arrow[r]      \arrow[d, dashed] & \spec R\arrow[d] \\
    \cX \arrow[r,"f"]                         & \cY \arrow[r]                                    & S;            
    \end{tikzcd}
    $$
    and, because $\cY$ is weakly $\mathsf{S}$-complete, then we get the dashed arrow as above. Because $f$ is universally closed, we have that the morphism $\fS_{n,R}^{\circ}\subset \fS_{n,R}\rightarrow \cY$ can be lifted to a morphism $\fS_{n,R}^{\circ}\rightarrow \cX$ extending $\STo_R \rightarrow \cX$. Moreover, we have the following commutative diagram
    $$
    \begin{tikzcd}
    \STo_R(h) \arrow[d, hook] \arrow[r, hook] & {\fS_{n,R}^{\circ}} \arrow[r] \arrow[d, hook] & \cX \arrow[d,"f"] \\
    \ST_R(h) \arrow[r, hook]                  & {\fS_{n,R}} \arrow[r]                         & \cY          
    \end{tikzcd}
    $$
    where the left-hand side square is cartesian and $\STo_R(h)\subset \ST_R(h)$ is the $h$-th copy of $\ST_R$ in $\fS_{n,R}$. Because $f$ is affine, we can find a morphism $\ST_R(h)\rightarrow \cX$ extending the morphism $\STo_R(h)\rightarrow \cX$. The claim follows by gluing the morphisms found.
\end{proof}

\begin{lemma}
    Let $\cX$ be a locally reductive algebraic stack (with affine stabilizers) which is of finite type over an algebraic space $S$. If $\cX$ is $\Theta$-complete, for every geometric point $x_1:\spec k \rightarrow \cX$  there exists a unique closed point $x_0$ in the closure of $x_1$ in $\cX_k$ and a morphism $\Theta_k\rightarrow \cX_k$ such that the closed point of $\Theta_k$ maps to $x_0$. 
\end{lemma}

\begin{proof}
    This is a direct consequence of the proof of Lemma 3.24 and Lemma 3.25 of \cite{ExistenceOfModuli}, imitating the strategy adopted in  \Cref{lem:locally-reductive-case}. Notice that the quasi-compactness matters for this proof.
\end{proof}

\begin{corollary}\label{cor:theta-complete-implies-N-sep}
    Let $\cX$ be a locally reductive algebraic stack, of finite type over an algebraic space $S$. Suppose that $\cX$ is $\Theta$-complete and let $f_1,f_2:\Theta_k \rightarrow \cX_k$ two morphisms over a geometric point $\spec k\rightarrow S$.  Moreover, let $x_i^1\in \cX(k)$ (respectively  $x_i^0\in \cX(k)$ ) be the image of the generic point (respectively the closed point) of $\Theta_k$ through $f_i$ for $i=1,2$. If $x_1^1\simeq x_2^1$, then the closures of $x_1^0$ and $x_2^0$ have the same unique closed point.
\end{corollary}

\begin{proof}
    This is a simple consequence of the fact that $x_1^0$ and $x_2^0$ are contained in the closure of $x_1^1\simeq x_2^1$.
\end{proof}

We are ready to prove the main result of this subsection.
\begin{proposition}\label{prop:M-sep+N-sep-implies-top-complete}
   Let $\cX$ be a locally reductive algebraic stack of finite type over an algebraic space $S$. If $\cX$ is $\Theta$-complete and weakly $\mathsf{S}$-complete, then $\cX$ is topologically $\mathsf{S}$-complete.
\end{proposition}

\begin{proof}
    First of all, notice that both weak $\mathsf{S}$-completeness and $\Theta$-completeness lift along finite morphisms (see \Cref{lem:various-prop-S-n}), thus it is enough to prove almost topological $\mathsf{S}$-completeness. Let $R$ be a dvr with residue field $k$. By weak $\mathsf{S}$-completeness, given a morphism $f^{\circ}=(f_1,f_2):\STo_R \rightarrow \cX$ there exists an integer $n>0$ and a morphisms $f:\fS_{n,R}\rightarrow \cX$ extending $f^{\circ}$. If we restrict along the closed fiber of $\spec R \rightarrow S$, we get a morphisms $d:D_n \rightarrow \cX_k$ where $D_n$ is the fiber of the structural morphism $\fS_{n,R}\rightarrow \spec R$. Such a fiber corresponds to $2n$ morphisms $d_i:\Theta_k^{(i)}\rightarrow \cX$ such that $d_1(1)=f_1(0)$, $d_{2n}(1)=f_2(0)$, $d_{2i-1}(0)=d_{2i}(0)$, $d_{2i}(1)=d_{2i+1}(1)$ for every $1\leq i \leq n-1$ (this is the zig-zag we refer to before \Cref{def:S-n-stack}). Finally, we can apply \Cref{cor:theta-complete-implies-N-sep} to conclude.
\end{proof}

\begin{corollary}\label{cor:M-sep+N-sep-implies-S-complete}
    Let $f:\cX\rightarrow S$ be a locally reductive algebraic stack with affine diagonal which is of finite presentation, $\Theta$-complete and weakly $\mathsf{S}$-complete over an algebraic space S. Then $\cX$ is $\mathsf{S}$-complete over $S$.
\end{corollary}

\begin{proof}
This follows from \Cref{prop:M-sep+N-sep-implies-top-complete} together with \Cref{prop:topolog-implies-S-complete}.
\end{proof}

\begin{remark}
    It is again worth specifying that \Cref{prop:M-sep+N-sep-implies-top-complete} also holds without the ``finite type'' hypothesis, using a more refined topological proof, similarly to what was pointed out in \Cref{rem:disc-finite-assum}. Moreover, if \Cref{conj:quasi-separatedness} holds, we have that the statement of \Cref{cor:M-sep+N-sep-implies-S-complete} can be generalized as follows: let $\cX$ be a locally reductive algebraic stack with $\mathsf{S}$-complete diagonal over $S$; if $\cX$ is $\Theta$-complete and weakly $\mathsf{S}$-complete, then it is $\mathsf{S}$-complete.
\end{remark}

\subsection{Algebraic stabilization over \texorpdfstring{$\ST_R$}{ST\_R}}\label{sub:algebraic-stabilization}

In this subsection, we will show how the stabilization procedure of $A$-singularities can be carried out over $\ST_R$, which turns out to be incredibly useful in the proof of $\mathsf{S}$-completeness. This will be done in two steps essentially: we first state and prove an abstract stabilization result at the level of the (formal) deformation space; afterwards we show how to pass from the local picture to global picture and to provide the stabilization result at the level of the moduli stack of curves.

It is important to remark that the abstract stabilization result is not new. In fact, we are essentially applying Langton's algorithm to the case of a $\bG_m$-representation. See \cite[Theorem 6.3]{ExistenceOfModuli}.

\subsubsection*{Abstract stabilization}

Recall that given a morphism $f:\spec R \rightarrow \cX$ we denote by $f_1(0)$ (respectively $f_1(1)$) the image in $\cX$ of the closed point (respectively the generic point). The same notation will be used for morphisms from $\Theta$. Moreover, we denote by $j_1:\spec R\subset \ST_R$ and $j_2:\spec R\subset \ST_R$ the two open immersions corresponding to $t\neq 0$ and $s\neq 0$.

Before proving the main lemma of the section, we write down a remark which will be surprisingly useful.

\begin{remark}\label{rem:singular-ST-R}
Let $R$ be a dvr with uniformizer $\pi$. Consider the scheme $C_n:=\spec R[s,t](st-\pi^n)$ and let $\bG_m$ act on $C_n$ with weights $(1,-1)$ on $(s,t)$ and trivially on $\spec R$. Let $\cC_n$ be the algebraic quotient stack $[C_n/\Gm]$ and notice that the complement of $(s,t)=(0,0)$ is a copy of $\STo_R$. Then there exists a morphism $p_n:\ST_R\rightarrow \cC_n$ such that the composition
$$ \STo_R \subset \ST_R \rightarrow \cC_n$$
coincides with the open embedding described above. The morphism $p_n$ can be constructed in the following way: consider the morphism 
$$q_n:\spec R[s,t]/(st-\pi) \longrightarrow C_n:=\spec R[s,t](st-\pi^n)$$
such that $s\mapsto s^n$ and $t\mapsto t^n$. If we endow source and target with the $\bG_m$-action of weight $1$, we have that $q_n$ is equivariant with respect to the homomorphism $\bG_m\rightarrow \bG_m$ given by the association $\lambda\mapsto \lambda^n$. Therefore, after the quotient we obtain the desired morphism $p:\ST_R \rightarrow \cC_n$. Notice that $p$ is not representable: indeed it is a relative coarse moduli space morphism.  It gives rise to the cartesian diagram 
$$ \begin{tikzcd}
{\big[\spec \big(R[s,t]/(st-\pi)\big) / \mu_n\big]} \arrow[d] \arrow[r, "p_n'"] & C_n \arrow[d] \\
\ST_R \arrow[r]                                                             & \cC_n                   \end{tikzcd}
$$
where $\mu_n$ acts on $(s,t)$ with weights $(1,-1)$. Moreover, $p'_n$ is the coarse moduli space morphism which describes $C_n$ as a finite quotient singularity.
\end{remark}

Again, we recall that the following statement is an application of \cite[Theorem 6.3]{ExistenceOfModuli}. Nevertheless, since we need the condition $f_2(0) \notin V^{>}$ as it is in the statement, we rewrite the proof in this simpler case.

\begin{lemma}\label{lem:algebraic-ST-stabilization}
    Let $R$ be a dvr and $V$ be a finite dimensional $\bG_m$-representation with trivial isotypic component of weight $0$. Suppose given a morphism $f_1:\spec R \rightarrow V$ such that $f_1(0)\in V^{>}$ and $f_1(1)\notin V^{>}$. Then, up to extension of dvrs, there exists a commutative diagram
    $$
    \begin{tikzcd}
    \spec R \arrow[r, "j_1"', hook] \arrow[rr, "f_1", bend left] & \ST_R \arrow[r, "F"'] & {[V/\bG_m]}
    \end{tikzcd}
    $$
    such that $f_2(0):=(F\circ j_2)(0) \in (V^<\setminus 0)$ (and thus $f_2(0)\notin V^>)$.  
\end{lemma}

\begin{proof}
    First of all, we have that $V\simeq V^{>}\oplus V^{<}$ because the isotypic component of weight $0$ is trivial. Let $\mathbf{a}:=(a_1,\dots,a_k)$ (respectively $\mathbf{b}:=(b_1,\dots,b_h)$) be the vector of positive (respectively negative) weights of the $\bG_m$-representation $V^{>}$ (respectively $V^{<}$) of dimension $k$ (respectively $h$). Notice that we are not assuming that they are distinct. The morphism $f_1$ can be described as the vector $\{p_1,\dots,p_k,q_1,\dots,q_h\}$ in $R^{h+k}$. Let us denote by $\nu$ the discrete valuation associated to $R$. By hypothesis, $q_i$ is either $0$ or $\nu(q_i)\geq 1$, for every $i=1,\dots,h$. Moreover, there exists an index $i_0$ such that $\nu(q_{i_0})\geq 1$, because $f_1(1)\notin V^{>}$. First of all, we have that $\spec R \simeq [\spec R[t]_t/\bG_m]$ where $\bG_m$ acts on $t$ with weight $1$ and the morphism $f_1$ can be described as the $\bG_m$-equivariant morphism $\spec R[t]_t \rightarrow V$ given by the vector 
    $$ \{p_1 t^{a_1}, p_2 t^{a_2},\dots, p_k t^{a_k}, q_1 t^{b_1}, q_2 t^{b_2}, \dots, q_h t^{b_h}\}.$$
    Up to extending $R$ by taking a big enough root of its uniformizer, we can assume that either $q_i$ is $0$ or $\nu(q_i)$ is a multiple of $b_i$. Therefore, without loss of generalities, we can write $f_1$ as the $\bG_m$-equivariant morphism given by the vector 
    $$  \{p_1 t^{a_1}, p_2 t^{a_2},\dots, p_k t^{a_k}, (q_1/t)^{-b_1}, (q_2/t)^{-b_2}, \dots, (q_h/ t)^{-b_h}\}$$
    where again $q_i$ is either $0$ or $\nu(q_i)\geq 1$. Moreover, we still have $\nu(q_{i_0})\geq 1$. Let $n:=\min\{\nu(q_i)\vert q_i \neq 0\}\geq 1$; without loss of generality, we can assume $\nu(q_1)=n$. Then the morphism 
    $$ \spec R[t]_t \rightarrow V^{>}\oplus V^{<}$$
    factors through the subalgebra $R[t,\pi^{n}/t]\subset R[t]_t$. Therefore we get a $\bG_m$-equivariant morphism 
    $$ \spec R[t]_t \subset \spec \frac{R[s,t]}{(st-\pi^n)} \rightarrow V;$$
    if we quotient by $\bG_m$, we get the morphism $\cC_n\rightarrow [V/\bG_m]$: see \Cref{rem:singular-ST-R}. The same remark gives us the morphism $F:\ST_R\rightarrow [V/\bG_m]$ precomposing with $p_n:\ST_R \rightarrow \cC_n$. Finally, we need to check that $f_2:=F\circ j_2:\spec R \rightarrow [V/\bG_m]$ does not send the closed point of $\spec R$ to the closed subset $V^{>}$.  By construction, we know that the morphism $F:\ST_R\rightarrow V$ is determined by the vector   
    $$  \{p_1 t^{na_1}, p_2 t^{na_2},\dots, p_k t^{na_k}, s^{-nb_1}, q_2's^{-nb_2}, \dots, q_h' s^{-nb_h}\}$$
    for some $q_1',\dots,q_h' \in R$. Because $j_2$ corresponds to the open substack given by the equation $s\neq 0$¸ we can conclude. 
\end{proof}

\subsubsection*{Stabilization of $A_r$-stable curves}

In what follows, we are going to explain how to pass from the local result above to a global result in $\cM_{g,n}^r$, specifically \Cref{lem:stabilization-curve-case}.

Before proving the main lemma, we will recall a useful result, which will help us passing from the local picture to the global picture. The following lemma is a direct consequence of \cite[Lemma~4.42, ~4.45]{GMSArI}.

\begin{lemma}\label{lem:global-to-local-deg-odd}
    Let $r,s$ be positive integers such that $2\leq s\leq r$. Let $C_1$ be an $A_r$-stable curve over an algebraically closed field $k$ of genus $g$ and $p_1$ be an $A_{s}$-singularity. Then there exists an isotrivial family of $A_r$-stable curves $C\rightarrow \Theta_k$ such that 
    \begin{itemize}
        \item its generic fiber is isomorphic to $C_1$;
        \item if $s=2h+1$, its closed fiber $C_0\rightarrow \cB \Gm$ can be constructed gluing (nodally) the stabilization of the pointed normalization of $C_1$ at $p_1$ with the $2$-pointed odd atom $\Gamma_h$ of genus $h$; the $\Gm$ is identified with the automorphisms of $\Gamma_h$;
        \item if $s=2h$ is even, its closed fiber $C_0\rightarrow \cB \Gm$ can be constructed gluing (nodally) the stabilization of the pointed normalization of $C_1$ at $p_1$ with the $1$-pointed even atom $\Gamma_h$ of genus $h$; the $\Gm$ is identified with the automorphisms of $\Gamma_h$.
    \end{itemize}
\end{lemma}

We are ready to prove the (algebraic) stabilization result for the atomic case. 
\begin{lemma}\label{lem:stabilization-curve-case}
     Let $R$ be a dvr with residue field $k$, $r \geq 2$, and $f_1:\spec R \rightarrow \cM_{g,n}^r$ be a morphism such that $C_1(1):=f_1(1) \in \cM_{g,n}^{r-1}\subset \cM_{g,n}^r$. Moreover, let $C_1(0):=f_1(0)$ be an $A_r$-stable curve with an $A_r$-singularity $p$; then, up to an extension of dvrs, there exists a morphism $F:\ST_R\rightarrow \cM_{g,n}^r$ such that 
    \begin{itemize}
        \item $F\circ j_1=f_1$;
        \item if $r=2h+1$, then $C_2(0):=(F\circ j_2)(0)$ is a curve constructed gluing (nodally) the stabilization of the pointed normalization of $C_1(0)$ at $p$ with an hyperelliptic bridge $(\Gamma_h,q_1,q_2) \in \cH_{h,g_1^2}^{r-1,\circ}$;
        \item if $r=2h$, then $C_2(0):=(F\circ j_2)(0)$ is a curve constructed gluing (nodally) the stabilization of the pointed normalization of $C_1(0)$ at $p$ with an hyperelliptic tail $(\Gamma_h,q) \in \cH_{h,w}^{r-1,\circ}$;
        \item $F$ sends the closed point of $\ST_R$ to the curve $C_0$ described in \Cref{lem:global-to-local-deg-odd} (depending on the parity of $r$);
    \end{itemize}
    Moreover, if $C_1(0) \in \cU_{g,n}^r$, then the same is true for $C_0$ (and thus for $C_2(0)$).
\end{lemma}

\begin{proof}
    We will explicitly deal with the case $r=2h+1$. We leave it to the interested reader to check that the same exact idea works for $r=2h$.
    
    \Cref{lem:global-to-local-deg-odd} gives us a morphism $g:\Theta_{\overline{k}}\rightarrow \cM_{g,n}^r$ such that $g(1)\simeq C_1(0)$ and $C_0:=g(0)$ can be constructed gluing (nodally) the stabilization of the pointed normalization of $C_1(0)$ at $p$ with the $2$-pointed odd atom $\Gamma_h$ of genus $h$. This in particular says that $C_0$ is in the closure of $C_1(0)$. 

    Using the (formal) local structure as described in \cite[Remark 2.9]{GMSArI}, we can reduce to study the same problem in the deformation space of $C_0$ in $\cM_{g,n}^r$, up to possibly extending the dvr. More precisely, we have 
    \begin{itemize}
        \item a linearly reductive group $G:=\Aut(C_0)$ and a $G$-representation $V:=T_{[C_0]}\cM_{g,n}^r$;
        \item a $1$-parameter subgroup $\Gm\subset G$ given by the inclusion $\Gm\simeq\Aut^{\circ}(\Gamma_h,p_1,p_2)\subset \Aut(C_0)=G$;
        \item a morphism $f_1:\spec R\rightarrow V$ which corresponds to $f_1:\spec R \rightarrow \cM_{g,n}^r$.
    \end{itemize}
    Moreover, from the discussion in \cite[Sec.~4.3]{GMSArI} (cf. \cite[Corollary~4.33]{GMSArI}) we have the description of the sign decomposition of the $\bG_m$-action induced by the $1$-parameter subgroup (as in \Cref{def:multi-rep-notation}):
    \begin{itemize}
        \item $V^>$ coincides with the deformations of $C_0$ which preserve the $A_r$-singularity of the odd atom $\Gamma_h$;
        \item $V^<$ coincides with the deformations of $C_0$ which preserve the two nodes $p_1$ and $p_2$ and deform $\Gamma_h$ into an hyperelliptic bridge of genus $h$.
    \end{itemize}
    By abuse of notation, we denote by $f_1$ the morphism $\spec R\rightarrow [V^>\oplus V^</\bG_m]$. Notice that $f_1(1)\in \cM_{g,n}^{r-1}$ implies that $f_1(1)\notin V^>$, while $f_1(0)\in V^>$. \Cref{lem:algebraic-ST-stabilization} implies that there exists a morphism $F:\ST_R\rightarrow [V^>\oplus V^</\bG_m]$ which extends $f_1$ and such that $(F\circ j_2)(0)$ is in $V^<\setminus 0$, thus the $A_r$-singularity $p$ is not preserved. The composition 
    $$ \ST_R \rightarrow [V^>\oplus V^</\bG_m]\rightarrow [V^>\oplus V^</\bG_m]\times V^0 \rightarrow [V/G]$$
    induces a morphism 
    $$ F:\ST_R \longrightarrow \cM_{g,n}^{r}$$ 
    such that $F\circ j_1$ coincides with $f_1$ and $C_2(0):=(F\circ j_2)(0)$ is constructed as stated. 
    
    Regarding the moreover part, we need to prove that substituting the singularity $p$ with an $A_1/A_1$-attached odd atom $\Gamma_h$ of genus $h=(r-1)/2$ does not produce a failure of the conditions in \Cref{def:admin}. By contradiction, suppose that the curve $C_0$, does not satisfy condition $(c_r)$ of \Cref{def:admin}. Therefore, there exists a subcurve $\Gamma'\subset C_0$ which is an $A_1/A_1$-attached hyperelliptic chain of genus bounded by $h$. Because $\Gamma_h$ has genus $h$, this implies that $\Gamma_h$ is not contained in $\Gamma'$. Moreover, $\Gamma_h\cap\Gamma'\neq \emptyset$, because $C_1(0)$ satisfies $(c_r)$ by hypothesis. But if we substitute $\Gamma_h$ with the $A_r$-singularity $p$, then $\Gamma' \subset C_1(0)$ would be an $A_1/A_r$ (or $A_r/A_r$)-attached hyperelliptic chain of genus bounded by $h$, which it is not possible since $C_1(0)$ verifies condition $(d_r)$. The same idea gives us that $C_0$ verifies condition $(d_r)$. Similarly, it is easy to see that $C_0$ cannot contain an $A_{2h'+1}$-attached hyperelliptic tail of genus $<h$, as otherwise the same would hold for $C_1(0)$. Moreover, $C_0$ cannot be an $A_0$-attached hyperelliptic curve of genus $<(r-1)/2=h$, because $\Gamma_h\subset C_0$ has genus $h$. Therefore $C_0$ verifies $(t_r)$. Finally, suppose $C_0$ does not verify condition $(e_r)$ of \Cref{def:admin}. Then $C_0$ is an $A_s$-self-attached hyperelliptic curve of genus $g<s$, but $g\geq h+1+(s-1)/2$ because $C_0$ contains a $A_1/A_1$-attached curve of genus $h$ and an $A_s$-singularity, whose contribution to the genus is always $\geq (s-1)/2$. Therefore we get
    $$ s> g \geq h + \frac{s+1}{2} \implies s > 2h+1=r$$
    but this is impossible because $s\leq r$.
\end{proof}

\begin{remark}
    \Cref{lem:stabilization-curve-case} is the reason why the section is called algebraic stabilization over $\ST_R$. Indeed, the point $C_2(0)$ coincides with the (partial) stabilization described for instance in Section 7 of \cite{Fedor}, specifically Proposition 7.2. 
\end{remark}

\begin{corollary}\label{cor:stabilization-case}
     Let $R$ be a dvr with residue field $k$, $r \geq 2$, and $f_1:\spec R \rightarrow \cM_{g,n}^r$ be a morphism such that $f_1(1) \in \cM_{g,n}^{r-1}\subset \cM_{g,n}^r$. Then, it exists an integer $m$ and a morphism $F:\fS_{m,R}\rightarrow \cM_{g,n}^{r}$ such that 
    \begin{itemize}
        \item $F\circ j_1$ coincides with $f_1$;
        \item $(F\circ j_m)(0) \in \cM_{g,n}^{r-1}$;
    \end{itemize}
    up to an extension of the dvr. Moreover, if $f_1$ lands in $\cU_{g,n}^r$, the same is true for $F$.
\end{corollary}

\begin{proof}
The statement follows from an inductive argument on the number of $A_r$-singularities in $f_1(0)$, applying iteratively \Cref{lem:stabilization-curve-case}.
\end{proof}

\subsection{Proof of \texorpdfstring{$\mathsf{S}$}{S}-completeness \texorpdfstring{($r\leq 5$)}{rleq5}}\label{sub:proof-of-S-completeness}

We are finally ready to prove \Cref{theo:S-completeness}.

The proof will rely on an induction procedure on $r$. Notice that if $r=0$ then $\cU_{g,n}^r=\cM_{g,n}$ and if $r=1$ then $\cU_{g,n}^r=\overline{\cM}_{g,n}$. Therefore we can assume $r\geq 2$. Moreover, thanks to \Cref{cor:M-sep+N-sep-implies-S-complete}, it is enough to show generic $\mathsf{S}$-completeness. Thus, we can assume that the generic fiber of our families are smooth. 

Let us start with a morphism $\STo_R \rightarrow \cU_{g,n}^r$, where $R$ is a dvr with residue field $k$ and fraction field $Q$. We want to prove that there exists a morphism $\ST_R\rightarrow \cU_{g,n}^r$ extending  $\STo_R \rightarrow \cU_{g,n}^r$. To briefly summarize the idea: since $C_Q$ does not have $A_r$-singularities,  we can use the algebraic stabilization procedure we described in \Cref{sub:algebraic-stabilization} to construct a filling $\STo_R\subset \fS_{m,R}$ gluing the $\ST_R$-morphisms given by the induction procedure and the stabilization results (specifically \Cref{cor:stabilization-case}). Finally, we will use the $\Theta$-completeness of $\cU_{g,n}^r$ to conclude, thanks to \Cref{cor:M-sep+N-sep-implies-S-complete}: indeed it is enough to prove that $\cU_{g,n}^{r-1}$ is $\mathsf{S}$-complete implies $\cU_{g,n}^r$ is weakly $\mathsf{S}$-complete.

In what follows, we will constantly use the fact that it is enough to find the filling up to an extension of $R$, as $\cU_{g,n}^r$ has affine diagonal.
We will deal with the odd case, and explain why for the even case it also holds, if $r\leq 5$. Suppose $r=2k+1$ is odd and let $f: \STo_R\rightarrow \cU_{g,n}^r$ be any morphism. We will denote by $f_1$ and $f_2$ the two morphisms $\spec R\rightarrow \cU_{g,n}^r$ induced by the one from $\STo_R$. We have that $f_1$ satisfies the hypothesis of \Cref{cor:stabilization-case}, therefore, up to extending the dvr, there exists an integer $m_1$  and a morphism $F_1:\fS_{m_1,R}\rightarrow \cU_{g,n}^r$ such that $F_1\circ j_1=f_1$ and $(F_1\circ j_{m_1})$ lands in $\cM_{g,n}^{r-1}$. The same is true for $f_2$. Then, we can glue the two morphisms $(F_1\circ j_{m_1})$ and $(F_2 \circ j_{m_2})$ in the common generic point to get a morphism $$\STo_R \longrightarrow \cU_{g,n}^r\cap \cM_{g,n}^{r-1}$$
and, thanks to \Cref{lem:r-implies-r-1} we get that $\cU_{g,n}^r\cap \cM_{g,n}^{r-1} \subset \cU_{g,n}^{r-1}$. By inductive hypothesis on $r$, we have that there exists a filling $G:\ST_R\rightarrow \cU_{g,n}^{r-1}$. Because $\cU_{g,n}^{r-1}\subset \cM_{g,n}^{r-1}\subset \cM_{g,n}^r$, we have the following commutative diagram
$$ 
\begin{tikzcd}
\STo_R \arrow[d] \arrow[r, hook] & \ST_R \arrow[d,"G"] \\
{\cU_{g,n}^r} \arrow[r, hook] & {\cM_{g,n}^r}  
\end{tikzcd}
$$
and \Cref{thm:local-completeness-maximality} ensures us that the lifting $G:\ST_R\rightarrow \cU_{g,n}^{r-1}$ lands in $\cU_{g,n}^{r}$ as well. Summing up, we have found
\begin{itemize}
    \item a morphism $F_1:\fS_{m_1,R}\rightarrow \cU_{g,n}^r$ such that $F_1\circ j_1=f_1$;
    \item a morphism $F_2:\fS_{m_2,R}\rightarrow \cU_{g,n}^r$ such that $F_2\circ j_1=f_2$;
    \item a morphism $G:\ST_R\rightarrow \cU_{g,n}^r$ such that $G\circ j_1=F_1\circ j_{m_1}$ and $G\circ j_2=F_2\circ j_{m_2}$;
\end{itemize}
we can then glue the morphisms $F_1$, $F_2$ and $G$ to get a morphism $\fS_{m_1+m_2+1,R}\rightarrow \cU_{g,n}^r$ which extends the morphism $f:\STo_R\rightarrow \cU_{g,n}^r$. This concludes the proof in the case when $r$ is odd. The even case is treated in the following remark.

\begin{remark}\label{rem:why-does-not-work}
    The parity of $r$ has been used in the following implication
\begin{itemize}
    \item[$(\star)$] $r$ is odd or $r\leq 4$ $\implies  \cU_{g,n}^r\cap \cM_{g,n}^{r-1} \subset \cU_{g,n}^{r-1}$.
\end{itemize}
Indeed, if a $n$-pointed $A_r$-stable curve lives in $\cU_{g,n}^r$, then it satisfies condition $(t_{r-1})$, $(c_{r-1})$ and $(e_{r-1})$ because of \Cref{lem:r-implies-r-1}. If $r$ is odd, then $r-1$ is even and thus condition $(d_{r-1})$ is also verified, as it is empty. Clearly, the same is not true if $r$ is even. Nevertheless, if $r\leq 5$, then condition $(d_{r-1})$ is always verified, as $(d_3)$ and $(d_1)$ are also empty, thus $(\star)$ also holds for $r$ even if $r\leq 5$.
\end{remark}

Thanks to \Cref{rem:why-does-not-work}, we have that \Cref{theo:S-completeness} holds for $r\leq 5$. This finally concludes the proof of \Cref{theo:S-completeness}.

\subsection{What happens for \texorpdfstring{$r\geq 6$}{r >= 6}?}\label{sub:what-r-8}
The strategy adopted for $r\leq 5$ cannot be used for $r\geq 6$, because of the failure of the implication $(\star)$ for $r\geq6$ in \Cref{rem:why-does-not-work}. For instance, in $\cU_{g,n}^6$ we allow curves with $A_1/A_5$-attached (or $A_5/A_5$-attached) non-separating hyperelliptic chains, that are not allowed in $\cU_{g,n}^5$, thus after the (algebraic) stabilization procedure, we still cannot use the inductive procedure. Nevertheless we state the following conjecture.
\begin{conjecture}\label{conj:S-complete}
    The algebraic stack $\cU_{g,n}^r$ is $\mathsf{S}$-complete, and therefore it admits a separated good moduli space, for any $r\geq 0$.
\end{conjecture}
We explain in the following sections, in an informal way, what are the obstacles in making the argument works and some possible tentative solutions.

\subsubsection*{$A_1/A_{r-1}$-attached chains are not problematic}\label{subsub:1-5-not-problematic}
Assume for simplicity that $r=6$, even if the discussion applies for any even integer $r$. The issue comes from condition $(d_{5,1})$ of \Cref{def:admin}: namely, after the algebraic stabilization procedure, we could end with curves in $\cU_{g,n}^6\cap \cM_{g,n}^5$ that have $A_1/A_5$-attached non-separating hyperelliptic chains.

 Consider a morphism $C: \spec R\rightarrow \cU_{g,n}^6$ such that the special fiber $C_0$ has an $A_1/A_5$-attached non-separating elliptic chain $\Gamma$. First of all, notice that it is chain of honestly hyperelliptic curves thanks to \Cref{lem:cyclic-covers}.

Since we want to prove generic $\mathsf{S}$-completeness we can assume the generic fiber does not have a $A_1/A_5$-attached non-separating hyperelliptic chain $\Gamma$ of genus $1$ (i.e. elliptic chain).
\Cref{prop:iso-deg-chain} tells us that  there exists a family of $A_6$-stable curves over $\Theta$ such that the generic fiber coincide with $C_0$ and the special fiber $C_0'$ can be constructed by attaching nodally to $C_0-\Gamma$ a $2$-pointed rosary $\Gamma'$ of hyperelliptic $A$-singularities. The chain $\Gamma'$ is uniquely determined by $\Gamma$.

If $\Gamma$ is $A_1/A_5$-attached, it is easy to see that $C_0' \in \cU_{g,n}^6$. Therefore, in a similar fashion to \Cref{lem:stabilization-curve-case}, we can apply \Cref{lem:algebraic-ST-stabilization} to get a morphism $G:\ST_R \rightarrow \cM_{g,n}^6$ such that $G\circ j_1$ coincides with $C$ while the closed point of $G\circ j_2$ does not have the $A_1/A_5$-attached non-separating hyperelliptic chain anymore, i.e. $G\circ j_2$ lands in $\cU_{g,n}^5$. Indeed, the closed point of $G\circ j_2$ is of the form described in \Cref{prop:iso-deg-chain} which is not the $A_1/A_5$-attached non-separating hyperelliptic chain. Notice that $G$ still factors through $\cU_{g,n}^6$.

\subsubsection*{$A_{r-1}/A_{r-1}$-attached chains are problematic}\label{subsub:5-5-problematic}
Assume again for simplicity that $r=6$, the problem occurs when there exists a subcurve $\Gamma \subset C$ which is an $A_5/A_5$-attached hyperelliptic chain, i.e. condition $(d_{5,2})$ is not satisfied. Again, by \Cref{lem:cyclic-covers}, we can assume $\Gamma$ is a chain of honestly hyperelliptic curves. In this case, \Cref{prop:iso-deg-chain} gives us a curve $C_0'$ and a subcurve $\Gamma'$ of $C_0'$ which is an $A_1/A_1$-attached non-separating hyperelliptic chain of genus bounded by $(6-1)/2$, thus $C_0'$ is not in $\cU_{g,n}^6$. 

One may hope that there exists another family of $A_6$-stable curves over $\Theta$ such that the generic fiber is $C_0$, the special fiber is in $\cU_{g,n}^6$ and \Cref{lem:algebraic-ST-stabilization} applies to get us another family of curves over $\spec R$ which lands in $\cU_{g,n}^5$. This is not the case, as the following example shows. 

Consider an $A_6$-stable curve $C_0$ such that
\begin{itemize}
    \item it contains an $A_5/A_5$-attached hyperelliptic curve $\Gamma$ of genus $1$ (for instance a smooth genus $1$ curve);
    \item $C_0-\Gamma$ is smooth and not hyperelliptic;
\end{itemize}

Then a simple argument shows that if $C$ is a family of $A_6$-stable curves over $\Theta$ with $C_0$ as the generic fiber and $C_0'$ as the closed fiber, then $C_0' \in \cU_{g,n}^6$ implies $C_0'=C_0$ (and thus the morphism $C:\Theta\rightarrow \cU_{g,n}^6$ is trivial). Informally, the curve $C_0-\Gamma$ does not really play any role, whereas the special fiber of a $\Theta$-degeneration of $C_0$ corresponds to (a degeneration of) a curve $C_0'$ with an $A_1/A_1$-attached rosary $\Gamma'$ of hyperelliptic $A$-singularities of length $3$ with singularities $A_5-A_3-A_5$. 

In conclusion, degenerations over dvrs in $\cU_{g,n}^6$ whose closed point has an $A_5/A_5$-attached (non-separating) chain cannot be ``stabilized'' by means of a morphism from $\ST_R$ to $\cU_{g,n}^6$.

\subsubsection*{First tentative solution}\label{subsub:tentative}

We recall the setting for the reader convenience. Let us start with a morphism $F:\STo_R\rightarrow \cU_{g,n}^6$ which corresponds to two morphisms $F_1:\spec R\rightarrow \cU_{g,n}^6$ and $F_2:\spec R\rightarrow \cU_{g,n}^6$ which agree on the generic point of $\spec R$, i.e. $F_1(1)\simeq F_2(1)$. Thanks to \Cref{lem:stabilization-curve-case} and \Cref{theo:theta-completeness}, we can assume without loss of generality that $F$ lands in $\cU_{g,n}^6\cap \cM_{g,n}^5$.

As we discussed above, given a morphism $F:\spec R\rightarrow \cU_{g,n}^6\cap \cM_{g,n}^5$, we would like to construct a morphism $G:\ST_R\rightarrow \cU_{g,n}^6$ such that $G\circ j_1=F$ and $G\circ j_2$ lands in $\cU_{g,n}^5$, so that we can use the inductive hypothesis. As we explained in \Cref{subsub:1-5-not-problematic}, we can find a morphism $G:\ST_R \rightarrow \cM_{g,n}^6$ with the necessary properties, but it will never land in $\cU_{g,n}^6\subset \cM_{g,n}^6$. 
This stops the inductive procedure. In fact, let $G_1$ (respectively $G_2$) be a morphism as above associated to $F_1$ (respectively $F_2$). The morphism $F':\STo_R\rightarrow \cU_{g,n}^5$ induced by the pair $G_1\circ j_2$ and $G_2 \circ j_2$ can be completed to a morphism $\overline{F'}:\ST_R\rightarrow \cU_{g,n}^5$, by inductive hypothesis. Gluing $G_1$, $G_2$ and $\overline{F}'$, we get a morphism $\overline{G}:\fS_3 \rightarrow \cM_{g,n}^6$ such that $\overline{G} \circ j_1=F_1$ and $\overline{G} \circ j_2=F_2$.

However, $\cM_{g,n}^6$ is not $\Theta$-complete (in fact not even N-separated in the language of topological moduli spaces), thus we cannot use \Cref{cor:M-sep+N-sep-implies-S-complete} to get the result. One could hope that there exists an open substack $\cX_{g,n}^5\subset \cM_{g,n}^5$ which is $\Theta$-complete (or N-separated) and contains both $\cU_{g,n}^6\cap \cM_{g,n}^5$ and $\cU_{g,n}^5$. Nevertheless, the natural choice does not work either. 

Namely, let $\cV_{g,n}^5:=\cU_{g,n}^6\cap\cM_{g,n}^5$; alternatively, we can define $\cV_{g,n}^5$ as the open substack of $\cM_{g,n}^5$ described by the conditions $(t_5)$, $(c_6)$ and $(e_5)$ of \Cref{def:admin}. Recall that $\cU_{g,n}^5$ is the open substack of $\cM_{g,n}^5$ defined by the conditions $(t_5)$, $(c_5)$, $(d_5)$ and $(e_5)$.  There is natural candidate for $\cX_{g,n}^5$, namely the open substack of $\cM_{g,n}^5$ defined by conditions $(t_5)$, $(c_5)$ and $(e_5)$. One can show that $\cX_{g,n}^5$ is not $\Theta$-complete as well.  

\subsubsection*{Argument in favor of the conjecture}

Finally, we explain why we believe \Cref{conj:S-complete} to be true. The main idea is that one can prove that $\cU_{g,n}^6$ is almost topologically $\mathsf{S}$-complete (or weakly separated as defined in \cite{AlpSmyVdW}).

 Let $F:\STo_R\rightarrow \cU_{g,n}^6$ be a morphism as in \Cref{subsub:tentative}; we denote by $f_1$ and $f_2$ the two morphisms from $\spec R$ induced by $F$. Using the stabilization technique explained in \emph{loc.cit.}, we can find a morphism $F':\STo_R\rightarrow \cU_{g,n}^5$ such that the generic point of $\STo_R$ is sent to the same point by $F$ and $F'$. The induction step provides us with a morphism $\overline{F'}:\ST_R\rightarrow \cU_{g,n}^5$ which extends $F'$. Up to extending the dvr, we can find a morphism $f:\spec R\rightarrow \cU_{g,n}^5$ which sends the generic point (respectively the closed point) of $R$ to the image of the generic point (respectively the closed point) of $\ST_R$ through $\overline{F'}$. If we apply the stabilization technique again (with opposite cocharacter), it is not difficult to show that we get a morphism $f:\spec R\rightarrow \cU_{g,n}^6$ such that $f(0)$ is in the closure of $f_1(0)$ and $f_2(0)$. Together with the fact that $\cU_{g,n}^6$ is $\Theta$-complete, we get that $\cU_{g,n}^6$ is almost topologically $\mathsf{S}$-complete.

The fact that $\cU_{g,n}^6$ is almost topologically $\mathsf{S}$-complete is not enough to prove the $\mathsf{S}$-completeness. 
The difficulty of passing from almost topological $\mathsf{S}$-complete to topological $\mathsf{S}$-complete (and thus to \(\mathsf{S}\)-complete by \Cref{prop:topolog-implies-S-complete}) lies in the difficulty of using only topology to discern separatedness for non-locally separated algebraic spaces (see \cite{AlpSmyVdW} for a more detailed discussion about it). More specifically, checking topological \(\mathsf{S}\)-completeness requires dealing with abstract finite generically \'etale covers, which are hard to control for most moduli problems, ours in particular.
It is not clear what could be the right generalization to algebraic stacks of being locally separated. One possible solution is to consider stacks that are Zariski-locally $\mathsf{S}$-complete, namely that there exists a covering by open substacks that are $\mathsf{S}$-complete. Notice that an algebraic space which is Zariski-locally separated is also locally separated, but the converse is not true. Nevertheless, one can easily prove the following lemma.

\begin{lemma}
    Let $\cX$ be a Noetherian algebraic stack. Then $\cX$ is $\mathsf{S}$-complete if and only if $\cX$ is Zariski-locally $\mathsf{S}$-complete and almost topologically $\mathsf{S}$-complete.
\end{lemma}

Notice that the \'etale local structure theorem (see \cite{AlpHalRyd}) gives us that every algebraic stack with linearly reductive stabilizers is \'etale-locally $\mathsf{S}$-complete. Nevertheless, being Zariski-locally $\mathsf{S}$-complete is a hard-to-establish property for  moduli problems, exactly as being a scheme (or a Zarisky-locally separated algebraic space) is for a fine moduli problem, in particular when there are no line bundles to check quasi-projectivity (see \Cref{sec:line-bundles}).
\section{Properness and non-projectivity of \texorpdfstring{$U_{g,n}^5$}{Ugn5}}\label{sec:line-bundles}
This section is dedicated to proving the following theorem.
\begin{theorem}\label{theo:proper-not-projective}
	The moduli space $U_{g,n}^r$ is a proper algebraic space for $r\leq 5$. If $r=5$ and $g\geq5 $, it is not projective. Finally, it is not a scheme for $r=5$, $n=0$ and $g=7$ or $g \geq 9$.
\end{theorem} 

In \Cref{sub:properness}, we show the universal closedness of $\cU_{g,n}^r$. Moreover, in \Cref{sub:line-bundles} we compute the Picard group of $U_{g,n}^r$ for $r\geq 5$ and $g\geq \lfloor (r+1)/2 \rfloor$ (for \(r>5\) under the assumption that \Cref{conj:general} holds). The computation gives us that for $r=5$ and $g\geq 5$, the (rational) Picard group is trivial. Finally, in \Cref{sub:not-scheme} we show that \(U_{g,n}^r\) is not a scheme when \(n=0\), $g=7$ and $g \geq 9$. Thus \Cref{theo:proper-not-projective} follows.

\subsection{Properness}\label{sub:properness}
The goal of this subsection is to prove the following proposition.
\begin{proposition}
    The moduli stack $\cU_{g,n}^r$ is universally closed for $r\leq 5$.
\end{proposition}

\begin{proof}
    This follows combining the fact that $\cU_{g,n}^r$ has a separated good moduli space for $r\leq 5$ together with \Cref{lem:gen-univ-closed} and \Cref{lem:generic-univ-closed}.
\end{proof}

To do this, we will show that the moduli stack $\cU_{g,n}^r$ is \emph{generically} universally closed (for any \(r\)), namely that every family of smooth curves over the fraction field $Q$ of a dvr $R$ extends to a family in $\cU_{g,n}^r$  over $R$. As always, we can do this up to taking a (finite) extension of dvrs. Together with the following lemma, we will get the universally closedness of $\cU_{g,n}^5$ for $r\leq 5$.

\begin{lemma}\label{lem:gen-univ-closed}
    Let $\cX$ be an algebraic stack of finite type over a quasi-compact quasi-separated noetherian algebraic space $S$ and assume that it has a good moduli space $\pi:\cX\rightarrow X$ such that $X$ is separated over $S$. Moreover, suppose that there exists a dense open $\cU\subset \cX$ with the following property: 
    \begin{itemize}
        \item[$(\star)$] for every dvr $R$ with fraction field $Q$ and for every commutative diagram 
        $$
        \begin{tikzcd}
        \spec Q \arrow[r,"f_1"] \arrow[d, hook] & \cX \arrow[d] \\
        \Spec R\arrow[r]                  & S               
         \end{tikzcd}
        $$
        such that $f_1$ factors through $\cU$, there exists a morphism $f:\spec R \rightarrow \cX$ extending $f_1$, up to extensions of dvrs.
    \end{itemize}
    Then $\cX$ is universally closed over $S$. 
\end{lemma}

\begin{proof}
    Since $\cU$ is dense, we can reduce to the case when $\cX$ (and thus $X$) is irreducible. Since $\pi$ is universally closed, it is enough to prove that $X$ is universally closed. Because $X$ is separated and of finite type, we can apply Nagata compactification (relative to $S$) for algebraic spaces (see \cite[Theorem 1.2.1]{ConLieOls}) to get an open embedding $X\subset \overline{X}$ where $\overline{X}$ is proper over $S$. Up to taking the closure of $X$ in $\overline{X}$, we can assume $X$ to be dense in $\overline{X}$. Finally, it is enough to prove that $X=\overline{X}$. By contradiction, let $x_0 \in \overline{X}\setminus X$; then there exists a dvr $R$ with fraction field $Q$ and a morphism $f:\spec R\rightarrow \overline{X}$ such that $f(0)=x_0$ and $f(1)$ coincides with the generic point of $X$. By surjectivity, up to extending the dvr, we can lift the morphism $f_1:=f\vert_{\spec Q}:\spec Q\rightarrow X$ to a morphism $f_1':\spec Q \rightarrow \cU \subset \cX$. By assumption, we can extend it to a morphism $f':\spec R \rightarrow \cX$. Then we have two morphisms $f' \circ \pi$ and $f$ who agree on the generic point of $\spec R$, therefore they are equal by the separatedness of $\overline{X}$. Therefore $x_0 \in X$, which is absurd.
\end{proof}

\begin{remark}
    \Cref{lem:gen-univ-closed} is the perfect generalization of the same statement for separated algebraic spaces (or DM stacks).  Moreover, \Cref{lem:gen-univ-closed} can be formulated more generally for morphisms of algebraic stacks, but we do not need it, so we avoid dealing with the technicalities.
\end{remark}

\begin{remark}
    It is not too hard to prove that $\cU_{g,n}^r$ is universally closed for every $r$ (not only when it is $\mathsf{S}$-complete as well). Since it would not improve the reading and it is not necessary for \Cref{theo:proper-not-projective}, we decided to not include it in the paper.
\end{remark}

In the rest of the section, we are going to prove the following lemma. We will do it using an inductive argument exactly as we did in the proof of \Cref{theo:S-completeness}. The idea is the same, but it is somehow reversed. 

\begin{lemma}\label{lem:generic-univ-closed}
     The open substack $\cM_{g,n}^0\subset \cU_{g,n}^r$ (i.e. the moduli stack of $n$-pointed smooth curves of genus $g$) verifies the property $(\star)$ in \Cref{lem:gen-univ-closed}.
\end{lemma}

\begin{proof}
    
Notice that $\cM_{g,n}^0$ is contained in $\cU_{g,n}^r$ for every $r$.
We proceed by induction on $r$. If $r=1$, we have that $\cU_{g,n}^1$ is the Deligne-Mumford compactification, therefore there is nothing to prove. Suppose now that $\cM_{g,n}^0$ in $\cU_{g,n}^{r-1}$ satisfies $(\star)$. Given a morphism $g_0:\spec Q\rightarrow \cM_{g,n}^0$, i.e. a family of $n$-pointed smooth curves over $\spec Q$, we want to find a morphism $g_r:\spec R \rightarrow \cU_{g,n}^r$ which extends $g_0$. By inductive hypothesis, we know that there is a morphism $g_{r-1}:\spec R\rightarrow \cU_{g,n}^{r-1}$ which extends $g_0$. 
Notice that if $g_{r-1}(0) \in \cU_{g,n}^r$, then we are done. Thus we can assume $g_{r-1}(0) \notin \cU_{g,n}^r$. We will show the result analyzing the two cases depending on the parity.

\subsubsection*{$r$ is odd}

 Regarding the odd case, it is clear that $(c_{r-1})\implies (c_r)$ if $r$ is odd and the same is true for $(e_r)$. Moreover, since $g_{r-1}(0)\in \cU_{g,n}^{r-1}$, it clearly verifies condition $(d_r)$. Thus it remains to deal with the case when $g_{r-1}(0)$ satisfies $(t_{r-1})$ but not $(t_r)$, namely it admits either an $A_0$-attached or $A_{2k+1}$-attached hyperelliptic tail of genus $(r-1)/2$. We start by dealing with the case of $A_{2k+1}$-attached hyperelliptic tails. 

Suppose there is exactly one $A_{2k+1}$-attached hyperelliptic tail of genus $(r-1)/2$. By \cite[Lemma 4.46]{GMSArI}, there is a morphism $h:\Theta \rightarrow \cM_{g,n}^r$
such that 
\begin{itemize}
    \item $h(1)=g_{r-1}(0)$,
    \item the curve $h(0)$ is obtained substituting the $A_{2k+1}$-attached hyperelliptic tail with an $A_1/A_{r-1}$-attached rosary $D$ of length $2$ with an hyperelliptic $A_{2k+1}$-singularity connecting the two irreducible components.
\end{itemize}
We denote the nodal attachment as $\widetilde{q}$. Exactly as in the proof of \Cref{lem:stabilization-curve-case} (we will also use the same notation), we can reduce to study the same problem in the deformation space of $C_0:=h(0)$ in $\cM_{g,n}^r$, up to possibly extending the dvr. More precisely, we have 
    \begin{itemize}
        \item a linearly reductive group $G:=\Aut(C_0)$ and a $G_0$-representation $V:=T_{[C_0]}\cM_{g,n}^r$;
        \item a $1$-parameter subgroup $\Gm\subset G_0$ given by the inclusion $\Gm\simeq\Aut^{\circ}(D,\widetilde{q})\subset \Aut(C_0)=G_0$;
        \item a morphism $g'_{r-1}:\spec R\rightarrow V:=T_{[C_0]}\cM_{g,n}^r$ which corresponds to $g_{r-1}:\spec R \rightarrow \cM_{g,n}^r$;
    \end{itemize}
    moreover, \cite[Corollary~4.33, Example~4.34]{GMSArI} gives us the sign decomposition of the $\bG_m$-action induced by the $1$-parameter subgroup, therefore 
    \begin{itemize}
        \item $V^<$ coincides with the deformations of $C_0$ which preserve the $A_{r-1}$-singularity of $D$ and the node $\widetilde{q}$;
        \item $V^>$ coincides with the deformations of $C_0$ which preserve the $A_{2k+1}$-singularity of $D$. 
    \end{itemize}
    By abuse of notation, we denote by $g'_{r-1}$ the morphism $\spec R\rightarrow [V^>\oplus V^</\bG_m]$. Notice that $g_{r-1}(1)\in \cM_{g,n}^{0}$ implies that $g'_{r-1}(1)\notin V^>$, while $g'_{r-1}(0)\in V^>$. \Cref{lem:algebraic-ST-stabilization} implies that there exists a morphism $G':\ST_R\rightarrow [V^>\oplus V^</\bG_m]$ which extends $g'_{r-1}$ and such that $(G'\circ j_2)(0)$ is in $(V^<\setminus 0)$, thus the $A_{2k+1}$-attached hyperelliptic tails does not appear anymore. Beware that if the $A_{2k+1}$-singularity deforms, an $A_1$-attached hyperelliptic tails could appear, but it would have genus $(r-1)/2+k>r/2$ as $k\geq 1$. If we consider now the composition 
    $$ \ST_R \rightarrow [V^>\oplus V^</\bG_m]\rightarrow [V^>\oplus V^</\bG_m]\times V^0 \rightarrow [V/G_0]$$
    this induces a morphism 
    $$ G:\ST_R \longrightarrow \cM_{g,n}^{r}$$ 
    such that $G\circ j_1$ coincides with $g_{r-1}$ and $g_{r}(0):=(G\circ j_2)(0)$ does not have the hyperelliptic tail anymore. Finally, we get that $g_r \in \cU_{g,n}^r$ and we are done.  If there is more than one hyperelliptic tail, then we can just apply the same idea iteratively. Notice that exchanging a hyperelliptic tail of genus $(r-1)/2$ with an $A_{r-1}$-singularity never affects non-separating chains, thus the curve $g_r(0)$ will still verify condition $(d_r)$ and $(c_r)$.
    
The case of $A_0$-attached hyperelliptic curves is identical.

\subsubsection*{$r$ is even}

By construction, condition $(d_r)$ is empty if $r$ is even, while $(e_r)$ is implied by \((e_{r-1})\), just like in the odd case above. Moreover, it is easy to see that $(t_{r-1})\implies (t_r)$: indeed, the numerical conditions  $<(r-1)/2$ and $<r/2$ (for integers) coincide if $r$ is even. Therefore, it remains to deal with the case when $g_{r-1}(0)$ verifies $(c_{r-1})$, but not $(c_r)$, or equivalently there is an $A_1/A_1$-attached non-separating hyperelliptic chain of genus bounded by $(r-1)/2$ (but none of genus bounded by $(r-2)/2$).

Therefore, we only have to handle condition $(c_r)$.
Consider a morphism $g_{r-1}: \spec R\rightarrow \cU_{g,n}^{r-1}$ such that the special fiber $g_{r-1}(0)$ has one $A_1/A_1$-attached non-separating hyperelliptic chain $\Gamma$ of genus bounded by $(r-1)/2$. Firstly, we claim that the hyperelliptic components forming the chain (see \Cref{def:hyp-chains}) are honestly hyperelliptic: indeed, if $(H,q,q')\in \cH_{h,2}^{r-1}$ is one of these components of genus $h<(r-1)/2$, it has to verifies condition $(t_{r-1})$ and $(c_{r-1})$ because $g_{r-1}$ lands in $\cU_{g,n}^{r-1}$. Because $r-1\geq 2h+1$, \Cref{lem:cyclic-covers} gives us the claim.

Therefore, \Cref{prop:iso-deg-chain} tells us that  there exists a family of $A_r$-stable curves over $\Theta$ such that the generic fiber coincide with $g_{r-1}(0)$ and the special fiber $C_0$ can be constructed by attaching nodally to $C_0-\Gamma$ a $2$-pointed rational chain $\Gamma'$ of hyperelliptic $A$-singularities. The chain $\Gamma'$ is uniquely determined by $\Gamma$.

Therefore, in a similar fashion to the odd case, we can apply \Cref{lem:algebraic-ST-stabilization} to get a morphism $G:\ST_R \rightarrow \cM_{g,n}^r$ such that $G\circ j_1$ coincides with $g_{r-1}$ while the closed point of $G\circ j_2$ does not have the $A_1/A_1$-attached non-separating hyperelliptic chain anymore, i.e. $G\circ j_2$ lands in $\cU_{g,n}^r$. Indeed, the closed point of $G\circ j_2$ is of the form described in \Cref{prop:iso-deg-chain} which is not the $A_1/A_1$-attached non-separating hyperelliptic chain.

If there are more than one $A_1/A_1$-attached non-separating hyperelliptic chain, we can apply the procedure iteratively to get the result.
\end{proof}

\subsection{The Picard groups of \texorpdfstring{$U_{g,n}^r$}{U}}\label{sub:line-bundles}
We compute the rational Picard groups of \(U_{g,n}^r\) under the assumption that this moduli space exists. We do this by describing the line bundles that descend along the good moduli space \(\cU_{g,n}^r\to U_{g,n}^r\). If \(g,r\geq 5\), we show that this rational Picard group is trivial, thus that \(U_{g,n}^5\) is not projective for \(g\geq 5\).

\begin{proposition}\label{prop:descPic}
Let $(g,n)$ be a pair of positive integers with $g > 2$ and define
\[
T_{g,n} = \Bigl\{(i, I)\ \Big|\ 0\leq i \leq g,\ I \subset [n],\ \text{with $(i,I) \notin \{(0,\emptyset),(g,[n])\}$}\Bigl\}/\sim,
\]
where $(i, I) \sim (j, J)$ if and only if $(i, I) = (j, J)$ or $(i, I) = (g-j, [n]\setminus J)$.  
Then every line bundle $L \in \Pic(\cM_{g,n}^r)$ for $r \geq 3$, can be written uniquely as an integral combination
\[
L=a\lambda+b_{\irr}\delta_{\irr}+\sum_{[i,I] \in T_{g,n}} b_{i,I} \delta_{i,I},
\]
where we use the notation $\delta_{0,\{i\}} = - \psi_i$.
\end{proposition}

\begin{proof}
Let $\cM^{\mathrm{lci}}_{g,n}$ be the moduli stack parametrizing curves with local complete intersection singularities and ample log-dualizing sheaf. Then $\overline{\mathcal{M}}_{g,n} \subset \cU^{\mathrm{lci}}_{g,n}$ is a big open inclusion of smooth stacks, hence $\Pic(\cU^{\mathrm{lci}}_{g,n}) = \Pic(\overline{\mathcal{M}}_{g,n})$. The latter group is described in \cite{fringuelli2020picard}. 
\end{proof}

For a noetherian algebraic stack with a good moduli space $\cX \to X$ we can compute the subspace $\Pic_{\bQ}(X) \subset \Pic_{\bQ}(\cX)$ using \cite[Theorem 10.3]{Alp}. Since we are interested in the rational Picard group, it is enough to compute the weights of the one-dimensional $\Gm$-representations corresponding to the pullback of line bundles $L \in \Pic(\cX)$ via maps $B\Gm \to \cX$ induced by one-parameter subgroups of the stabilizer of a closed point. For $\cX = \cU^r_{g,n}$, we can apply the computations in \cite{alper2011singularitiesgmactionlogminimal}, which hinges on the modularity of the problem.

Fix a point $x \in |\cU_{g,n}^r|$. Given a one-parameter subgroup $\rho \colon \Gm \to \Stab_x {\cU^r_{g,n}}$ and an element $L \in \Pic_{\bQ}(U^r_{g,n})$ we write $\langle L , \rho \rangle$ for the weight described above.

\begin{proposition}\label{prop:pairingcomputation}
Let $(C, \{p_i\}) \in \cM_{g,n}^{r}(k)$ be a closed point, where $k$ is an algebraically closed field and suppose $\Gamma \subset C$ is a subcurve such that $P_{\Gamma}=\emptyset$, $I_{\Gamma}$ only contains nodes of $C$ and $(\Gamma, I_{\Gamma})$ is a $n$-pointed atom with $n=1,2$. Let $\rho \colon \Gm \to \Stab_{(C, \{p_i\})}\cM^r_{g,n}$ be the one-parameter subgroup which acts non-trivially only on $\Gamma$ and whose action on the tangent space(s) in $\Gamma$ of the point(s) in $I_{\Gamma}$ has weight $1$. Let \(L\) be one of the generators of \(\Pic(\cM_{g,n}^r)\) as in \Cref{prop:descPic}, then the following holds:
\begin{enumerate}
\item[1)] if $\Gamma$ is a $1$-pointed even atom of genus $j$, then:
\[
    \langle L , \rho \rangle =
    \begin{cases}
    4j(2j+1) & \text{if } L = \delta_{\rm irr},\\
    -1 & \text{if } L = \delta_{j, \emptyset},\\
    j^2 & \text{if } L = \lambda,\\
    0 & \text{otherwise}.
    \end{cases}
\]
\item[2)] if $\Gamma$ is a \emph{non-separating} $2$-pointed odd atom of genus $k$, then:
\[
    \langle L , \rho \rangle =
    \begin{cases}
    2k(2k+3) & \text{if } L = \delta_{\rm irr},\\
    \dfrac{k^2+k}{2} & \text{if } L = \lambda,\\
    0 & \text{otherwise}.
    \end{cases}
\]
\item[3)]if $\Gamma_{i,I}$ is a $2$-pointed odd atom of genus $k$, such that $C-\Gamma$ has two connected components (resp. one connected component) with genus and marked points $(i, I)$ and $(g-k-i, I^c)$ (resp. with genus and marked point $(g-k, I)$ with $|I| = n-1$). Then we have:
\[
\langle L , \rho \rangle =
\begin{cases}
(2k+1)(2k+2) & \text{if } L = \delta_{\rm irr},\\
-1 & \text{if } L = \delta_{i, I},\\
-1 & \text{if } L = \delta_{g-k-i, I^c},\\
\dfrac{k^2+k}{2} & \text{if } L = \lambda,\\
0 & \text{otherwise}.
\end{cases}
\]
\item[4)]if $\Gamma$ is a $1$-pointed odd atom of genus $k \geq 2$, such that $C-\Gamma$ is connected with genus $g-k$ and contains all the marked points. Then:
\[
\langle L , \rho \rangle =
\begin{cases}
(2k+1)(2k+2) & \text{if } L = \delta_{\rm irr},\\
-1 & \text{if } L = \delta_{g-k, [n]},\\
\dfrac{k^2+k}{2} & \text{if } L = \lambda,\\
0 & \text{otherwise}.
\end{cases}
\]
\end{enumerate}
\begin{figure}[H]
		\caption{}
		\centering
		\includegraphics[width=0.6\textwidth]{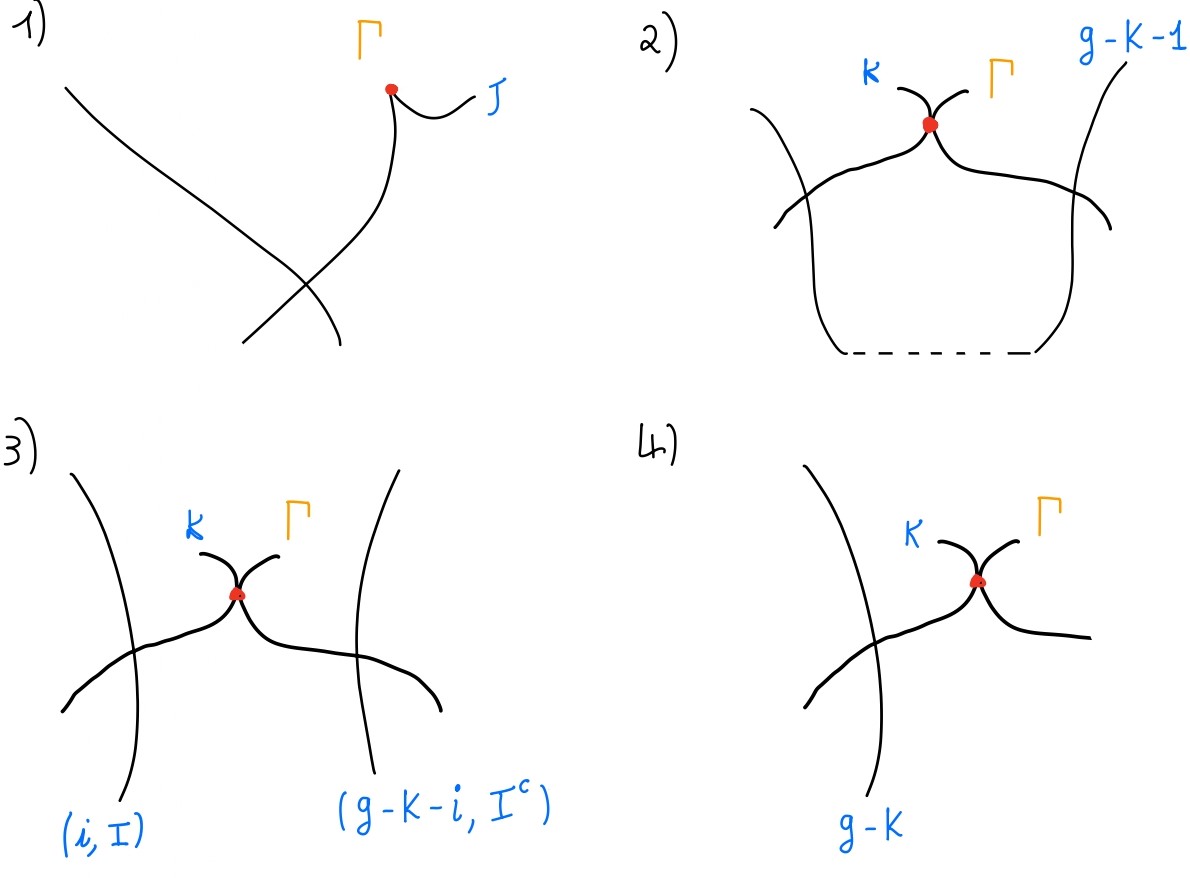}
		\label{fig:PropCap8}
\end{figure}
\end{proposition}

\begin{proof}
When $L$ is a component of the boundary $\delta$, the computations are carried out as in \cite[Examples 4.8, 4.9, 4.16]{alper2011singularitiesgmactionlogminimal} using Proposition~4.7 \emph{loc.\ cit.}. The computation for $L = \lambda$ can be found in \cite[Table 2]{alper2011singularitiesgmactionlogminimal}.

\end{proof}
We can now compute the rational line bundles that descend.

\begin{theorem}\label{thm:PicOfUg}
Assume $g \geq \max\{5, \lfloor (r+1)/2 \rfloor\}$ and that the stack $\cU_{g,n}^r$ admits a good moduli space $\cU_{g,n}^r \to U_{g,n}^r$. Then
\[
\Pic_{\bQ}(U_{g,n}^r) = 0 \qquad \text{for $r \geq 5$.}
\]
\end{theorem}
\begin{proof}

Let $L \in \Pic_{\bQ}(\cU^r_{g,n})$ be a $\bQ$-line bundle, then it descends to the good moduli space if and only if for any morphism
\[
f \colon B\Gm \longrightarrow \cU^r_{g,n}
\]
$f^*L$ corresponds to the trivial $\Gm$-character: this follows from the fact \(\cU_{g,n}^r\) has stabilizers with tori as connected components and \cite[Theorem~10.3]{Alp}. Such a morphism $f$ is given by the datum of a curve $(C, \{p_i\}) \in \cU_{g,n}^r(k)$ together with a cocharacter $\rho \colon \Gm \to \Aut(C,\{p_i\})$ as in \Cref{prop:pairingcomputation}. 
Therefore for a line bundle that descends to $U_{g,n}^r$ the following holds:
\begin{align}
\label{eq:system}
\begin{cases}
\dfrac{k^2+k}{2}a + 2k(2k+3)b_{\irr}=0 & \text{if $r = 2k+1$},\\[4pt]
j^2 a + 4j(2j+1)b_{\irr} - b_{j, \emptyset} = 0 & \text{if $r = 2j$},\\[4pt]
\dfrac{k^2+k}{2}a + (2k+1)(2k+2)b_{\irr} - b_{i,I} - b_{g-k-i, I^c} = 0 & \text{for $1 \leq k < r/2$},\\[4pt]
\dfrac{k^2+k}{2}a + (2k+1)(2k+2)b_{\irr} - b_{g-k,[n]} = 0 & \text{for $2 \leq k < r/2$}.
\end{cases}
\end{align}

Notice that Cases~1 and~2 in \emph{loc.~cit.} occur respectively for $r$ odd and even.

Denote for simplicity $x_k(a, b_{\irr}) \coloneqq \frac{k^2+k}{2}a +(2k+1)(2k+2)b_{\irr}$. From the third equation used for the $k$ specified, we have:
\begin{align}
b_{i,I} &= \frac{1-(-1)^i}{2}x_1(a, b_{\irr}) + (-1)^i b_{2,I} && \text{for } k=1,\label{eq:nopic1}\\
b_{2,I} &= \frac{1}{2} x_2(a,b_{\irr}) && \text{for $k=1, 2$},\label{eq:nopic2}\\
x_3(a,b_{\irr})-x_1(a,b_{\irr}) &= 5a+42b_{\irr} = 0 && \text{for } k=1,3.\label{eq:nopic3}
\end{align}
Indeed, the equation for \(k=1\) together with the relation \(\delta_{i,I}=\delta_{g-i,I^c}\) gives \(b_{i,I}+b_{i+1,I}=x_1(a,b_{\irr})=b_{i+1,I}+b_{i+2,I}\), implying equation \eqref{eq:nopic1}. Equations \eqref{eq:nopic2} and \eqref{eq:nopic3} are deduced similarly.
The atoms needed to obtain the above equations from \Cref{prop:pairingcomputation} impose the following constraints on the genus and the marked points: Equation \eqref{eq:nopic2} holds when $g \geq 6$ or when $g \geq 4$ and $|[n]\setminus I| \geq 1$, while \eqref{eq:nopic3} holds when either $(g \geq 3, n\geq 2)$ or $(g\geq 5, n=1)$ or $g\geq 7$.

\textbf{Case 1: $r$ odd and $(g,n)\neq (5,0)$.} The fourth equation of \eqref{eq:system} together with \eqref{eq:nopic2} gives $x_2(a,b_{\irr})=0$ (this again uses the relation \(\delta_{i,I}=\delta_{g-i,I^c}\)). The first equation of \eqref{eq:system} (for $r=2k+1$) gives $a = -8\frac{r+2}{r+1} b_{\irr}$. If $r\neq 19$, these two relations force $a=b_{\irr}=0$. If $r=19$, then $g\geq 10$, and combining \eqref{eq:nopic3} with $x_2(a,b_{\irr})=0$ again implies $a=b_{\irr}=0$. Then \eqref{eq:nopic1} and \eqref{eq:nopic2} complete the claim.

\textbf{Case 2: $r=2j$ even and $(g,n)\neq (5,0)$.} As before, $x_2(a,b_{\irr})=0$. Using the second equation of \eqref{eq:system} together with \eqref{eq:nopic1} and \eqref{eq:nopic2}, we obtain
\[
j^2 a + 4j(2j+1)b_{\irr} - \frac{1-(-1)^j}{2} x_1(a,b_{\irr}) = 0.
\]
The latter equation together with $x_2(a, b_{\irr})=0$ has an unique solution $a=b_{\irr} =0$ for all $j>0$. The claim now follows as in the odd case.

\textbf{Case 3: $(g,n)=(5,0)$.} In this case, the claim follows because system \eqref{eq:system} has three independent linear equations in three variables for any $r$. We omit the direct computation.
\end{proof}

For the sake of completeness, we also compute the Picard group for small values of $(g,n)$.
\begin{proposition}\label{prop:pic-if-gms-exists}
    Let $(g,n)$ satisfy $5 > g \geq \lfloor (r+1)/2 \rfloor$ and assume that the stack $\cU^r_{g,n}$ admits a good moduli space $\cU^r_{g,n} \to U^r_{g,n}$. Then for $(g,n) = (3,n)$ with $n\geq 2$ or $(g,n)=(4,n)$ with $n\geq 1$, we have $\Pic_{\bQ}(U^r_{g,n})=0$ for all $r\geq 5$. Moreover we have:
    \[
    \Pic_{\bQ}(U^r_{4,0}) = 
    \begin{cases}
    \langle \delta_{\irr} + 30\delta_2, \lambda + 3\delta_2 \rangle_{\bQ}, & \text{if }r=5,6,\\
    \langle \delta_{\irr} - 9\lambda + 3\delta_2 \rangle_{\bQ}, & \text{if }r=7.
    \end{cases}
    \]
    \[
    \Pic_{\bQ}(U^r_{3,0}) = \langle 3\delta_{\irr} - 28\lambda \rangle_{\bQ}
    \qquad \text{for } 5 \leq r \leq 6.
    \]
    \[
    \Pic_{\bQ}(U^r_{3,1}) = 
    \begin{cases}
    \langle 3\delta_{\irr} - 28\lambda + 6\delta_{2,\emptyset} + 2\delta_{0,\{1\}} \rangle_{\bQ}, & \text{if }r=5,\\
    \langle 11\delta_{\irr} - 102\lambda + 24\delta_{2,\emptyset} + 6\delta_{0,\{1\}} \rangle_{\bQ}, & \text{if }r=6.
    \end{cases}
    \]
    The cases above are an exhaustive list of rational Picard groups for $r \geq 5$.
\end{proposition}
\begin{proof}
When $\Pic_{\bQ}(U^r_{g,n}) = 0$, the statement follows from a direct analysis of system \eqref{eq:system}, in the same spirit as the proof of \Cref{thm:PicOfUg}. We omit the details.

For the remaining cases $(g,n) \in \{(4,0), (3,0), (3,1)\}$, one can explicitly classify all closed points for any $r$ such that $g\geq \lfloor (r+1)/2 \rfloor$. All possible cocharacters of closed points are products of the types appearing in \Cref{prop:pairingcomputation}. Solving the resulting linear systems case by case yields the expressions listed above. We omit the computations.
\end{proof}

We also include a description of the generators in the case of \(r=4\). Notice that for $r\leq 3$, the admissible open coincides with the $\alpha_c$-stable one from the Hassett-Keel program. In that cases the Picard is already computed in \cite[Example~6.5]{Viviani}, an explicit description with generators can be found in \cite[Sec.~4.1.1]{AltCompClustAlg}.

\begin{proposition}\label{prop:PicOfUg4}
Let $(g,n)$ be a hyperbolic pair with $g \geq 4$ or $g \geq 2$ and $n \geq 1$. Then $\Pic_{\bQ}(U_{g,n}^4)$ is generated by the elements above when the conditions on $g$ and $n$ are satisfied:
\begin{align*}
    \begin{cases}
    \delta_{\irr} - 10 \lambda +2 \sum_{i=0}^g \delta_{i, I} & \text{if $n \geq 2$ and $I \neq \emptyset, [n]$},\\[4pt]
    \delta_{\irr} - 10 \lambda +2 \sum_{i=1}^{\lfloor (g-1)/2\rfloor} \delta_{2i+1, \emptyset} & \text{if $n \geq 1$},\\[4pt]
    3 \delta_{\irr} - 28 \lambda + 8 \sum_{i=1}^{\lfloor g/2\rfloor} \delta_{2i, \emptyset} & \text{if $n \geq 1$},\\[4pt]
    \delta_{\irr} - 10 \lambda +2 \sum_{i=1}^{\lfloor (g-2)/4\rfloor} \delta_{2i+1} & \text{if $n = 0$ and $2 \mid g$},\\[4pt]
    3 \delta_{\irr} - 28 \lambda + 8 \sum_{i=1}^{\lfloor g/4\rfloor} \delta_{2i} & \text{if $n = 0$ and $2 \mid g$},\\[4pt]
    7 \delta_{\irr} - 68 \lambda + 8 \sum_{i=1}^{\lfloor g/2 \rfloor} \delta_{i} & \text{if $n =0$ and $2 \nmid g$}.
    \end{cases}
\end{align*}
\end{proposition}

\begin{proof}
The computation follows similarly to \Cref{thm:PicOfUg}. In particular the following subset of equations in \Cref{eq:system} holds:
\begin{align*}
\begin{cases}
4 a + 40 b_{\irr} - b_{2, \emptyset} = 0 \\[4pt]
a + 12 b_{\irr} - b_{i,I} - b_{g-k-i, I^c} = 0 \\[4pt]
\end{cases}
\end{align*}
Finally, the only non-trivial cocharacters that are not products of the types appearing in \Cref{prop:pairingcomputation} act non-trivially on non-separating attached $\Gm$-rosaries, which have weight $0$ with respect to any line bundle (because they have odd length). Therefore, the equations above are the only constraints for descending line bundles. The claim then follows from a computation that we omit.
\end{proof}

\subsection{The moduli space \texorpdfstring{$U_{g}^5$}{U} is not a scheme}\label{sub:not-scheme}
We end the section by showing that $U_{g}^5$ is not a scheme (if the genus is big enough). To do this, we first need to prove some simple facts regarding Alper's $\cO$-semistability (see \cite[Definition 11.1]{Alp}). The third named author would like to thank Andres Fernandez Herrero for explaining the main idea to him. Indeed, for a more thorough investigation of the difference between algebraic spaces and schemes, the reader is invited to look at \cite{HerWeiZha}. In fact what we do is to find a point which can be shown to be schematically trivial in the sense of \cite[Definition 2.9]{HerWeiZha}, see \Cref{rem:schem-triv}.

For the rest of the section, if $Y$ is an algebraic stack and $t \in \Gamma(Y,\cL)$ is a global section for some line bundle, we denote by $Y_t$ the open subset defined as the complement of the support of $t$. 

\begin{lemma}\label{lem:O-stability}
   Let $\cX$ be a quasi-compact quasi-separated algebraic stack over a quasi-compact quasi-separated algebraic space $S$ and suppose that $\cX$ admits a good moduli space $\cX\rightarrow X$ which is proper and Stein over $S$ (i.e. the map $p:X\rightarrow S$ is proper and $p_*\cO_{X}\simeq \cO_S$). Then the $\cO_{\cX}$-semistable locus in $\cX$ is saturated with respect to $S$, i.e. there exists an open subset $S_0\subset S$ (possibly empty) such that $\cX_{\cO}^{ss} = \cX_0:= \cX \times_S S_0$. Moreover, $S_0$ coincides with the maximal open in $S$ such that the morphism $X_0:=X\times_S S_0 \rightarrow S_0$ is finite.
\end{lemma}
\begin{proof}
    
    Let $S_0\subset S$ be the subset of points in $S$ such that the fiber of $p:X\rightarrow S$ in $s$ is $0$-dimensional. Since the morphism is proper, we know that $S_0$ is an open subset. First of all, we can show that every point in $\cX_0$ is $\cO_{\cX}$-semistable, thus $\cX_0\subset \cX_{\cO}^{ss}$. Indeed, by definition, if $x \in \cX_0$, we can choose the open subset $S_0\subset S$ and the section $1_{S_0}\neq 0\in \Gamma(X_0,\cO_{X_0})$ such that $(\cX_0)_{1}=\cX_0\rightarrow S_0$ is cohomologically affine (since it is a composition of a good moduli space morphism with a finite morphism). Notice that this is always true, without the hypothesis on $p$. 

    Let $x\in \cX_{\cO}^{ss}$ be a $\cO_{\cX}$-semistable point over $S$ (as in \cite[Definition 11.1]{Alp}), then there exists an open $S'\subset S$ and a section $t\in \Gamma(S',p_*\cO_X)$ such that $(\cX \times_S S')_t \rightarrow S'$ is cohomologically affine. Since $p$ is proper and Stein, we have that $p_*\cO_X\simeq \cO_S$, thus $t \in \Gamma(S',\cO_{S'})$ and $(\cX \times_S S')_t=\cX \times_S S'_t$. Thus we get that $\cX \times_S S'_t \rightarrow S'_t$ is cohomologically affine which implies that $X  \times_S S'_t \rightarrow S'_t$ is affine (see \cite[Remark~4.3]{Alp}) and proper, i.e. finite. This implies $S'_t \subset S_0$ and thus $x \in p^{-1}S_0=\cX_0$ and we win.
\end{proof}

\begin{lemma}\label{lem:O-stability-quasi-affineness}
    Let $\cX$ be a noetherian algebraic stacks with affine diagonal over a quasi-compact quasi-separated algebraic space $S$ and suppose that $\cX$ admits a good moduli space $\pi:\cX \rightarrow X$. If $x_0\in \cX_{\cO}^{ss}$, then $X$ is relatively quasi-affine around $\pi(x_0)$, i.e. there exists a Zariski open neighbourhood $\pi(x_0)\in U\subset X$ such that $U\rightarrow S$ is quasi-affine. Moreover, suppose that $\cX$ is regular and $x_0 \in \cX$ is a point such that every non-torsion line bundle $\cL \in Pic(\cX)$ induces a non-trivial character of the (connected component of the identity of) the stabilizer group of $x_0$. If $X$ is relatively quasi-affine around $\pi(x_0)$, then $x_0\in \cX_{\cO}^{ss}$.  
\end{lemma}

\begin{proof}
    If $x_0\in \cX_{\cO}^{ss}$, then by definition $\pi(x_0)$ is contained in an open of the form $(X \times_S S')_t \subset X$, for some open $S'\subset S$ and section $t \in \Gamma(X\times_S S', \cO)$, which is quasi-affine over $S$ (since $(X\times_S S')_t$ is affine over the open $S'$ inside the quasi-separated algebraic space $S$).

    Suppose now that $\cX$ is regular and $x_0 \in \cX$ is a point such that every non-torsion line bundle $\cL \in Pic(\cX)$ induces a non-trivial character of (the connected component of the identity of) the stabilizer group of $x_0$. If $X$ is relatively quasi-affine around $x_0$, then it exists an open neighbourhood $U\subset X$ of $x_0$ such that $U\rightarrow S$ is quasi-affine. Therefore we can apply \cite[Theorem 11.14(ii)]{Alp} to get a line bundle $\cL$ on $\cX$ and a commutative diagram
    $$
    \begin{tikzcd}
    \cU \arrow[d] \arrow[r, hook] & \cX^{ss}_{\cL} \arrow[d] \arrow[r, hook] & \cX \arrow[d] \arrow[rd] &   \\
    U \arrow[r, hook]             & X^{ss}_{\cL} \arrow[r]                   & X \arrow[r]              & S
    \end{tikzcd}
    $$
    where the squares are Cartesian and the vertical arrows are moduli space morphisms. Moreover, the upper horizontal arrows are open immersions. \cite[Theorem 11.5(ii)]{Alp} gives us that the line bundle $\cL$ actually descends to the good moduli space $X_{\cL}^{ss}$ as an ample line bundle over $S$, which implies that the action of (the connected component of the identity of) the stabilizer group of $x_0\in \cU \subset \cX_{\cL}^{ss}$ on $\cL$ is trivial, thus by hypothesis $\cL$ is a torsion line bundle. Thus we can assume $\cL\simeq\cO_{\cX}$, which implies $x_0\in \cX_{\cO}^{ss}$.
\end{proof}

\begin{proposition}\label{prop:no-schematic-point}
        Let $\cX$ be a noetherian regular algebraic stacks with affine diagonal over a quasi-compact quasi-separated connected algebraic space $S$ and suppose that $\cX$ admits a good moduli space $\pi:\cX \rightarrow X$ where $X$ is proper, flat and Stein over $S$. Suppose there exists a point $x_0 \in \cX$ such that every non-torsion line bundle $\cL \in Pic(\cX)$ induces a non-trivial character of the (connected component of the identity of) the stabilizer group of $x_0$. If $X$ is relatively quasi-affine around $x_0$, then $X$ is finite over $S$. 
\end{proposition}

\begin{proof}
    Thanks to \Cref{lem:O-stability-quasi-affineness}, we have that $x_0 \in \cX_{\cO}^{ss}$. Moreover, \Cref{lem:O-stability}, together with the flatness of $X\rightarrow S$ and the connectedness of $S$, gives that $S_0=S$, $\cX_{\cO}^{ss}=\cX$ and thus $X\rightarrow S$ is finite.
\end{proof}

We use now \Cref{prop:no-schematic-point} to show that if $n=0$, we can prove that $U_{g}^5$ is not a scheme.  

\begin{corollary}\label{cor:not-a-scheme}
    The moduli space $U_{g}^5$ is not a scheme for $g=7$ and $g\geq 9$.
\end{corollary}

\begin{proof}

Recall that our base scheme is $\spec \kappa$, where $\kappa$ is a field of characteristic zero. Moreover, $\cU_{g,n}^r$ has affine diagonal and it is smooth and geometrically connected over $\kappa$ (since the locus parametrizing smooth curves is geometrically connected and dense in $\cU_{g,n}^r$). Moreover, we proved that $U_{g,n}^5$ is proper over $\kappa$, and $\cU_{g,n}^5$ contains a positive dimensional separated DM stack as a saturated open (thanks to \cite[Theorem~4.52]{GMSArI}), thus it is not finite. Therefore, thanks to \Cref{prop:no-schematic-point}, if we find a curve $x_0$ such that every (non-torsion) line bundle on $\cU_{g}^5$ induces a non-trivial character of the (connected component of the identity of the) stabilizer group of $x_0$, we win as every scheme is relatively affine over a field around any point.

Let $h \coloneq \lfloor g/2 \rfloor$. Consider the curve $C$ whose combinatorial structure is described by the following graph
$$
\begin{tikzcd}
{\Gamma_{2,1}}  \arrow[r, no head] & \Gamma_1^2 \arrow[r, no head] & \Gamma_1^3 \arrow[r, no head] & \dots \arrow[r, no head] & \Gamma_1^h \arrow[r, no head] & C_0 \arrow[r, no head] \arrow[r, no head, shift left] & {\Gamma_{2,2}}
\end{tikzcd}
$$
where 
\begin{itemize}
    \item the lines represents attachment nodes,
    \item $\Gamma_1^i$ is the $2$-pointed odd atom of genus $1$ for $i=2,\dots,h$;
    \item $\Gamma_{2,1}$ is the $1$-pointed odd atom of genus $2$,
    \item $\Gamma_{2,2}$ is the $2$-pointed odd atom of genus $2$, and
    \item $C_0$ is a $3$-pointed curve of genus $g-2-(h-1)-(2+1)= \lceil g/2 \rceil - 4$.
\end{itemize}  

Since $g\geq 7$, then the construction makes sense. Let us show that the action of $\Aut^{\circ}(C)$ is always non-trivial on every non-torsion line bundle $\Pic(\cM_{g}^5)$. By construction, the curve $C$ contains a genus $1$ component $\Gamma_1^i$ of type (3) of \Cref{prop:pairingcomputation} for every $i=2,\dots,h$. Moreover, it contains a genus $2$ component $\Gamma_{2,1}$ of type $(4)$ and a genus $2$ component $\Gamma_{2,2}$ of type $(2)$ of \emph{loc.cit.}

Let us deal with the odd case first. A line bundle $L:=a\lambda+b_{\irr}\delta_{\irr}+\sum_{i=2,\dots,h} b_{i} \delta_{i}
$ (notice that $\delta_1$ is contained in the complement of $\cU_{g}^5$) induces the trivial character of $\Aut^{\circ}(C)$ if and only if the coefficients solve the following linear system
\begin{align*}
\label{eq:system}
\begin{cases}
3a + 28b_{\irr}=0 \\
a + 12b_{\irr} - b_{i} - b_{i+1} = 0  & \qquad {\rm for} \quad i=2,\dots,h-1\\
a + 12b_{\irr} - 2b_{h} = 0 \\
3a + 30b_{\irr} - b_{2} = 0 
\end{cases}
\end{align*}
Using the family of equations in $i$ and the third equation, one gets $b_i=(a+12b_{\irr})/2$ for every $i=1,\dots,h$, and thus the first and last equation gives us $a=b_{\irr}=0$, giving us the statement.

Regarding the even case, one can modify the curve by replacing $\Gamma_{1}^h$ with an odd atom $\Gamma_2$ of genus $2$ and prove the same result. This new curve makes sense only if $g\geq 10$, thus we get the statement. 
\end{proof}

\begin{remark}
    For $g=8$, the above technique does not work. Specifically, through an extensive analysis of the combinatorics of the curves in genus $8$, there is no point in $\cU^5_8$ such that any non-torsion line bundle induces a non-trivial character.
\end{remark}

\begin{remark}
    The same idea works for $U_g^r$ if $r\geq 5$, if they exist (see \Cref{conj:general}). Clearly, the lower bound on the genus will depend (linearly) on $r$.
\end{remark}
\begin{remark}\label{rem:schem-triv}
Using the methods of \cite{HerWeiZha}, it is possible to show more, namely that the point \(x_0\) constructed in the proof of \Cref{cor:not-a-scheme} is schematically trivial as in \cite[Definition 2.9]{HerWeiZha}. That is, for any neighborhood \(x_0\in V\subset \cU_g^5\), any map to a scheme \(V\to X\) factors through a point, in particular this holds when \(V=\cU_g^5\), giving an alternate proof that \(U_g^5\) isn't a scheme. The second named author would like to thank Dario Wei{\ss}mann for explaining the following argument to him. To work in the setting of \cite{HerWeiZha}, we assume here that the ground field \(\kappa\) is algebraically closed. The schematic fiber  \(\operatorname{Fib}_{x_0}\) of \(x_0\) (see \cite[Definition 4.8]{HerWeiZha}) can be computed as follows by \cite[Proposition 4.19]{HerWeiZha}: it is the irreducible component containing \(x_0\) of the intersection of all prime divisors of \(\cU_g^5\) passing through \(x_0\), such that Zariski locally around \(x_0\) the divisors are described by sections of the structure sheaf. Since \(\cU_g^5\) is a smooth stack, all Weil divisors are Cartier, so they are globally described by a line bundle with a cosection \((\mathcal{L},s)\). Since the structure sheaf of \(\cU_g^5\) descends to the good moduli space and hence it induces the trivial character at \(x_0\), it follows by construction that for any \((\mathcal{L},s)\) appearing in the intersection defining \(\operatorname{Fib}_{x_0}\), \(\mathcal{L}\) is a torsion line bundle, by \Cref{thm:PicOfUg}. This implies that after taking a power of \((\mathcal{L},s)\), the divisor is given by a section of the structure sheaf of \(\cU_g^5\) globally, i.e the divisor is the vanishing of some morphism \(f:\cU_g^5\to \mathbb{A}^1\), which by universality of good moduli spaces is induced by a morphism \(U_g^5\to \mathbb{A}^1\). Since \(U_g^5\) is proper, connected and reduced (by \cite[Theorem 4.16 (viii)]{Alp}), any map \(U_g^5\to \mathbb{A}^1\) factors through a point, and the vanishing locus of \(f:\cU_g^5\to \mathbb{A}^1\) is either the full stack or the empty set. Thus there are no prime divisors going through \(x_0\) that Zariski locally around \(x_0\) are described by the vanishing of a section of the structure sheaf. Hence \(\operatorname{Fib}_{x_0}\) is an intersection in \(\cU_g^5\) indexed by the empty set, i.e. \(\operatorname{Fib}_{x_0}=\cU_{g}^5\). Finally, by \cite[Remark 4.15]{HerWeiZha}, this implies that \(x_0\) is a schematically trivial point.

\end{remark}
One may wonder if the same technique can be used for $n\geq 1$. This does not seem to be the case, as we now explain. The problem is that the Picard group gets too big when we increase $n$.

\begin{lemma}\label{lem:condition-on-Pic}
    Let $\cX$ be a quasi-separated algebraic stack with affine stabilizers and $x_0 \in \cX$ a point such that every non-torsion line bundle $\cL \in \Pic(\cX)$ induces a non-trivial character of the (connected component of the identity of the) stabilizer group of $x_0$. Then  $\dim_{\mathbb{Q}}\Hom(\Aut(x_0),\Gm)_{\mathbb{Q}} \geq \dim_{\mathbb{Q}} \Pic(\cX)_{\mathbb{Q}}$.
\end{lemma}
\begin{proof}
    Firstly, notice that $\Hom(\Aut(x_0),\Gm)$ is an abelian group with the multiplication induced by $\Gm$, thus tensoring with $\mathbb{Q}$ makes sense. Let $k$ be any field in the equivalence class of $x_0$. Then we have a morphism of abelian groups
    $$ \mu:\Pic(\cX) \longrightarrow \Hom(\Aut_k(x_0),\mathbb{G}_{m,k}) $$
    which becomes a morphism of $\mathbb{Q}$-vector spaces tensoring with $\mathbb{Q}$. The statement follows noticing that the line bundles inducing a trivial character corresponds to elements in the kernel of $\mu$.
\end{proof}

We claim that if there exists a $n$-pointed $A_r$-stable curve $x_0 \in \cM_{g,n}^r$ such that every non-torsion line bundle $L\in \Pic(\cM_{g,n}^r)$ induces a non-trivial character of $\Aut^{\circ}(x_0)$, then $n=0$. Indeed, if such curve exists, \Cref{lem:condition-on-Pic} and \cite[Lemma 4.27]{GMSArI} give us that 
$$ \dim_{\mathbb{Q}}\Pic(\cM_{g,n}^r)_{\bQ}\leq \dim \Aut^{\circ}(x_0) \leq g$$ 
which implies $n=0$ (thanks to the explicit description of the generators of the Picard group given in \Cref{prop:descPic}). Therefore, we end the discussion with the following question.
\begin{question}
    Is $U_{g,n}^5$ a scheme when $n\geq 1$ (for sufficiently large genera)?
\end{question}

    \begin{remark}
    We believe one way to attack this question is to use \cite[Proposition 4.20]{HerWeiZha}, which states that an integral quasi-separated algebraic space is a scheme if and only if the schematic fiber, see \cite[Definition 4.8]{HerWeiZha} and \Cref{rem:schem-triv}, has dimension \(0\). In particular, even though there aren't any points \(x_0\in \cU_g^5\) where all line bundles inducing the trivial character at \(x_0\) are torsion, there may still be enough non-torsion ones so that \(\operatorname{Fib}_{x_0}\) has positive dimension.
\end{remark}

\bibliographystyle{alphaurl}
\bibliography{References.bib}
\end{document}